\documentclass[11pt,pdflatex]{amsart}

\usepackage{amssymb,amscd,amsmath,amsthm} 

\usepackage{ascmac}

\usepackage{hyperref}

\usepackage{booktabs}

\usepackage{graphicx} 

\usepackage{tikz}

\usepackage{mathrsfs}

\usepackage{xcolor}

\usepackage{enumerate}

\usepackage{subcaption}

\usepackage{ytableau}

\definecolor{grey}{rgb}{0.86, 0.86, 0.86}  
\definecolor{red2}{rgb}{0.86, 0.66, 0.86} 
\definecolor{seagreen}{rgb}{0.18, 0.55, 0.34}
\definecolor{bananayellow}{rgb}{1.0, 0.88, 0.21}
\definecolor{cgreen}{rgb}{0.0, 0.8, 0.6}
\definecolor{applegreen}{rgb}{0.55, 0.71, 0.0}

\numberwithin{equation}{section} 

\theoremstyle{plain}
\newtheorem{thm}{Theorem}[section]  
 
\newtheorem{lem}[thm]{Lemma}  
 
\newtheorem{df-pr}[thm]{Definition-Proposition}

\theoremstyle{remark}

\newtheorem{rmk}[thm]{Remark}
 
\newtheorem{exm}[thm]{Example}

\theoremstyle{definition} 
\newtheorem{defn}[thm]{Definition}

\newcommand{\lam}{\lambda}

\newcommand{\el}{\ensuremath{\ell}}

\DeclareFontFamily{U}{mathx}{\hyphenchar\font45}
\DeclareFontShape{U}{mathx}{m}{n}{
      <5> <6> <7> <8> <9> <10>
      <10.95> <12> <14.4> <17.28> <20.74> <24.88>
      mathx10
      }{}
\DeclareSymbolFont{mathx}{U}{mathx}{m}{n}
\DeclareFontSubstitution{U}{mathx}{m}{n}
\DeclareMathAccent{\widecheck}{0}{mathx}{"71}

\newcommand{\h}{\hline}

\newcommand{\q}{\quad}

\newcommand{\bbK}{{\mathbb K}}

\newcommand{\NN}{{\mathbb N}}

\newcommand{\ZZ}{{\mathbb Z}}

\newcommand{\calE}{{\mathcal E}}

\newcommand{\calR}{{\mathcal R}}

\newcommand{\calX}{{\mathcal X}}

\newcommand{\Word}{\operatorname{Word}}

\newcommand{\KT}{\operatorname{KT}}
\newcommand{\OT}{\operatorname{OT}}

\usepackage{accents}
\newcommand{\lD}{\underaccent{\leftarrow}{D}}
\newcommand{\rD}{\underaccent{\rightarrow}{D}}
\newcommand{\lP}{\underaccent{\leftarrow}{P}}
\newcommand{\rP}{\underaccent{\rightarrow}{P}}

\newcommand{\lM}{\underaccent{\leftarrow}{M}}
\newcommand{\rM}{\underaccent{\rightarrow}{M}}

\newcommand{\lr}{\underaccent{\leftarrow}{r}}
\newcommand{\rr}{\underaccent{\rightarrow}{r}}

\newcommand{\rmt}{{\mathrm{t}}}
\newcommand{\rms}{{\mathrm{s}}}

\newcommand{\itC}{{\it C}}

\newcommand{\symp}{{sp}}

\usepackage{cud}

\newcommand{\figBoundaryRSgraphI}[1][]{
\begin{tikzpicture}[#1]
\draw[line width=2ex,color=cud-b1, rounded corners=0.5pt,line cap=round]
(1.2,0.8)--(2,0.8);
\node at (1.6,0.8) {\tiny $\check\partial(\calR)$};

\draw[line width=2ex,color=cud-b4, rounded corners=0.5pt,line cap=round]
(6,2.8)--(6.8,2.8);
\node at (6.4,2.8) {\tiny$\hat\partial(\calR)$};

\draw[line width=7pt,color=cud-b1a, rounded corners=0.5pt,opacity=0.5,line cap=round]
(0.8,2.9)--(0.8,2.8)--(0.8,1.6)--(2.4,1.6)--(2.4,1.2)--(3.2,1.2)--(3.2,0)--(6.4,0)--(6.5,0);

\draw[line width=7pt,color=cud-b4a, rounded corners=0.5pt,opacity=0.5,line cap=round]
(0.7,2.8)--(0.8,2.8)--(4.8,2.8)--(4.8,2.4)--(5.6,2.4)--(5.6,1.6)--(6.4,1.6)--(6.4,0)--(6.4,-0.1);

\foreach \x/\y in {2/4,2/5,2/6,4/4,4/5,4/6,6/3,6/4,6/5,6/6,8/0,8/1,8/2,8/3,8/4,8/5,8/6,10/0,10/1,10/2,10/3,10/4,10/5,10/6,12/0,12/1,12/2,12/3,12/4,12/5,14/0,14/1,14/2,14/3}
{
\node[circle,draw=cud-g4,fill=cud-g4,inner sep=1pt,outer sep=0pt] (A1) at (0.4*\x,0.4*\y) {};
\node[circle,draw=cud-g4,inner sep=1pt,outer sep=0pt] (A2) at (0.4*\x+0.4,0.4*\y) {};
\node[circle,draw=cud-g4,inner sep=1pt,outer sep=0pt] (A3) at (0.4*\x+0.8,0.4*\y) {};
\node[circle,draw=cud-g4,inner sep=1pt,outer sep=0pt] (B1) at (0.4*\x,0.4*\y+0.4) {};
\node[circle,draw=cud-g4,inner sep=1pt,outer sep=0pt] (B2) at (0.4*\x+0.4,0.4*\y+0.4) {};
\node[circle,draw=cud-g4,inner sep=1pt,outer sep=0pt] (B3) at (0.4*\x+0.8,0.4*\y+0.4) {};
\draw (A1)--(A2)--(A3)--(B3)--(B2)--(B1)--(A1)--cycle;
 }

\foreach \x in {2,4,...,14}
{
\node at (0.4*\x,-0.4) {\tiny \x};
}

\foreach \y in {0,1,...,6}
{
\node at (0.4,0.4*\y) {\tiny \y};
}
\end{tikzpicture}%
}

\newcommand{\figBoundaryRSgraphII}[1][]{
\begin{tikzpicture}[#1]

\node at (-1.,0.5) {$\Xi_{a,b}=$};

\node[circle,draw=cud-g4,fill=cud-g4,inner sep=1pt,outer sep=0pt] (A1) at (0,0) {};
\node[circle,draw=cud-g4,inner sep=1pt,outer sep=0pt] (A2) at (1,0) {};
\node[circle,draw=cud-g4,inner sep=1pt,outer sep=0pt] (A3) at (2,0) {};
\node (A4) at (2.5,0) {};
\node[circle,draw=cud-g4,inner sep=1pt,outer sep=0pt] (B1) at (0,1) {};
\node[circle,draw=cud-g4,inner sep=1pt,outer sep=0pt] (B2) at (1,1) {};
\node[circle,draw=cud-g4,inner sep=1pt,outer sep=0pt] (B3) at (2,1) {};
\node (B4) at (2.5,1) {};
\node (C1) at (0,1.5) {};
\node (C2) at (1,1.5) {};
\node (C3) at (2,1.5) {};

\draw[thin, densely dotted] (A1)--(C1);
\draw[thin, densely dotted] (A2)--(C2);
\draw[thin, densely dotted] (A3)--(C3);
\draw[thin, densely dotted] (A1)--(A4);
\draw[thin, densely dotted] (B1)--(B4);

\draw (A1)--(A2);
\draw (A2)--(A3);
\draw (B1)--(B2);
\draw (B2)--(B3);
\draw (A3)--(B3);
\draw (A1)--(B1);

\node[anchor=west,outer sep=0pt,inner sep=0pt] at (A4) {\tiny $a$};
\node[anchor=west,outer sep=0pt,inner sep=0pt] at (B4) {\tiny $a+1$};
\node[outer sep=0pt,inner sep=0pt] at (C1) {\tiny $2b$};
\node[outer sep=0pt,inner sep=0pt] at (C2) {\tiny $2b+1$};
\node[outer sep=0pt,inner sep=0pt] at (C3) {\tiny $2b+2$};
\end{tikzpicture}%
}

\newcommand{\figCellVertex}[1][]{%
\begin{tikzpicture}[#1]
\node[circle,draw=cud-g4,fill=cud-g4,inner sep=1.5pt,outer sep=0pt] at (0.7,0.7) {};
\node[anchor=center] at (0,0) {\parbox{3em}{\center cell\\$(i,a)$}};
\draw (1.2,0.7)--(-0.7,0.7)--(-0.7,-0.7)--(0.7,-0.7)--(0.7,1.2);
\node[anchor=south west] at (0.7,0.7){$(i,a)$ vertex};

\end{tikzpicture}%
}

\newcommand{\figConvexSetR}[1][]{
\begin{tikzpicture}[#1]
\node at (5.6,2.4) {\tiny$\calR$};
\draw
(0.8,2.4)--(4,2.4)--(4,2)--(4.8,2)--(4.8,1.2)--(5.6,1.2)--(5.6,0)
--(3.2,0)--(3.2,1.2)--(2.4,1.2)--(2.4,1.6)--(0.8,1.6)--(0.8,2.4)--cycle;
\foreach \x/\y in {2/4,2/5,2/6,4/4,4/5,4/6,6/3,6/4,6/5,6/6,8/0,8/1,8/2,8/3,8/4,8/5,8/6,10/0,10/1,10/2,10/3,10/4,10/5,10/6,12/0,12/1,12/2,12/3,12/4,12/5,14/0,14/1,14/2,14/3}
{
\node[circle,draw=cud-g4,fill=cud-g4,inner sep=1pt,outer sep=0pt] (A1) at (0.4*\x,0.4*\y) {};
 }

\foreach \x in {1,2,...,7}
{
\node at (0.8*\x,-0.4) {\tiny \x};
}
\node at (6.2,-0.4) {\tiny $\cdots$};
\node at (6.8,-0.4) {\tiny $\NN^\times$};

\node (O) at (0.6,-0.8) {};
\draw[->] (O) -- (6.8,-0.8);

\foreach \y in {0,1,...,7}
{
\node at (0.4,0.4*\y) {\tiny \y};
}
\node at (0.4,3.4) {\tiny $\vdots$};
\node (O) at (0,-0.2) {\tiny $\NN$};
\draw[->] (O) --(0,3.4);
\end{tikzpicture}%
}

\newcommand{\figDominoAtAB}[1][]{
\begin{tikzpicture}[#1]

\node at (-3.5,0) {$\Xi_{a,b}$};

\coordinate (a1) at (-5,-0.75) {};
\coordinate (a2) at (-3.5,-0.75) {};
\coordinate (a3) at (-2,-0.75) {};
\coordinate (b1) at (-5,0.75) {};
\coordinate (b2) at (-3.5,0.75) {};
\coordinate (b3) at (-2,0.75) {};

\draw[line width=7pt,color=cud-b1a,opacity=0.5, rounded corners=0.5pt,line cap=round]
(b1) -- (a1) -- (a2) -- (a3);
\draw[line width=7pt,color=cud-b4a,opacity=0.5, rounded corners=0.5pt,line cap=round]
(b1) -- (b2) -- (b3) -- (a3);

\node[circle,draw=cud-g4,fill=cud-g4,inner sep=1pt,outer sep=0pt] (A1) at (a1) {};
\node[circle,draw=cud-g4,fill=cud-g4,inner sep=1pt,outer sep=0pt] (A2) at (a2) {};
\node[circle,draw=cud-g4,fill=cud-g4,inner sep=1pt,outer sep=0pt] (A3) at (a3) {};

\node[circle,draw=cud-g4,fill=cud-g4,inner sep=1pt,outer sep=0pt] (B1) at (b1) {};
\node[circle,draw=cud-g4,fill=cud-g4,inner sep=1pt,outer sep=0pt] (B2) at (b2) {};
\node[circle,draw=cud-g4,fill=cud-g4,inner sep=1pt,outer sep=0pt] (B3) at (b3) {};

\node[anchor=south west]  at (A1) {\tiny $(a,2b)$};
\node[anchor=north east,outer sep=5pt,circle,fill=cud-b1]  at (A1) {$\check\partial$};
\node[anchor=south west,outer sep=5pt,circle,fill=cud-b4]  at (B3) {$\hat\partial$};

\draw[->] (A1)--(A2);
\draw[->] (A2)--(A3);
\draw[->] (B1)--(B2);
\draw[->] (B2)--(B3);
\draw[->] (A3)--(B3);
\draw[->] (A1)--(B1);

\node at (0,0) {$\xrightarrow{\gamma}$};
\node[anchor=north,color=cud-a1] at (0,-0.75) {$\check{C}^{(a,b)}$};
\node[anchor=south,color=cud-a4] at (0,0.75) {$\hat{C}^{(a,b)}$};

\coordinate(a1) at (2,-0.75) {};
\coordinate(a2) at (3.5,-0.75) {};
\coordinate(a3) at (5,-0.75) {};
\coordinate(b1) at (2,0.75) {};
\coordinate(b2) at (3.5,0.75) {};
\coordinate(b3) at (5,0.75) {};

\draw[line width=7pt,color=cud-b1a,opacity=0.5, rounded corners=0.5pt,line cap=round]
(b1) -- (a1) -- (a2) -- (a3);
\draw[line width=7pt,color=cud-b4a,opacity=0.5, rounded corners=0.5pt,line cap=round]
(b1) -- (b2) -- (b3) -- (a3);

\node[circle,draw=cud-g4,fill=cud-g4,inner sep=1pt,outer sep=0pt] (A1) at (a1) {};
\node[circle,draw=cud-g4,fill=cud-g4,inner sep=1pt,outer sep=0pt] (A2) at (a2) {};
\node[circle,draw=cud-g4,fill=cud-g4,inner sep=1pt,outer sep=0pt] (A3) at (a3) {};

\node[circle,draw=cud-g4,fill=cud-g4,inner sep=1pt,outer sep=0pt] (B1) at (b1) {};
\node[circle,draw=cud-g4,fill=cud-g4,inner sep=1pt,outer sep=0pt] (B2) at (b2) {};
\node[circle,draw=cud-g4,fill=cud-g4,inner sep=1pt,outer sep=0pt] (B3) at (b3) {};

\node[anchor=north west]  at (B1) {\tiny $\mu$};
\node[anchor=south east]  at (A3) {\tiny $\lambda$};

\draw[->] (A1)--(A2) node[midway,below,color=cud-a1]{$\lP^{(b)}$};
\draw[->] (A2)--(A3) node[midway,below,color=cud-a1]{$\rP^{(b)}$};
\draw[->] (B1)--(B2) node[midway,above,color=cud-a4]{$\lP^{(b)}$};
\draw[->] (B2)--(B3) node[midway,above,color=cud-a4]{$\rP^{(b)}$};
\draw[->] (A3)--(B3) node[midway,right,color=cud-a4]{$Q^{b}$};
\draw[->] (A1)--(B1) node[midway,left,color=cud-a1]{$Q^{(b-1)}$};

\end{tikzpicture}%
}

\newcommand{\figDominoDigraph}[1][]{
\begin{tikzpicture}[#1]
\node at (-3.5,0) {$\Xi$};
\coordinate (a1) at (-5,-0.75) {};
\coordinate (a2) at (-3.5,-0.75) {};
\coordinate (a3) at (-2,-0.75) {};
\coordinate (b1) at (-5,0.75) {};
\coordinate (b2) at (-3.5,0.75) {};
\coordinate (b3) at (-2,0.75) {};
\draw[line width=7pt,color=cud-b1a,opacity=0.5, rounded corners=0.5pt,line cap=round]
(b1) -- (a1) -- (a2) -- (a3);
\draw[line width=7pt,color=cud-b4a,opacity=0.5, rounded corners=0.5pt,line cap=round]
(b1) -- (b2) -- (b3) -- (a3);

\node[circle,draw=cud-g4,fill=cud-g4,inner sep=1pt,outer sep=0pt] (A1) at (a1) {};
\node[circle,draw=cud-g4,fill=cud-g4,inner sep=1pt,outer sep=0pt] (A2) at (a2) {};
\node[circle,draw=cud-g4,fill=cud-g4,inner sep=1pt,outer sep=0pt] (A3) at (a3) {};

\node[circle,draw=cud-g4,fill=cud-g4,inner sep=1pt,outer sep=0pt] (B1) at (b1) {};
\node[circle,draw=cud-g4,fill=cud-g4,inner sep=1pt,outer sep=0pt] (B2) at (b2) {};
\node[circle,draw=cud-g4,fill=cud-g4,inner sep=1pt,outer sep=0pt] (B3) at (b3) {};

\node[anchor=south west,color=cud-g3] at (A1) {\tiny $u$};
\node[anchor=south,color=cud-g3] at (A2) {\tiny $v$};
\node[anchor=south east,color=cud-g4] at (A3) {\tiny $w$};
\node[anchor=north west,color=cud-g4] at (B1) {\tiny $x$};
\node[anchor=north,color=cud-g3] at (B2) {\tiny $y$};
\node[anchor=north east,color=cud-g3] at (B3) {\tiny $z$};
\node[anchor=north east,outer sep=5pt,circle,fill=cud-b1]  at (A1) {$\check\partial$};
\node[anchor=south west,outer sep=5pt,circle,fill=cud-b4]  at (B3) {$\hat\partial$};

\draw[->] (A1)--(A2) node[midway,below,color=cud-a1]{\tiny $p'$};
\draw[->] (A2)--(A3) node[midway,below,color=cud-a1]{\tiny $\bar{p}'$};
\draw[->] (B1)--(B2) node[midway,above,color=cud-a4]{\tiny $p$};
\draw[->] (B2)--(B3) node[midway,above,color=cud-a4]{\tiny $\bar{p}$};
\draw[->] (A3)--(B3) node[midway,right,color=cud-a4]{\tiny $\hat q$};
\draw[->] (A1)--(B1) node[midway,left,color=cud-a1]{\tiny $\check q$};

\node at (0,0) {$\xrightarrow{\gamma}$};
\node[anchor=north,color=cud-a1] at (0,-0.75) {$\check{C}$};
\node[anchor=south,color=cud-a4] at (0,0.75) {$\hat{C}$};

\coordinate(a1) at (2,-0.75) {};
\coordinate(a2) at (3.5,-0.75) {};
\coordinate(a3) at (5,-0.75) {};
\coordinate(b1) at (2,0.75) {};
\coordinate(b2) at (3.5,0.75) {};
\coordinate(b3) at (5,0.75) {};

\draw[line width=7pt,color=cud-b1a,opacity=0.5, rounded corners=0.5pt,line cap=round]
(b1) -- (a1) -- (a2) -- (a3);
\draw[line width=7pt,color=cud-b4a,opacity=0.5, rounded corners=0.5pt,line cap=round]
(b1) -- (b2) -- (b3) -- (a3);

\node[circle,draw=cud-g4,fill=cud-g4,inner sep=1pt,outer sep=0pt] (A1) at (a1) {};
\node[circle,draw=cud-g4,fill=cud-g4,inner sep=1pt,outer sep=0pt] (A2) at (a2) {};
\node[circle,draw=cud-g4,fill=cud-g4,inner sep=1pt,outer sep=0pt] (A3) at (a3) {};

\node[circle,draw=cud-g4,fill=cud-g4,inner sep=1pt,outer sep=0pt] (B1) at (b1) {};
\node[circle,draw=cud-g4,fill=cud-g4,inner sep=1pt,outer sep=0pt] (B2) at (b2) {};
\node[circle,draw=cud-g4,fill=cud-g4,inner sep=1pt,outer sep=0pt] (B3) at (b3) {};

\node[anchor=north west]  at (B1) {\tiny $\mu$};
\node[anchor=south east]  at (A3) {\tiny $\lambda$};

\draw[->] (A1)--(A2) node[midway,below,color=cud-a1]{$\lP$};
\draw[->] (A2)--(A3) node[midway,below,color=cud-a1]{$\rP$};
\draw[->] (B1)--(B2) node[midway,above,color=cud-a4]{$\lP$};
\draw[->] (B2)--(B3) node[midway,above,color=cud-a4]{$\rP$};
\draw[->] (A3)--(B3) node[midway,right,color=cud-a4]{$\hat Q$};
\draw[->] (A1)--(B1) node[midway,left,color=cud-a1]{$\check Q$};

\end{tikzpicture}%
}

\newcommand{\figDominoLabelsOperators}[1][]{
\begin{tikzpicture}[#1]
\node[anchor=west]  at (6.5,0) {$\epsilon,\epsilon'\in\{-1,0,1\}$};

\coordinate(a1) at (2,-0.75) {};
\coordinate(a2) at (3.5,-0.75) {};
\coordinate(a3) at (5,-0.75) {};
\coordinate(b1) at (2,0.75) {};
\coordinate(b2) at (3.5,0.75) {};
\coordinate(b3) at (5,0.75) {};

\node[circle,draw=cud-g4,fill=cud-g4,inner sep=1pt,outer sep=0pt] (A1) at (a1) {};
\node[circle,draw=cud-g4,fill=cud-g4,inner sep=1pt,outer sep=0pt] (A2) at (a2) {};
\node[circle,draw=cud-g4,fill=cud-g4,inner sep=1pt,outer sep=0pt] (A3) at (a3) {};

\node[circle,draw=cud-g4,fill=cud-g4,inner sep=1pt,outer sep=0pt] (B1) at (b1) {};
\node[circle,draw=cud-g4,fill=cud-g4,inner sep=1pt,outer sep=0pt] (B2) at (b2) {};
\node[circle,draw=cud-g4,fill=cud-g4,inner sep=1pt,outer sep=0pt] (B3) at (b3) {};

\node[anchor=north east]  at (A1) {\tiny $\kappa$};
\node[anchor=north]  at (A2) {\tiny $\kappa'$};
\node[anchor=north west]  at (A3) {\tiny $\lambda$};
\node[anchor=south east]  at (B1) {\tiny $\mu$};
\node[anchor=south]  at (B2) {\tiny $\nu'$};
\node[anchor=south west]  at (B3) {\tiny $\nu$};

\draw (A1)--(A2) node[midway,below,color=cud-a1]{$\lD^{(l)}$};
\draw (A2)--(A3) node[midway,below,color=cud-a1]{$\rD^{(l)}$};
\draw (B1)--(B2) node[midway,above,color=cud-a4]{$\lD^{(l)}$};
\draw (B2)--(B3) node[midway,above,color=cud-a4]{$\rD^{(l)}$};
\draw (A1)--(B1) node[midway,left,color=cud-a1]{$U^{(l-1)}_\epsilon$};
\draw (A2)--(B2);
\draw (A3)--(B3) node[midway,right,color=cud-a4]{$U^{(l)}_{\epsilon'}$};

\end{tikzpicture}%
}

\newcommand{\figDominoLabels}[1][]{
\begin{tikzpicture}[#1]
\coordinate(a1) at (2,-0.75) {};
\coordinate(a2) at (3.5,-0.75) {};
\coordinate(a3) at (5,-0.75) {};
\coordinate(b1) at (2,0.75) {};
\coordinate(b2) at (3.5,0.75) {};
\coordinate(b3) at (5,0.75) {};

\node[circle,draw=cud-g4,fill=cud-g4,inner sep=1pt,outer sep=0pt] (A1) at (a1) {};
\node[circle,draw=cud-g4,fill=cud-g4,inner sep=1pt,outer sep=0pt] (A2) at (a2) {};
\node[circle,draw=cud-g4,fill=cud-g4,inner sep=1pt,outer sep=0pt] (A3) at (a3) {};

\node[circle,draw=cud-g4,fill=cud-g4,inner sep=1pt,outer sep=0pt] (B1) at (b1) {};
\node[circle,draw=cud-g4,fill=cud-g4,inner sep=1pt,outer sep=0pt] (B2) at (b2) {};
\node[circle,draw=cud-g4,fill=cud-g4,inner sep=1pt,outer sep=0pt] (B3) at (b3) {};

\node[anchor=north east]  at (A1) {\tiny $\kappa$};
\node[anchor=north]  at (A2) {\tiny $\kappa'$};
\node[anchor=north west]  at (A3) {\tiny $\lambda$};
\node[anchor=south east]  at (B1) {\tiny $\mu$};
\node[anchor=south]  at (B2) {\tiny $\nu'$};
\node[anchor=south west]  at (B3) {\tiny $\nu$};

\draw (A1)--(A2);
\draw (A2)--(A3);
\draw (B1)--(B2);
\draw (B2)--(B3);
\draw (A1)--(B1);
\draw (A2)--(B2);
\draw (A3)--(B3);

\end{tikzpicture}%
}

\newcommand{\figUpDownPQ}[1][]{
\begin{tikzpicture}[#1]
\coordinate(a1) at (2,-0.75) {};
\coordinate(a2) at (3.5,-0.75) {};
\coordinate(a3) at (5,-0.75) {};
\coordinate(b1) at (2,0.75) {};
\coordinate(b2) at (3.5,0.75) {};
\coordinate(b3) at (5,0.75) {};

\node[circle,draw=cud-g4,fill=cud-g4,inner sep=1pt,outer sep=0pt] (A1) at (a1) {};
\node[circle,draw=cud-g4,fill=cud-g4,inner sep=1pt,outer sep=0pt] (A2) at (a2) {};
\node[circle,draw=cud-g4,fill=cud-g4,inner sep=1pt,outer sep=0pt] (A3) at (a3) {};

\node[circle,draw=cud-g4,fill=cud-g4,inner sep=1pt,outer sep=0pt] (B1) at (b1) {};
\node[circle,draw=cud-g4,fill=cud-g4,inner sep=1pt,outer sep=0pt] (B2) at (b2) {};
\node[circle,draw=cud-g4,fill=cud-g4,inner sep=1pt,outer sep=0pt] (B3) at (b3) {};

\draw (A1)--(A2) node[midway,below]{$\lP$};
\draw (A2)--(A3) node[midway,below]{$\rP$};
\draw (B1)--(B2) node[midway,above]{$\lP$};
\draw (B2)--(B3) node[midway,above]{$\rP$};
\draw (A1)--(B1) node[midway,left]{$\check{Q}$};
\draw (A3)--(B3) node[midway,right]{$\hat{Q}$};

\end{tikzpicture}%
}

\newcommand{\figLocalRuleDominoIFi}[1][]{
\begin{tikzpicture}[#1]
\coordinate(A1) at (-0.6,-0.3) {};
\coordinate(A2) at (0,-0.3) {};
\coordinate(A3) at (0.6,-0.3) {};
\coordinate(B1) at (-0.6,0.3) {};
\coordinate(B2) at (0,0.3) {};
\coordinate(B3) at (0.6,0.3) {};
\coordinate(C1) at (-0.3,0) {};
\coordinate(C2) at (0.3,0) {};

\node[anchor=north]  at (A1) {\tiny $\varnothing$};
\node[anchor=north]  at (A2) {\tiny $\kappa'$};
\node[anchor=north]  at (A3) {\tiny $\lambda$};
\node[anchor=south]  at (B1) {\tiny $\varnothing$};
\node[anchor=south]  at (B2) {\tiny $\nu'$};
\node[anchor=south]  at (B3) {\tiny $\nu$};

\draw (A1)--(A2);
\draw (A2)--(A3);
\draw (B1)--(B2);
\draw (B2)--(B3);

\draw [double distance=2pt] (A1)--(B1);
\draw [double distance=2pt] (A2)--(B2);
\draw [double distance=2pt] (A3)--(B3);

\end{tikzpicture}%
}

\newcommand{\figLocalRuleDominoIFii}[1][]{
\begin{tikzpicture}[#1]
\coordinate(A1) at (-0.6,-0.3) {};
\coordinate(A2) at (0,-0.3) {};
\coordinate(A3) at (0.6,-0.3) {};
\coordinate(B1) at (-0.6,0.3) {};
\coordinate(B2) at (0,0.3) {};
\coordinate(B3) at (0.6,0.3) {};
\coordinate(C1) at (-0.3,0) {};
\coordinate(C2) at (0.3,0) {};

\node[anchor=north]  at (A1) {\tiny $\varnothing$};
\node[anchor=north]  at (A2) {\tiny $\kappa'$};
\node[anchor=north]  at (A3) {\tiny $\lambda$};
\node[anchor=south]  at (B1) {\tiny $\varnothing$};
\node[anchor=south]  at (B2) {\tiny $\nu'$};
\node[anchor=south]  at (B3) {\tiny $\nu$};

\draw (A1)--(A2);
\draw (A2)--(A3);
\draw (B1)--(B2);
\draw (B2)--(B3);

\draw [double distance=2pt] (A1)--(B1);
\draw (A2)--(B2) node[midway]{\tiny$\wedge$};
\draw (A3)--(B3) node[midway]{\tiny$\wedge$};

\node at (C1) {$\times$};

\end{tikzpicture}%
}

\newcommand{\figLocalRuleDominoIFiii}[1][]{
\begin{tikzpicture}[#1]
\coordinate(A1) at (-0.6,-0.3) {};
\coordinate(A2) at (0,-0.3) {};
\coordinate(A3) at (0.6,-0.3) {};
\coordinate(B1) at (-0.6,0.3) {};
\coordinate(B2) at (0,0.3) {};
\coordinate(B3) at (0.6,0.3) {};
\coordinate(C1) at (-0.3,0) {};
\coordinate(C2) at (0.3,0) {};

\node[anchor=north]  at (A1) {\tiny $\varnothing$};
\node[anchor=north]  at (A2) {\tiny $\kappa'$};
\node[anchor=north]  at (A3) {\tiny $\lambda$};
\node[anchor=south]  at (B1) {\tiny $\varnothing$};
\node[anchor=south]  at (B2) {\tiny $\nu'$};
\node[anchor=south]  at (B3) {\tiny $\nu$};

\draw (A1)--(A2);
\draw (A2)--(A3);
\draw (B1)--(B2);
\draw (B2)--(B3);

\draw [double distance=2pt] (A1)--(B1);
\draw [double distance=2pt] (A2)--(B2);
\draw (A3)--(B3) node[midway]{\tiny$\wedge$};

\node at (C2) {$\times$};

\end{tikzpicture}%
}

\newcommand{\figLocalRuleDominoIFiv}[1][]{
\begin{tikzpicture}[#1]
\coordinate(A1) at (-0.6,-0.3) {};
\coordinate(A2) at (0,-0.3) {};
\coordinate(A3) at (0.6,-0.3) {};
\coordinate(B1) at (-0.6,0.3) {};
\coordinate(B2) at (0,0.3) {};
\coordinate(B3) at (0.6,0.3) {};
\coordinate(C1) at (-0.3,0) {};
\coordinate(C2) at (0.3,0) {};

\node[anchor=north]  at (A1) {\tiny $\varnothing$};
\node[anchor=north]  at (A2) {\tiny $\kappa'$};
\node[anchor=north]  at (A3) {\tiny $\lambda$};
\node[anchor=south]  at (B1) {\tiny $\varnothing$};
\node[anchor=south]  at (B2) {\tiny $\nu'$};
\node[anchor=south]  at (B3) {\tiny $\nu$};

\draw (A1)--(A2);
\draw (A2)--(A3);
\draw (B1)--(B2);
\draw (B2)--(B3);

\draw [double distance=2pt] (A1)--(B1);
\draw [double distance=2pt] (A2)--(B2);
\draw (A3)--(B3) node[midway]{\tiny$\vee$};

\node at (C1) {$\times$};

\end{tikzpicture}%
}

\newcommand{\figLocalRuleDominoIIFi}[1][]{
\begin{tikzpicture}[#1]
\coordinate(A1) at (-0.6,-0.3) {};
\coordinate(A2) at (0,-0.3) {};
\coordinate(A3) at (0.6,-0.3) {};
\coordinate(B1) at (-0.6,0.3) {};
\coordinate(B2) at (0,0.3) {};
\coordinate(B3) at (0.6,0.3) {};
\coordinate(C1) at (-0.3,0) {};
\coordinate(C2) at (0.3,0) {};

\node[anchor=north]  at (A1) {\tiny $\kappa$};
\node[anchor=north]  at (A2) {\tiny $\kappa'$};
\node[anchor=north]  at (A3) {\tiny $\lambda$};
\node[anchor=south]  at (B1) {\tiny $\mu$};
\node[anchor=south]  at (B2) {\tiny $\nu'$};
\node[anchor=south]  at (B3) {\tiny $\nu$};

\draw (A1)--(A2);
\draw (A2)--(A3);
\draw (B1)--(B2);
\draw (B2)--(B3);

\draw [double distance=2pt] (A1)--(B1);
\draw [double distance=2pt] (A2)--(B2);
\draw [double distance=2pt] (A3)--(B3);

\end{tikzpicture}%
}

\newcommand{\figLocalRuleDominoIIFii}[1][]{
\begin{tikzpicture}[#1]

\coordinate(A1) at (-0.6,-0.3) {};
\coordinate(A2) at (0,-0.3) {};
\coordinate(A3) at (0.6,-0.3) {};
\coordinate(B1) at (-0.6,0.3) {};
\coordinate(B2) at (0,0.3) {};
\coordinate(B3) at (0.6,0.3) {};
\coordinate(C1) at (-0.3,0) {};
\coordinate(C2) at (0.3,0) {};

\node[anchor=north]  at (A1) {\tiny $\kappa$};
\node[anchor=north]  at (A2) {\tiny $\kappa'$};
\node[anchor=north]  at (A3) {\tiny $\lambda$};
\node[anchor=south]  at (B1) {\tiny $\mu$};
\node[anchor=south]  at (B2) {\tiny $\nu'$};
\node[anchor=south]  at (B3) {\tiny $\nu$};

\draw (A1)--(A2);
\draw (A2)--(A3);
\draw (B1)--(B2);
\draw (B2)--(B3);

\draw [double distance=2pt] (A1)--(B1);
\draw (A2)--(B2) node[midway]{\tiny$\wedge$};
\draw (A3)--(B3) node[midway]{\tiny$\wedge$};

\node at (C1) {$\times$};

\end{tikzpicture}%
}

\newcommand{\figLocalRuleDominoIIFiii}[1][]{
\begin{tikzpicture}[#1]
\coordinate(A1) at (-0.6,-0.3) {};
\coordinate(A2) at (0,-0.3) {};
\coordinate(A3) at (0.6,-0.3) {};
\coordinate(B1) at (-0.6,0.3) {};
\coordinate(B2) at (0,0.3) {};
\coordinate(B3) at (0.6,0.3) {};
\coordinate(C1) at (-0.3,0) {};
\coordinate(C2) at (0.3,0) {};

\node[anchor=north]  at (A1) {\tiny $\kappa$};
\node[anchor=north]  at (A2) {\tiny $\kappa'$};
\node[anchor=north]  at (A3) {\tiny $\lambda$};
\node[anchor=south]  at (B1) {\tiny $\mu$};
\node[anchor=south]  at (B2) {\tiny $\nu'$};
\node[anchor=south]  at (B3) {\tiny $\nu$};

\draw (A1)--(A2);
\draw (A2)--(A3);
\draw (B1)--(B2);
\draw (B2)--(B3);

\draw [double distance=2pt] (A1)--(B1);
\draw [double distance=2pt] (A2)--(B2);
\draw (A3)--(B3) node[midway]{\tiny$\wedge$};

\node at (C2) {$\times$};

\end{tikzpicture}%
}

\newcommand{\figLocalRuleDominoIIFiv}[1][]{
\begin{tikzpicture}[#1]
\coordinate(A1) at (-0.6,-0.3) {};
\coordinate(A2) at (0,-0.3) {};
\coordinate(A3) at (0.6,-0.3) {};
\coordinate(B1) at (-0.6,0.3) {};
\coordinate(B2) at (0,0.3) {};
\coordinate(B3) at (0.6,0.3) {};
\coordinate(C1) at (-0.3,0) {};
\coordinate(C2) at (0.3,0) {};

\node[anchor=north]  at (A1) {\tiny $\kappa$};
\node[anchor=north]  at (A2) {\tiny $\kappa'$};
\node[anchor=north]  at (A3) {\tiny $\lambda$};
\node[anchor=south]  at (B1) {\tiny $\mu$};
\node[anchor=south]  at (B2) {\tiny $\nu'$};
\node[anchor=south]  at (B3) {\tiny $\nu$};

\draw (A1)--(A2);
\draw (A2)--(A3);
\draw (B1)--(B2);
\draw (B2)--(B3);

\draw (A1)--(B1) node[midway]{\tiny$\vee$};
\draw (A2)--(B2) node[midway]{\tiny$\vee$};
\draw (A3)--(B3) node[midway]{\tiny$\vee$};

\end{tikzpicture}%
}
\newcommand{\figLocalRuleDominoIIFv}[1][]{
\begin{tikzpicture}[#1]
\coordinate(A1) at (-0.6,-0.3) {};
\coordinate(A2) at (0,-0.3) {};
\coordinate(A3) at (0.6,-0.3) {};
\coordinate(B1) at (-0.6,0.3) {};
\coordinate(B2) at (0,0.3) {};
\coordinate(B3) at (0.6,0.3) {};
\coordinate(C1) at (-0.3,0) {};
\coordinate(C2) at (0.3,0) {};

\node[anchor=north]  at (A1) {\tiny $\kappa$};
\node[anchor=north]  at (A2) {\tiny $\kappa'$};
\node[anchor=north]  at (A3) {\tiny $\lambda$};
\node[anchor=south]  at (B1) {\tiny $\mu$};
\node[anchor=south]  at (B2) {\tiny $\nu'$};
\node[anchor=south]  at (B3) {\tiny $\nu$};

\draw (A1)--(A2);
\draw (A2)--(A3);
\draw (B1)--(B2);
\draw (B2)--(B3);

\draw (A1)--(B1) node[midway]{\tiny$\wedge$};
\draw (A2)--(B2) node[midway]{\tiny$\wedge$};
\draw (A3)--(B3) node[midway]{\tiny$\wedge$};

\end{tikzpicture}%
}

\newcommand{\figLocalRuleDominoIIFvi}[1][]{
\begin{tikzpicture}[#1]
\coordinate(A1) at (-0.6,-0.3) {};
\coordinate(A2) at (0,-0.3) {};
\coordinate(A3) at (0.6,-0.3) {};
\coordinate(B1) at (-0.6,0.3) {};
\coordinate(B2) at (0,0.3) {};
\coordinate(B3) at (0.6,0.3) {};
\coordinate(C1) at (-0.3,0) {};
\coordinate(C2) at (0.3,0) {};

\node[anchor=north]  at (A1) {\tiny $\kappa$};
\node[anchor=north]  at (A2) {\tiny $\kappa'$};
\node[anchor=north]  at (A3) {\tiny $\lambda$};
\node[anchor=south]  at (B1) {\tiny $\mu$};
\node[anchor=south]  at (B2) {\tiny $\nu'$};
\node[anchor=south]  at (B3) {\tiny $\nu$};

\draw (A1)--(A2);
\draw (A2)--(A3);
\draw (B1)--(B2);
\draw (B2)--(B3);

\draw (A1)--(B1) node[midway]{\tiny$\wedge$};
\draw [double distance=2pt] (A2)--(B2);
\draw (A3)--(B3) node[midway]{\tiny$\vee$};

\end{tikzpicture}%
}

\newcommand{\figLocalRuleIFi}[1][]{
\begin{tikzpicture}[#1]
\coordinate(A1) at (-0.6,-0.3) {};
\coordinate(A2) at (0,-0.3) {};
\coordinate(A3) at (0.6,-0.3) {};
\coordinate(B1) at (-0.6,0.3) {};
\coordinate(B2) at (0,0.3) {};
\coordinate(B3) at (0.6,0.3) {};
\coordinate(C1) at (-0.3,0) {};
\coordinate(C2) at (0.3,0) {};

\draw (A1)--(A2);
\draw (A2)--(A3);
\draw (B1)--(B2);
\draw (B2)--(B3);

\draw [double distance=2pt] (A1)--(B1)node[midway]{\tiny$\phantom{\vee}$};
\draw [double distance=2pt] (A2)--(B2)node[midway]{\tiny$\phantom{\vee}$};
\draw [double distance=2pt] (A3)--(B3)node[midway]{\tiny$\phantom{\vee}$};

\end{tikzpicture}%
}

\newcommand{\figLocalRuleIFii}[1][]{
\begin{tikzpicture}[#1]
\coordinate(A1) at (-0.6,-0.3) {};
\coordinate(A2) at (0,-0.3) {};
\coordinate(A3) at (0.6,-0.3) {};
\coordinate(B1) at (-0.6,0.3) {};
\coordinate(B2) at (0,0.3) {};
\coordinate(B3) at (0.6,0.3) {};
\coordinate(C1) at (-0.3,0) {};
\coordinate(C2) at (0.3,0) {};

\draw (A1)--(A2);
\draw (A2)--(A3);
\draw (B1)--(B2);
\draw (B2)--(B3);

\draw [double distance=2pt] (A1)--(B1)node[midway]{\tiny$\phantom{\vee}$};
\draw (A2)--(B2) node[midway]{\tiny$\wedge$};
\draw (A3)--(B3) node[midway]{\tiny$\wedge$};

\node at (C1) {$\times$};

\end{tikzpicture}%
}

\newcommand{\figLocalRuleIFiii}[1][]{
\begin{tikzpicture}[#1]
\coordinate(A1) at (-0.6,-0.3) {};
\coordinate(A2) at (0,-0.3) {};
\coordinate(A3) at (0.6,-0.3) {};
\coordinate(B1) at (-0.6,0.3) {};
\coordinate(B2) at (0,0.3) {};
\coordinate(B3) at (0.6,0.3) {};
\coordinate(C1) at (-0.3,0) {};
\coordinate(C2) at (0.3,0) {};

\draw (A1)--(A2);
\draw (A2)--(A3);
\draw (B1)--(B2);
\draw (B2)--(B3);

\draw [double distance=2pt] (A1)--(B1)node[midway]{\tiny$\phantom{\vee}$};
\draw [double distance=2pt] (A2)--(B2)node[midway]{\tiny$\phantom{\vee}$};
\draw (A3)--(B3) node[midway]{\tiny$\wedge$};

\node at (C2) {$\times$};

\end{tikzpicture}%
}

\newcommand{\figLocalRuleIFiv}[1][]{
\begin{tikzpicture}[#1]
\coordinate(A1) at (-0.6,-0.3) {};
\coordinate(A2) at (0,-0.3) {};
\coordinate(A3) at (0.6,-0.3) {};
\coordinate(B1) at (-0.6,0.3) {};
\coordinate(B2) at (0,0.3) {};
\coordinate(B3) at (0.6,0.3) {};
\coordinate(C1) at (-0.3,0) {};
\coordinate(C2) at (0.3,0) {};

\draw (A1)--(A2);
\draw (A2)--(A3);
\draw (B1)--(B2);
\draw (B2)--(B3);

\draw [double distance=2pt] (A1)--(B1)node[midway]{\tiny$\phantom{\vee}$};
\draw [double distance=2pt] (A2)--(B2)node[midway]{\tiny$\phantom{\vee}$};
\draw (A3)--(B3) node[midway]{\tiny$\vee$};

\node at (C1) {$\times$};

\end{tikzpicture}%
}

\newcommand{\figLocalRuleIIFi}[1][]{
\begin{tikzpicture}[#1]
\coordinate(A1) at (-0.6,-0.3) {};
\coordinate(A2) at (0,-0.3) {};
\coordinate(A3) at (0.6,-0.3) {};
\coordinate(B1) at (-0.6,0.3) {};
\coordinate(B2) at (0,0.3) {};
\coordinate(B3) at (0.6,0.3) {};
\coordinate(C1) at (-0.3,0) {};
\coordinate(C2) at (0.3,0) {};

\draw (A1)--(A2);
\draw (A2)--(A3);
\draw (B1)--(B2);
\draw (B2)--(B3);

\draw [double distance=2pt] (A1)--(B1)node[midway]{\tiny$\phantom{\vee}$};
\draw [double distance=2pt] (A2)--(B2)node[midway]{\tiny$\phantom{\vee}$};
\draw [double distance=2pt] (A3)--(B3)node[midway]{\tiny$\phantom{\vee}$};

\end{tikzpicture}%
}

\newcommand{\figLocalRuleIIFii}[1][]{
\begin{tikzpicture}[#1]

\coordinate(A1) at (-0.6,-0.3) {};
\coordinate(A2) at (0,-0.3) {};
\coordinate(A3) at (0.6,-0.3) {};
\coordinate(B1) at (-0.6,0.3) {};
\coordinate(B2) at (0,0.3) {};
\coordinate(B3) at (0.6,0.3) {};
\coordinate(C1) at (-0.3,0) {};
\coordinate(C2) at (0.3,0) {};

\draw (A1)--(A2);
\draw (A2)--(A3);
\draw (B1)--(B2);
\draw (B2)--(B3);

\draw [double distance=2pt] (A1)--(B1)node[midway]{\tiny$\phantom{\vee}$};
\draw (A2)--(B2) node[midway]{\tiny$\wedge$};
\draw (A3)--(B3) node[midway]{\tiny$\wedge$};

\node at (C1) {$\times$};

\end{tikzpicture}%
}

\newcommand{\figLocalRuleIIFiii}[1][]{
\begin{tikzpicture}[#1]
\coordinate(A1) at (-0.6,-0.3) {};
\coordinate(A2) at (0,-0.3) {};
\coordinate(A3) at (0.6,-0.3) {};
\coordinate(B1) at (-0.6,0.3) {};
\coordinate(B2) at (0,0.3) {};
\coordinate(B3) at (0.6,0.3) {};
\coordinate(C1) at (-0.3,0) {};
\coordinate(C2) at (0.3,0) {};

\draw (A1)--(A2);
\draw (A2)--(A3);
\draw (B1)--(B2);
\draw (B2)--(B3);

\draw [double distance=2pt] (A1)--(B1)node[midway]{\tiny$\phantom{\vee}$};
\draw [double distance=2pt] (A2)--(B2)node[midway]{\tiny$\phantom{\vee}$};
\draw (A3)--(B3) node[midway]{\tiny$\wedge$};

\node at (C2) {$\times$};

\end{tikzpicture}%
}

\newcommand{\figLocalRuleIIFiv}[1][]{
\begin{tikzpicture}[#1]
\coordinate(A1) at (-0.6,-0.3) {};
\coordinate(A2) at (0,-0.3) {};
\coordinate(A3) at (0.6,-0.3) {};
\coordinate(B1) at (-0.6,0.3) {};
\coordinate(B2) at (0,0.3) {};
\coordinate(B3) at (0.6,0.3) {};
\coordinate(C1) at (-0.3,0) {};
\coordinate(C2) at (0.3,0) {};

\draw (A1)--(A2);
\draw (A2)--(A3);
\draw (B1)--(B2);
\draw (B2)--(B3);

\draw (A1)--(B1) node[midway]{\tiny$\vee$};
\draw (A2)--(B2) node[midway]{\tiny$\vee$};
\draw (A3)--(B3) node[midway]{\tiny$\vee$};

\end{tikzpicture}%
}
\newcommand{\figLocalRuleIIFv}[1][]{
\begin{tikzpicture}[#1]
\coordinate(A1) at (-0.6,-0.3) {};
\coordinate(A2) at (0,-0.3) {};
\coordinate(A3) at (0.6,-0.3) {};
\coordinate(B1) at (-0.6,0.3) {};
\coordinate(B2) at (0,0.3) {};
\coordinate(B3) at (0.6,0.3) {};
\coordinate(C1) at (-0.3,0) {};
\coordinate(C2) at (0.3,0) {};

\draw (A1)--(A2);
\draw (A2)--(A3);
\draw (B1)--(B2);
\draw (B2)--(B3);

\draw (A1)--(B1) node[midway]{\tiny$\wedge$};
\draw (A2)--(B2) node[midway]{\tiny$\wedge$};
\draw (A3)--(B3) node[midway]{\tiny$\wedge$};

\end{tikzpicture}%
}

\newcommand{\figLocalRuleIIFvi}[1][]{
\begin{tikzpicture}[#1]
\coordinate(A1) at (-0.6,-0.3) {};
\coordinate(A2) at (0,-0.3) {};
\coordinate(A3) at (0.6,-0.3) {};
\coordinate(B1) at (-0.6,0.3) {};
\coordinate(B2) at (0,0.3) {};
\coordinate(B3) at (0.6,0.3) {};
\coordinate(C1) at (-0.3,0) {};
\coordinate(C2) at (0.3,0) {};

\draw (A1)--(A2);
\draw (A2)--(A3);
\draw (B1)--(B2);
\draw (B2)--(B3);

\draw (A1)--(B1) node[midway]{\tiny$\wedge$};
\draw [double distance=2pt] (A2)--(B2)node[midway]{\tiny$\phantom{\vee}$};
\draw (A3)--(B3) node[midway]{\tiny$\vee$};

\end{tikzpicture}%
}

\newcommand{\figCFIVLocalRuleI}[4][]{%
\begin{tikzpicture}[#1]
\draw[yshift=-1.6pt,ultra thick,color=cud-g1,fill=cud-g2]
(3.3,0.8)--(3.3,1.2)--(3.7,1.2)--(3.7,0.8)-- cycle;
\node[yshift=-1.6pt] at (3.5,1) {#2};
\draw[color=cud-g1,ultra thick,fill=cud-g2]
(2.4,0.8)--(2.4,1.2)--(2.8,1.2)--(2.8,0.8)-- cycle;
\node at (2.6,1) {#3};
\draw[yshift=1.6pt,ultra thick,color=cud-g1,fill=cud-g2]
(1.2,0.8)--(1.2,1.2)--(1.6,1.2)--(1.6,0.8)-- cycle;
\node[yshift=1.6pt] at (1.4,1) {#4};
\draw[yshift=-1.6pt,ultra thick,color=cud-b4]
(0,0)--(0.8,0)--(0.8,0.4)--(2.2,0.4)--(2.2,0.8)--(3.3,0.8)--(3.3,1.2)--(4,1.2);
\draw[yshift=-1.6pt,color=cud-a4]
(0,0)--(0.8,0)--(0.8,0.4)--(2.2,0.4)--(2.2,0.8)--(3.7,0.8)--(3.7,1.2)--(4,1.2);
\draw[ultra thick,color=cud-b1]
(0,0.4)--(1,0.4)--(1,0.8)--(2.4,0.8)--(2.4,1.2)--(4,1.2);
\draw[color=cud-a1]
(0,0.4)--(1,0.4)--(1,0.8)--(2.8,0.8)--(2.8,1.2)--(4,1.2);
\draw[yshift=1.6pt,ultra thick,color=cud-b3]
(0,0.8)--(1.2,0.8)--(1.2,1.2)--(4,1.2);
\draw[yshift=1.6pt,thin,color=cud-a3]
(0,0.8)--(1.6,0.8)--(1.6,1.2)--(4,1.2);
\end{tikzpicture}%
}

\newcommand{\figCFIVLocalRuleII}[4][]{%
\begin{tikzpicture}[#1]
\draw[yshift=-1.6pt,ultra thick,color=cud-g1,fill=cud-g2]
(2.4,0.4)--(2.4,0.8)--(2.8,0.8)--(2.8,0.4)-- cycle;
\node[yshift=-1.6pt] at (2.6,0.6) {#2};
\draw[ultra thick,color=cud-g1,fill=cud-g2]
(2.4,0.8)--(2.4,1.2)--(2.8,1.2)--(2.8,0.8)-- cycle;
\node at (2.6,1) {#3};
\draw[yshift=1.6pt,ultra thick,color=cud-g1,fill=cud-g2]
(1.2,0.8)--(1.2,1.2)--(1.6,1.2)--(1.6,0.8)-- cycle;
\node[yshift=1.6pt] at (1.4,1) {#4};
\draw[yshift=-1.6pt,ultra thick,color=cud-b4]
(0,0)--(0.8,0)--(0.8,0.4)--(2.4,0.4)--(2.4,0.8)--(3.7,0.8)--(3.7,1.2)--(4,1.2);
\draw[yshift=-1.6pt,color=cud-a4]
(0,0)--(0.8,0)--(0.8,0.4)--(2.8,0.4)--(2.8,0.8)--(3.7,0.8)--(3.7,1.2)--(4,1.2);
\draw[ultra thick,color=cud-b1]
(0,0.4)--(1,0.4)--(1,0.8)--(2.4,0.8)--(2.4,1.2)--(4,1.2);
\draw[color=cud-a1]
(0,0.4)--(1,0.4)--(1,0.8)--(2.8,0.8)--(2.8,1.2)--(4,1.2);
\draw[yshift=1.6pt,ultra thick,color=cud-b3]
(0,0.8)--(1.2,0.8)--(1.2,1.2)--(4,1.2);
\draw[yshift=1.6pt,color=cud-a3]
(0,0.8)--(1.6,0.8)--(1.6,1.2)--(4,1.2);
\end{tikzpicture}%
}

\newcommand{\figCFIVLocalRuleIII}[4][]{%
\begin{tikzpicture}[#1]
\draw[yshift=-1.6pt,ultra thick,color=cud-g1,fill=cud-g2]
(2.4,0.4)--(2.4,0.8)--(2.8,0.8)--(2.8,0.4)-- cycle;
\node[yshift=-1.6pt] at (2.6,0.6) {#2};
\draw[ultra thick,color=cud-g1,fill=cud-g2]
(1.2,0.4)--(1.2,0.8)--(1.6,0.8)--(1.6,0.4)-- cycle;
\node at (1.4,0.6) {#3};
\draw[yshift=1.6pt,ultra thick,color=cud-g1,fill=cud-g2]
(1.2,0.8)--(1.2,1.2)--(1.6,1.2)--(1.6,0.8)-- cycle;
\node[yshift=1.6pt] at (1.4,1) {#4};
\draw[yshift=-1.6pt,ultra thick,color=cud-b4]
(0,0)--(0.8,0)--(0.8,0.4)--(2.4,0.4)--(2.4,0.8)--(3.7,0.8)--(3.7,1.2)--(4,1.2);
\draw[yshift=-1.6pt,color=cud-a4]
(0,0)--(0.8,0)--(0.8,0.4)--(2.8,0.4)--(2.8,0.8)--(3.7,0.8)--(3.7,1.2)--(4,1.2);
\draw[ultra thick,color=cud-b1]
(0,0.4)--(1.2,0.4)--(1.2,0.8)--(2.8,0.8)--(2.8,1.2)--(4,1.2);
\draw[color=cud-a1]
(0,0.4)--(1.6,0.4)--(1.6,0.8)--(2.8,0.8)--(2.8,1.2)--(4,1.2);
\draw[yshift=1.6pt,ultra thick,color=cud-b3]
(0,0.8)--(1.2,0.8)--(1.2,1.2)--(4,1.2);
\draw[yshift=1.6pt,color=cud-a3]
(0,0.8)--(1.6,0.8)--(1.6,1.2)--(4,1.2);
\end{tikzpicture}%
}

\newcommand{\figCFIVLocalRuleIV}[4][]{%
\begin{tikzpicture}[#1]
\draw[yshift=-1.6pt,ultra thick,color=cud-g1,fill=cud-g2]
(1.2,0)--(1.2,0.4)--(1.6,0.4)--(1.6,0)-- cycle;
\node[yshift=-1.6pt] at (1.4,0.2) {#2};
\draw[ultra thick,color=cud-g1,fill=cud-g2]
(1.2,0.4)--(1.2,0.8)--(1.6,0.8)--(1.6,0.4)-- cycle;
\node at (1.4,0.6) {#3};
\draw[yshift=1.6pt,ultra thick,color=cud-g1,fill=cud-g2]
(1.2,0.8)--(1.2,1.2)--(1.6,1.2)--(1.6,0.8)-- cycle;
\node[yshift=1.6pt] at (1.4,1) {#4};
\draw[yshift=-1.6pt,ultra thick,color=cud-b4]
(0,0)--(1.2,0)--(1.2,0.4)--(2.2,0.4)--(2.2,0.8)--(3.7,0.8)--(3.7,1.2)--(4,1.2);
\draw[yshift=-1.6pt,color=cud-a4]
(0,0)--(1.6,0)--(1.6,0.4)--(2.2,0.4)--(2.2,0.8)--(3.7,0.8)--(3.7,1.2)--(4,1.2);
\draw[ultra thick,color=cud-b1]
(0,0.4)--(1.2,0.4)--(1.2,0.8)--(2.8,0.8)--(2.8,1.2)--(4,1.2);
\draw[color=cud-a1]
(0,0.4)--(1.6,0.4)--(1.6,0.8)--(2.8,0.8)--(2.8,1.2)--(4,1.2);
\draw[yshift=1.6pt,ultra thick,color=cud-b3]
(0,0.8)--(1.2,0.8)--(1.2,1.2)--(4,1.2);
\draw[yshift=1.6pt,color=cud-a3]
(0,0.8)--(1.6,0.8)--(1.6,1.2)--(4,1.2);
\end{tikzpicture}%
}

\newcommand{\figCFVLocalRuleI}[4][]{%
\begin{tikzpicture}[#1]
\draw[xshift=1.6pt,yshift=-1.6pt,ultra thick,color=cud-g1,fill=cud-g2]
(2.4,0.8)--(2.4,1.2)--(2.8,1.2)--(2.8,0.8)-- cycle;
\draw[thick,color=cud-b1,ultra thick,color=cud-g1]
(2.4,0.8)--(2.4,1.2)--(2.8,1.2)--(2.8,0.8)-- cycle;
\draw[xshift=-1.6pt,yshift=1.6pt,ultra thick,color=cud-g1]
(2.4,0.8)--(2.4,1.2)--(2.8,1.2)--(2.8,0.8)-- cycle;
\node at (2.6,1) {#4};
\draw[xshift=-1.6pt,yshift=1.6pt,ultra thick,color=cud-b3]
(0,0.8)--(2.8,0.8)--(2.8,1.2)--(4,1.2);
\draw[xshift=-1.6pt,yshift=1.6pt,color=cud-a3]
(0,0.8)--(2.4,0.8)--(2.4,1.2)--(4,1.2);
\draw[ultra thick,color=cud-b1]
(0,0.4)--(1.6,0.4)--(1.6,0.8)--(2.8,0.8)--(2.8,1.2)--(4,1.2);
\draw[color=cud-a1]
(0,0.4)--(1.6,0.4)--(1.6,0.8)--(2.4,0.8)--(2.4,1.2)--(4,1.2);
\draw[xshift=1.6pt,yshift=-1.6pt,ultra thick,color=cud-b4]
(0,0)--(0.8,0)--(0.8,0.4)--(2.2,0.4)--(2.2,0.8)--(2.8,0.8)--(2.8,1.2)--(4,1.2);
\draw[xshift=1.6pt,yshift=-1.6pt,color=cud-a4]
(0,0)--(0.8,0)--(0.8,0.4)--(2.2,0.4)--(2.2,0.8)--(2.4,0.8)--(2.4,1.2)--(4,1.2);
\end{tikzpicture}%
}

\newcommand{\figCFVLocalRuleII}[4][]{%
\begin{tikzpicture}[#1]
\draw[xshift=-1.6pt,yshift=1.6pt,ultra thick,color=cud-g1,fill=cud-g2]
(2.4,0.8)--(2.4,1.2)--(2.8,1.2)--(2.8,0.8)-- cycle;
\node[xshift=1.6pt,yshift=-1.6pt] at (2.4,1) {#2};
\draw[ultra thick,color=cud-g1,fill=cud-g2]
(2.4,0.8)--(2.4,1.2)--(2.8,1.2)--(2.8,0.8)-- cycle;
\node at (2.6,1) {#3};
\draw[yshift=-1.6pt,thick,color=cud-g1,fill=cud-g2]
(2.2,0.4)--(2.2,0.8)--(2.6,0.8)--(2.6,0.4)-- cycle;
\node[yshift=-1.6pt] at (2.4,0.6) {#4};
\draw[xshift=-1.6pt,yshift=1.6pt,ultra thick,color=cud-b3]
(0,0.8)--(2.8,0.8)--(2.8,1.2)--(4,1.2);
\draw[xshift=-1.6pt,yshift=1.6pt,color=cud-a3]
(0,0.8)--(2.4,0.8)--(2.4,1.2)--(4,1.2);
\draw[ultra thick,color=cud-b1]
(0,0.4)--(1.6,0.4)--(1.6,0.8)--(2.8,0.8)--(2.8,1.2)--(4,1.2);
\draw[color=cud-a1]
(0,0.4)--(1.6,0.4)--(1.6,0.8)--(2.4,0.8)--(2.4,1.2)--(4,1.2);
\draw[yshift=-1.6pt,ultra thick,color=cud-b4]
(0,0)--(0.8,0)--(0.8,0.4)--(2.6,0.4)--(2.6,0.8)--(3.6,0.8)--(3.6,1.2)--(4,1.2);
\draw[yshift=-1.6pt,color=cud-a4]
(0,0)--(0.8,0)--(0.8,0.4)--(2.2,0.4)--(2.2,0.8)--(3.6,0.8)--(3.6,1.2)--(4,1.2);
\end{tikzpicture}%
}

\newcommand{\figCFVLocalRuleIII}[4][]{%
\begin{tikzpicture}[#1]
\draw[yshift=1.6pt,ultra thick,color=cud-g1,fill=cud-g2]
(2.4,0.8)--(2.4,1.2)--(2.8,1.2)--(2.8,0.8)-- cycle;
\node[yshift=1.6pt] at (2.6,1) {#2};
\draw[ultra thick,color=cud-g1,fill=cud-g2]
(1.6,0.4)--(1.6,0.8)--(2,0.8)--(2,0.4)-- cycle;
\node at (1.8,0.6) {#3};
\draw[xshift=1.6pt,yshift=-1.6pt,ultra thick,color=cud-g1,fill=cud-g2]
(1.6,0.4)--(1.6,0.8)--(2,0.8)--(2,0.4)-- cycle;
\node[xshift=1.6pt,yshift=-1.6pt] at (1.8,0.6) {#4};
\draw[yshift=1.6pt,ultra thick,color=cud-b3]
(0,0.8)--(2.8,0.8)--(2.8,1.2)--(4,1.2);
\draw[yshift=1.6pt,color=cud-a3]
(0,0.8)--(2.4,0.8)--(2.4,1.2)--(4,1.2);
\draw[ultra thick,color=cud-b1]
(0,0.4)--(2,0.4)--(2,0.8)--(3.4,0.8)--(3.4,1.2)--(4,1.2);
\draw[color=cud-a1]
(0,0.4)--(1.6,0.4)--(1.6,0.8)--(3.4,0.8)--(3.4,1.2)--(4,1.2);
\draw[xshift=1.6pt,yshift=-1.6pt,ultra thick,color=cud-b4]
(0,0)--(0.8,0)--(0.8,0.4)--(2.0,0.4)--(2,0.8)--(3.6,0.8)--(3.6,1.2)--(4,1.2);
\draw[xshift=1.6pt,yshift=-1.6pt,color=cud-a4]
(0,0)--(0.8,0)--(0.8,0.4)--(1.6,0.4)--(1.6,0.8)--(3.6,0.8)--(3.6,1.2)--(4,1.2);
\end{tikzpicture}%
}

\newcommand{\figCFVLocalRuleIV}[4][]{%
\begin{tikzpicture}[#1]
\draw[yshift=-1.6pt,ultra thick,color=cud-g1,fill=cud-g2]
(0.8,0)--(0.8,0.4)--(1.2,0.4)--(1.2,0)-- cycle;
\node[yshift=-1.6pt] at (1,0.2) {#2};
\draw[ultra thick,color=cud-g1,fill=cud-g2]
(1.6,0.4)--(1.6,0.8)--(2,0.8)--(2,0.4)-- cycle;
\node at (1.8,0.6) {#3};
\draw[yshift=1.6pt,ultra thick,color=cud-g1,fill=cud-g2]
(2.4,0.8)--(2.4,1.2)--(2.8,1.2)--(2.8,0.8)-- cycle;
\node[yshift=1.6pt] at (2.6,1) {#4};
\draw[yshift=-1.6pt,ultra thick,color=cud-b4]
(0,0)--(1.2,0)--(1.2,0.4)--(3.2,0.4)--(3.2,0.8)--(3.6,0.8)--(3.6,1.2)--(4,1.2);
\draw[yshift=-1.6pt,color=cud-a4]
(0,0)--(0.8,0)--(0.8,0.4)--(3.2,0.4)--(3.2,0.8)--(3.6,0.8)--(3.6,1.2)--(4,1.2);
\draw[ultra thick,color=cud-b1]
(0,0.4)--(2,0.4)--(2,0.8)--(3.4,0.8)--(3.4,1.2)--(4,1.2);
\draw[color=cud-a1]
(0,0.4)--(1.6,0.4)--(1.6,0.8)--(3.4,0.8)--(3.4,1.2)--(4,1.2);
\draw[yshift=1.6pt,ultra thick,color=cud-b3]
(0,0.8)--(2.8,0.8)--(2.8,1.2)--(4,1.2);
\draw[yshift=1.6pt,color=cud-a3]
(0,0.8)--(2.4,0.8)--(2.4,1.2)--(4,1.2);
\end{tikzpicture}%
}

\newcommand{\figCFVILocalRuleI}[4][]{%
\begin{tikzpicture}[#1]
\draw[yshift=1.6pt,ultra thick,color=cud-g1,fill=cud-g2]
(1.2,0.8)--(1.2,1.2)--(1.6,1.2)--(1.6,0.8)-- cycle;
\node[yshift=1.6pt] at (1.4,1) {#2};
\draw[yshift=-1.6pt,ultra thick,color=cud-g1,fill=cud-g2]
(2.2,0.4)--(2.2,0.8)--(2.6,0.8)--(2.6,0.4)-- cycle;
\node[yshift=-1.6pt] at (2.4,0.6) {#4};
\draw[yshift=1.6pt,ultra thick,color=cud-b3]
(0,0.8)--(1.6,0.8)--(1.6,1.2)--(4,1.2);
\draw[yshift=1.6pt,color=cud-a3]
(0,0.8)--(1.2,0.8)--(1.2,1.2)--(4,1.2);
\draw[ultra thick,color=cud-b1]
(0,0.4)--(1,0.4)--(1,0.8)--(2.8,0.8)--(2.8,1.2)--(4,1.2);
\draw[color=cud-a1]
(0,0.4)--(1,0.4)--(1,0.8)--(2.8,0.8)--(2.8,1.2)--(4,1.2);
\draw[yshift=-1.6pt,ultra thick,color=cud-b4]
(0,0.4)--(2.2,0.4)--(2.2,0.8)--(3.7,0.8)--(3.7,1.2)--(4,1.2);
\draw[yshift=-1.6pt,color=cud-a4]
(0,0.4)--(2.6,0.4)--(2.6,0.8)--(3.7,0.8)--(3.7,1.2)--(4,1.2);
\end{tikzpicture}%
}

\newcommand{\figSummaryDominoAtABupper}[1][]{
\begin{tikzpicture}[#1]
\coordinate(a0) at (1.5,-0.75) {};
\coordinate(a1) at (2,-0.75) {};
\coordinate(a2) at (3.5,-0.75) {};
\coordinate(a3) at (5,-0.75) {};
\coordinate(a4) at (5.5,-0.75) {};
\coordinate(b0) at (1.5,0.75) {};
\coordinate(b1) at (2,0.75) {};
\coordinate(b2) at (3.5,0.75) {};
\coordinate(b3) at (5,0.75) {};
\coordinate(b4) at (5.5,0.75) {};
\coordinate(c1) at (2,-1.25) {};
\coordinate(c2) at (3.5,-1.25) {};
\coordinate(c3) at (5,-1.25) {};
\coordinate(d1) at (2,1.25) {};
\coordinate(d2) at (3.5,1.25) {};
\coordinate(d3) at (5,1.25) {};

\draw[thin,densely dotted](a0) node[anchor=east] {\tiny $a$} -- (a4);
\draw[thin,densely dotted](b0) node[anchor=east] {\tiny $a+1$} -- (b4);
\draw[thin,densely dotted](c1) node {\tiny $2b$} -- (d1);
\draw[thin,densely dotted](c2) node {\tiny $2b+1$} -- (d2);
\draw[thin,densely dotted](c3) node {\tiny $2b+2$} -- (d3);

\draw[line width=7pt,color=cud-b4a,opacity=0.5, rounded corners=0.5pt,line cap=round]
(b1) -- (b2) -- (b3) -- (a3);

\node[circle,draw=cud-g4,fill=cud-g4,inner sep=1pt,outer sep=0pt] (A1) at (a1) {};
\node[circle,draw=cud-g4,fill=cud-g4,inner sep=1pt,outer sep=0pt] (A2) at (a2) {};
\node[circle,draw=cud-g4,fill=cud-g4,inner sep=1pt,outer sep=0pt] (A3) at (a3) {};

\node[circle,draw=cud-g4,fill=cud-g4,inner sep=1pt,outer sep=0pt] (B1) at (b1) {};
\node[circle,draw=cud-g4,fill=cud-g4,inner sep=1pt,outer sep=0pt] (B2) at (b2) {};
\node[circle,draw=cud-g4,fill=cud-g4,inner sep=1pt,outer sep=0pt] (B3) at (b3) {};

\draw[->] (A1)--(A2);
\draw[->] (A2)--(A3);
\draw[->] (B1)--(B2) node[midway,above,color=cud-a4]{\small$\lP^{(b)}$};
\draw[->] (B2)--(B3) node[midway,above,color=cud-a4]{\small$\rP^{(b)}$};
\draw[->] (A3)--(B3) node[midway,right,color=cud-a4]{\small$Q^{b}$};
\draw[->] (A1)--(B1);
\draw[->] (A3)--(B3);
\draw[->] (A1)--(B1);

\end{tikzpicture}%
}

\newcommand{\figSummaryDominoAtABlower}[1][]{
\begin{tikzpicture}[#1]
\coordinate(a0) at (1.5,-0.75) {};
\coordinate(a1) at (2,-0.75) {};
\coordinate(a2) at (3.5,-0.75) {};
\coordinate(a3) at (5,-0.75) {};
\coordinate(a4) at (5.5,-0.75) {};
\coordinate(b0) at (1.5,0.75) {};
\coordinate(b1) at (2,0.75) {};
\coordinate(b2) at (3.5,0.75) {};
\coordinate(b3) at (5,0.75) {};
\coordinate(b4) at (5.5,0.75) {};
\coordinate(c1) at (2,-1.25) {};
\coordinate(c2) at (3.5,-1.25) {};
\coordinate(c3) at (5,-1.25) {};
\coordinate(d1) at (2,1.25) {};
\coordinate(d2) at (3.5,1.25) {};
\coordinate(d3) at (5,1.25) {};
\coordinate(m2) at (3.5,0) {};

\draw[thin,densely dotted](a0) node[anchor=east] {\tiny $a$} -- (a4);
\draw[thin,densely dotted](b0) node[anchor=east] {\tiny $a+1$} -- (b4);
\draw[thin,densely dotted](c1) node {\tiny $2b$} -- (d1);
\draw[thin,densely dotted](c2) node {\tiny $2b+1$} -- (d2);
\draw[thin,densely dotted](c3) node {\tiny $2b+2$} -- (d3);

\draw[line width=7pt,color=cud-b1a,opacity=0.5, rounded corners=0.5pt,line cap=round]
(b1) -- (a1) -- (a2) -- (a3);

\node[circle,draw=cud-g4,fill=cud-g4,inner sep=1pt,outer sep=0pt] (A1) at (a1) {};
\node[circle,draw=cud-g4,fill=cud-g4,inner sep=1pt,outer sep=0pt] (A2) at (a2) {};
\node[circle,draw=cud-g4,fill=cud-g4,inner sep=1pt,outer sep=0pt] (A3) at (a3) {};

\node[circle,draw=cud-g4,fill=cud-g4,inner sep=1pt,outer sep=0pt] (B1) at (b1) {};
\node[circle,draw=cud-g4,fill=cud-g4,inner sep=1pt,outer sep=0pt] (B2) at (b2) {};
\node[circle,draw=cud-g4,fill=cud-g4,inner sep=1pt,outer sep=0pt] (B3) at (b3) {};

\draw[->] (A1)--(A2) node[midway,below,color=cud-a1]{\small$\lP^{(b)}$};
\draw[->] (A2)--(A3) node[midway,below,color=cud-a1]{\small$\rP^{(b)}$};
\draw[->] (B1)--(B2);
\draw[->] (B2)--(B3);
\draw[->] (A3)--(B3);
\draw[->] (A1)--(B1) node[midway,left,color=cud-a1]{\small$Q^{(b-1)}$};
\draw[->] (A3)--(B3);
\draw[->] (A1)--(B1);

\path (A2)--(B2) node[midway](M2){};
\node[draw=cud-b6,fill=cud-b6,circle,outer sep=0pt,inner sep=1pt] (T) at (M2) {\small $\theta$};
\node[color=cud-a3,anchor=west] at ([xshift=0.5em]T){$M_{b}$};
\end{tikzpicture}%
}

\newcommand{\figSummaryDominoesConditionVI}[1][]{
\begin{tikzpicture}[#1]
\coordinate(a0) at (1.5,-0.75) {};
\coordinate(a1) at (2,-0.75) {};
\coordinate(a2) at (3.5,-0.75) {};
\coordinate(a3) at (5,-0.75) {};
\coordinate(a4) at (6.5,-0.75) {};
\coordinate(a5) at (8,-0.75) {};
\coordinate(a6) at (9.5,-0.75) {};
\coordinate(b0) at (1.5,0.75) {};
\coordinate(b1) at (2,0.75) {};
\coordinate(b2) at (3.5,0.75) {};
\coordinate(b3) at (5,0.75) {};
\coordinate(b4) at (6.5,0.75) {};
\coordinate(b5) at (8,0.75) {};
\coordinate(b6) at (9.5,0.75) {};
\coordinate(c1) at (2,-1.25) {};
\coordinate(c2) at (3.5,-1.25) {};
\coordinate(c3) at (5,-1.25) {};
\coordinate(c4) at (6.5,-1.25) {};
\coordinate(c5) at (8,-1.25) {};
\coordinate(d1) at (2,1.25) {};
\coordinate(d2) at (3.5,1.25) {};
\coordinate(d3) at (5,1.25) {};
\coordinate(d4) at (6.5,1.25) {};
\coordinate(d5) at (8,1.25) {};

\draw[thin,densely dotted](a0) node[anchor=east] {\tiny $a$} -- (a6);
\draw[thin,densely dotted](b0) node[anchor=east] {\tiny $a+1$} -- (b6);
\draw[thin,densely dotted](c1) node {\tiny $2b$} -- (d1);
\draw[thin,densely dotted](c2) -- (d2);
\draw[thin,densely dotted](c3) -- (d3);
\draw[thin,densely dotted](c4) -- (d4);
\draw[thin,densely dotted](c5) -- (d5);

\draw[line width=7pt,color=cud-b1a,opacity=0.5, rounded corners=0.5pt,line cap=round]
(b1) -- (a1);

\node[circle,draw=cud-g4,fill=cud-g4,inner sep=1pt,outer sep=0pt] (A1) at (a1) {};
\node[circle,draw=cud-g4,fill=cud-g4,inner sep=1pt,outer sep=0pt] (A2) at (a2) {};
\node[circle,draw=cud-g4,fill=cud-g4,inner sep=1pt,outer sep=0pt] (A3) at (a3) {};
\node[circle,draw=cud-g4,fill=cud-g4,inner sep=1pt,outer sep=0pt] (A4) at (a4) {};
\node[circle,draw=cud-g4,fill=cud-g4,inner sep=1pt,outer sep=0pt] (A5) at (a5) {};
\node
(A6) at (a6) {};

\node[circle,draw=cud-g4,fill=cud-g4,inner sep=1pt,outer sep=0pt] (B1) at (b1) {};
\node[circle,draw=cud-g4,fill=cud-g4,inner sep=1pt,outer sep=0pt] (B2) at (b2) {};
\node[circle,draw=cud-g4,fill=cud-g4,inner sep=1pt,outer sep=0pt] (B3) at (b3) {};
\node[circle,draw=cud-g4,fill=cud-g4,inner sep=1pt,outer sep=0pt] (B4) at (b4) {};
\node[circle,draw=cud-g4,fill=cud-g4,inner sep=1pt,outer sep=0pt] (B5) at (b5) {};
\node
(B6) at (b6) {};

\draw[->] (A1)--(A2);
\draw[->] (A2)--(A3);
\draw[->] (A3)--(A4);
\draw[->] (A4)--(A5);
\draw[->] (A5)--(A6);
\draw[->] (B1)--(B2);
\draw[->] (B2)--(B3);
\draw[->] (B3)--(B4);
\draw[->] (B4)--(B5);
\draw[->] (B5)--(B6);
\draw[->] (A1)--(B1) node[midway,left,color=cud-a1]{\small$Q^{(b-1)}_{\pm 1}$};
\draw[->] (A3)--(B3);
\draw[->] (A5)--(B5);

\path (A2)--(B2) node[midway]{$0$};
\path (A4)--(B4) node[midway]{$0$};
\path (A6)--(B6) node[midway]{$\cdots$};

\end{tikzpicture}%
}

\newcommand{\figSimpleGrowthDiagram}[1][]{
\begin{tikzpicture}[#1]
\foreach \y in {0,1,...,11}
{
\foreach \x in {0,1,...,9}
{
\coordinate(P\y_\x) at (\x,\y) {};}
}

\foreach \y in {0,1,...,5}{
 \draw(P\y_0)--(P\y_6);
}
\foreach \x in {0,1,...,6}{
 \draw(P0_\x)--(P5_\x);
}

\foreach \x in {1,2,...,5}{
 \node[anchor=south] at (P5_\x){$\lambda^{(\x)}$};
 \node[circle,draw=cud-g4,fill=cud-g4,inner sep=1pt,outer sep=0pt] at (P5_\x){};
}
\foreach \y in {1,2,...,4}{
 \node[anchor=west] at (P\y_6){$O^{(\y)}$};
 \node[circle,draw=cud-g4,fill=cud-g4,inner sep=1pt,outer sep=0pt] at (P\y_6){};
}
 \node[anchor=south west] at (P5_6){$\lambda^{(\bar 3)}=O^{(5)}$};
 \node[circle,draw=cud-g4,fill=cud-g4,inner sep=1pt,outer sep=0pt] at (P5_6){};

\node [anchor=north,outer sep=3ex] at (P0_1) {\tiny $\el=1$};
\node [anchor=north,outer sep=3ex] at (P0_3) {\tiny $\el=2$};
\node [anchor=north,outer sep=3ex] at (P0_5) {\tiny $\el=3$};

\path (P0_0)
--(P0_1) node[midway,anchor=north,outer sep=1ex]{\tiny $\smash{1}$}
--(P0_2) node[midway,anchor=north,outer sep=1ex]{\tiny $\smash{\bar 1}$}
--(P0_3) node[midway,anchor=north,outer sep=1ex]{\tiny $\smash{2}$}
--(P0_4) node[midway,anchor=north,outer sep=1ex]{\tiny $\smash{\bar 2}$}
--(P0_5) node[midway,anchor=north,outer sep=1ex]{\tiny $\smash{3}$}
--(P0_6) node[midway,anchor=north,outer sep=1ex]{\tiny $\smash{\bar 3}$}
 ;

\path (P0_0)
--(P1_0) node[midway,anchor=east]{\tiny $1$}
--(P2_0) node[midway,anchor=east]{\tiny $2$}
--(P3_0) node[midway,anchor=east]{\tiny $3$}
--(P4_0) node[midway,anchor=east]{\tiny $4$}
--(P5_0) node[midway,anchor=east]{\tiny $5$}
 ;

\end{tikzpicture}%
}

\newcommand{\figInductionStepT}[1][]{
\begin{tikzpicture}[#1]
\foreach \x in {1,2,...,9}
{
\foreach \y in {1,2,...,7}
{
             \coordinate (P_\y_\x) at (1.2*\x,0.6*\y) {};             
}
}

\draw[line width=2ex,fill=cud-b1,color=cud-b4, rounded corners=0.5pt,line cap=round]
(P_6_3)--(P_6_4)--(P_4_4)--(P_4_6)--(P_2_6)--(P_2_7)--(P_1_7)--(P_1_4)--(P_2_4)
--(P_2_3)--cycle;

\draw[line width=0ex,fill=cud-b2,color=cud-b2]
(P_6_3)--(P_6_4)--(P_4_4)--(P_4_6)--(P_1_6)--(P_1_4)--(P_2_4)
--(P_2_3)--cycle;

\draw[line width=0ex,fill=cud-b1,color=cud-b1]
(P_2_6) -- (P_2_7) -- (P_1_7)--(P_1_6)--cycle;

\draw[line width=2pt, dotted, color=cud-a3]
(P_6_3)--(P_6_4)--(P_4_4)--(P_4_6)--(P_2_6);
\draw[line width=2pt, dotted, color=cud-a4] (P_2_6) -- (P_2_7) -- (P_1_7);
\draw[line width=2pt, dotted, color=cud-a1] (P_2_6) -- (P_1_6) -- (P_1_7);
\path (P_1_6)--(P_2_7) node[midway]{\small $\theta$};

\node[circle,fill=cud-g4,draw=cud-g4,inner sep=1pt,outer sep=0pt] at (P_1_6) {};
\node[anchor=north east,outer sep=0pt,inner sep=2pt] at (P_1_6) {\tiny $(a,2b)$};
\foreach \x in {4,5}
{\node[circle,fill=cud-g4,draw=cud-g4,inner sep=1pt,outer sep=0pt] at (P_1_\x) {};}
\foreach \x in {3,4,5}
{\node[circle,fill=cud-g4,draw=cud-g4,inner sep=1pt,outer sep=0pt] at (P_2_\x) {};}
\foreach \x in {3,4,5}
{\node[circle,fill=cud-g4,draw=cud-g4,inner sep=1pt,outer sep=0pt] at (P_3_\x) {};}
\foreach \x in {3}
{\node[circle,fill=cud-g4,draw=cud-g4,inner sep=1pt,outer sep=0pt] at (P_4_\x) {};}
\foreach \x in {3}
{\node[circle,fill=cud-g4,draw=cud-g4,inner sep=1pt,outer sep=0pt] at (P_5_\x) {};}

\end{tikzpicture}%
}

\newcommand{\figInductionStepB}[1][]{
\begin{tikzpicture}[#1]
\foreach \x in {1,2,...,9}
{
\foreach \y in {1,2,...,7}
{
             \coordinate (P_\y_\x) at (1.2*\x,0.6*\y) {};             
}
}

\draw[line width=2ex,fill=cud-b1,color=cud-b4, rounded corners=0.5pt,line cap=round]
(P_6_3)--(P_6_4)--(P_4_4)--(P_4_6)--(P_2_6)--(P_2_7)--(P_1_7)--(P_1_4)--(P_2_4)--(P_2_3)--cycle;

\draw[line width=0ex,fill=cud-b2,color=cud-b2]
(P_6_3)--(P_6_4)--(P_4_4)--(P_4_6)--(P_1_6)--(P_1_4)--(P_2_4)--(P_2_3)--cycle;

\draw[line width=0ex,fill=cud-b1,color=cud-b1]
(P_2_6) -- (P_2_7) -- (P_1_7)--(P_1_6)--cycle;

\draw[line width=2pt, dotted, color=cud-a3]
(P_6_3)--(P_6_4)--(P_4_4)--([xshift=-1pt]P_4_6)--([xshift=-1pt]P_1_6);
\draw[line width=2pt, dotted, color=cud-a4]
(P_1_6)--(P_1_4)--(P_2_4)--(P_2_3)--(P_6_3);

\draw[line width=2pt, dotted, color=cud-a1] ([xshift=1pt]P_2_6) -- ([xshift=1pt]P_1_6) -- (P_1_7);
\path (P_1_6)--(P_2_7) node[midway]{\small $\omega(a,b)$};

\node[circle,fill=cud-g4,draw=cud-g4,inner sep=1pt,outer sep=0pt] at (P_1_6) {};
\node[anchor=north east,outer sep=0pt,inner sep=2pt] at (P_1_6) {\tiny $(a,2b)$};

\foreach \x in {4,5}
{\node[circle,fill=cud-g4,draw=cud-g4,inner sep=1pt,outer sep=0pt] at (P_1_\x) {};}
\foreach \x in {3,4,5}
{\node[circle,fill=cud-g4,draw=cud-g4,inner sep=1pt,outer sep=0pt] at (P_2_\x) {};}
\foreach \x in {3,4,5}
{\node[circle,fill=cud-g4,draw=cud-g4,inner sep=1pt,outer sep=0pt] at (P_3_\x) {};}
\foreach \x in {3}
{\node[circle,fill=cud-g4,draw=cud-g4,inner sep=1pt,outer sep=0pt] at (P_4_\x) {};}
\foreach \x in {3}
{\node[circle,fill=cud-g4,draw=cud-g4,inner sep=1pt,outer sep=0pt] at (P_5_\x) {};}

\end{tikzpicture}%
}

\newcommand{\figInductionStepTM}[1][]{
\begin{tikzpicture}[#1]
\foreach \x in {1,2,...,9}
{
\foreach \y in {1,2,...,7}
{
             \coordinate (P_\y_\x) at (1.2*\x,0.6*\y) {};             
}
}

\node[anchor=north east,outer sep=0pt,inner sep=2pt] at (P_1_6) {\tiny $\phantom{(a,2b)}$};

\draw[line width=2ex,fill=cud-b1,color=cud-b4, rounded corners=0.5pt,line cap=round]
(P_6_3)--(P_6_4)--(P_5_4)--(P_5_5)--(P_4_5)--(P_4_6)--(P_2_6)--(P_1_6)--(P_1_4)--(P_2_4)--(P_2_3)--cycle;

\draw[line width=0ex,fill=cud-b2,color=cud-b2]
(P_6_3)--(P_6_4)--(P_4_4)--(P_4_6)--(P_1_6)--(P_1_4)--(P_2_4)--(P_2_3)--cycle;

\draw[line width=0ex,fill=cud-b1,color=cud-b1]
(P_5_4) -- (P_5_5) -- (P_4_5)--(P_4_4)--cycle;

\draw[line width=2pt, dotted, color=cud-a3]
(P_6_3)--(P_6_4)--(P_5_4);
\draw[line width=2pt, dotted, color=cud-a3] (P_4_5)--(P_4_6)--(P_1_6);
\draw[line width=2pt, dotted, color=cud-a4] (P_5_4) -- (P_5_5) -- (P_4_5);
\draw[line width=2pt, dotted, color=cud-a1] (P_5_4) -- (P_4_4) -- (P_4_5);
\path (P_4_4)--(P_5_5) node[midway]{\small $\theta$};

\node[circle,fill=cud-g4,draw=cud-g4,inner sep=1pt,outer sep=0pt] at (P_4_4) {};
\node[anchor=north east,outer sep=0pt,inner sep=2pt] at (P_4_4) {\tiny $(a,2b)$};
\foreach \x in {4,5}
{\node[circle,fill=cud-g4,draw=cud-g4,inner sep=1pt,outer sep=0pt] at (P_1_\x) {};}
\foreach \x in {3,4,5}
{\node[circle,fill=cud-g4,draw=cud-g4,inner sep=1pt,outer sep=0pt] at (P_2_\x) {};}
\foreach \x in {3,4,5}
{\node[circle,fill=cud-g4,draw=cud-g4,inner sep=1pt,outer sep=0pt] at (P_3_\x) {};}
\foreach \x in {3}
{\node[circle,fill=cud-g4,draw=cud-g4,inner sep=1pt,outer sep=0pt] at (P_4_\x) {};}
\foreach \x in {3}
{\node[circle,fill=cud-g4,draw=cud-g4,inner sep=1pt,outer sep=0pt] at (P_5_\x) {};}

\end{tikzpicture}%
}

\newcommand{\figInductionStepTLegend}[1][]{
\begin{tikzpicture}[#1]
\foreach \x in {1,2,...,9}
{
\foreach \y in {1,2,...,7}
{
             \coordinate (P_\y_\x) at (1.2*\x,0.6*\y) {};             
}
}
\draw[line width=3ex, color=cud-b4, rounded corners=0.5pt,line cap=round]
([xshift=-1em]P_7_7)--([xshift=1em]P_7_7);
\node at (P_7_7) {$S(R)$};

\draw[line width=3ex, color=cud-b2, rounded corners=0.5pt,line cap=round]
([xshift=-1em,yshift=-4ex]P_7_7)--([xshift=1em,yshift=-4ex]P_7_7);
\node at ([yshift=-4ex]P_7_7) {$S(R')$};

\draw[line width=3ex, color=cud-b1, rounded corners=0.5pt,line cap=round]
([xshift=-1em,yshift=-8ex]P_7_7)--([xshift=1em,yshift=-8ex]P_7_7);
\node at ([yshift=-8ex]P_7_7) {$\Xi_{a,b}$};

\draw[line width=2pt, color=cud-a3,dotted]
([xshift=-1.5em]P_3_7)--([xshift=-0.5em]P_3_7);
\node[anchor=west] at ([xshift=-0.5em]P_3_7) {$\hat\partial(R)\cap \hat\partial(R')$};

\draw[line width=2pt, color=cud-a4,dotted]
([xshift=-1.5em,yshift=-4ex]P_3_7)--([xshift=-0.5em,yshift=-4ex]P_3_7);
\node[anchor=west] at ([xshift=-0.5em,yshift=-4ex]P_3_7) {$\hat\partial(\Xi_{a,b})$};

\draw[line width=2pt, color=cud-a1,dotted]
([xshift=-1.5em,yshift=-8ex]P_3_7)--([xshift=-0.5em,yshift=-8ex]P_3_7);
\node[anchor=west] at ([xshift=-0.5em,yshift=-8ex]P_3_7) {$\check\partial(\Xi_{a,b})$};
\end{tikzpicture}%
}

\newcommand{\figInductionStepBM}[1][]{
\begin{tikzpicture}[#1]
\foreach \x in {1,2,...,9}
{
\foreach \y in {1,2,...,7}
{
             \coordinate (P_\y_\x) at (1.2*\x,0.6*\y) {};             
}
}

\node[anchor=north east,outer sep=0pt,inner sep=2pt] at (P_1_6) {\tiny $\phantom{(a,2b)}$};

\draw[line width=2ex,fill=cud-b1,color=cud-b4, rounded corners=0.5pt,line cap=round]
(P_6_3)--(P_6_4)--(P_5_4)--(P_5_5)--(P_4_5)--(P_4_6)--(P_2_6)--(P_1_6)--(P_1_4)--(P_2_4)--(P_2_3)--cycle;

\draw[line width=0ex,fill=cud-b2,color=cud-b2]
(P_6_3)--(P_6_4)--(P_4_4)--(P_4_6)--(P_1_6)--(P_1_4)--(P_2_4)--(P_2_3)--cycle;

\draw[line width=0ex,fill=cud-b1,color=cud-b1]
(P_5_4) -- (P_5_5) -- (P_4_5)--(P_4_4)--cycle;

\draw[line width=2pt, dotted, color=cud-a3]
(P_6_3)--([xshift=-1pt]P_6_4)--([xshift=-1pt,yshift=-1pt]P_4_4)--([yshift=-1pt]P_4_6)--(P_1_6);
\draw[line width=2pt, dotted, color=cud-a4] (P_1_6)--(P_1_4)--(P_2_4)--(P_2_3)--(P_6_3);

\draw[line width=2pt, dotted, color=cud-a1] ([xshift=1pt]P_5_4) -- ([xshift=1pt,yshift=1pt]P_4_4) -- ([yshift=1pt]P_4_5);
\path (P_4_4)--(P_5_5) node[midway]{\small $\omega(a,b)$};

\node[circle,fill=cud-g4,draw=cud-g4,inner sep=1pt,outer sep=0pt] at (P_4_4) {};
\node[anchor=north east,outer sep=0pt,inner sep=2pt] at (P_4_4) {\tiny $(a,2b)$};

\foreach \x in {4,5}
{\node[circle,fill=cud-g4,draw=cud-g4,inner sep=1pt,outer sep=0pt] at (P_1_\x) {};}
\foreach \x in {3,4,5}
{\node[circle,fill=cud-g4,draw=cud-g4,inner sep=1pt,outer sep=0pt] at (P_2_\x) {};}
\foreach \x in {3,4,5}
{\node[circle,fill=cud-g4,draw=cud-g4,inner sep=1pt,outer sep=0pt] at (P_3_\x) {};}
\foreach \x in {3}
{\node[circle,fill=cud-g4,draw=cud-g4,inner sep=1pt,outer sep=0pt] at (P_4_\x) {};}
\foreach \x in {3}
{\node[circle,fill=cud-g4,draw=cud-g4,inner sep=1pt,outer sep=0pt] at (P_5_\x) {};}

\end{tikzpicture}%
}

\newcommand{\figInductionStepBLegend}[1][]{
\begin{tikzpicture}[#1]
\foreach \x in {1,2,...,9}
{
\foreach \y in {1,2,...,7}
{
             \coordinate (P_\y_\x) at (1.2*\x,0.6*\y) {};             
}
}
\draw[line width=3ex, color=cud-b4, rounded corners=0.5pt,line cap=round]
([xshift=-1em]P_7_7)--([xshift=1em]P_7_7);
\node at (P_7_7) {$S(R)$};

\draw[line width=3ex, color=cud-b2, rounded corners=0.5pt,line cap=round]
([xshift=-1em,yshift=-4ex]P_7_7)--([xshift=1em,yshift=-4ex]P_7_7);
\node at ([yshift=-4ex]P_7_7) {$S(R')$};

\draw[line width=3ex, color=cud-b1, rounded corners=0.5pt,line cap=round]
([xshift=-1em,yshift=-8ex]P_7_7)--([xshift=1em,yshift=-8ex]P_7_7);
\node at ([yshift=-8ex]P_7_7) {$\Xi_{a,b}$};

\draw[line width=2pt, color=cud-a3,dotted]
([xshift=-1.5em]P_3_7)--([xshift=-0.5em]P_3_7);
\node[anchor=west] at ([xshift=-0.5em]P_3_7) {$\hat\partial(R')$};

\draw[line width=2pt, color=cud-a4,dotted]
([xshift=-1.5em,yshift=-4ex]P_3_7)--([xshift=-0.5em,yshift=-4ex]P_3_7);
\node[anchor=west] at ([xshift=-0.5em,yshift=-4ex]P_3_7) {$\check\partial(R')$};

\draw[line width=2pt, color=cud-a1,dotted]
([xshift=-1.5em,yshift=-8ex]P_3_7)--([xshift=-0.5em,yshift=-8ex]P_3_7);
\node[anchor=west] at ([xshift=-0.5em,yshift=-8ex]P_3_7) {$\check\partial(\Xi_{a,b})$};

\end{tikzpicture}%
}

\newcommand{\figSummaryDominoOneNonezero}[1][]{
\begin{tikzpicture}[#1]
  \foreach \x in {0,1,...,15}
       {
        \coordinate (p_1_\x) at (\x,0) {};
        \coordinate (p_2_\x) at (\x,1) {};
        \coordinate (p_m_\x) at (\x,0.5) {};
       }
  \foreach \x in {2,...,12}
  {
    \node[circle,fill=cud-g4,draw=cud-g4,inner sep=1pt]
    (P_1_\x) at (p_1_\x) {};
    \node[circle,fill=cud-g4,draw=cud-g4,inner sep=1pt]
    (P_2_\x) at (p_2_\x) {};
  }
  \foreach \x [evaluate=\x as \y using \x+1,evaluate=\x as \z using \x+2] in
           {2,4,...,10}
  {
    \draw[->] (p_2_\x)--([xshift=-1pt]p_2_\y); 
    \draw[->] (p_2_\y)--([xshift=-1pt]p_2_\z); 
    \draw[->] (p_1_\x)--([xshift=-1pt]p_1_\y); 
    \draw[->] (p_1_\y)--([xshift=-1pt]p_1_\z); 
    \draw[->] (p_1_\x)--([yshift=-1pt]p_2_\x); 
    \draw[->] (p_1_\z)--([yshift=-1pt]p_2_\z); 
  }
  \node at (p_m_1) {$\cdots$};
  \node at (p_m_3) {\small$0$};
  \node at (p_m_5) {\small$0$};
  \node at (p_m_7) {\small$\theta$};
  \node at (p_m_9) {\small$0$};
  \node at (p_m_11) {\small$0$};
  \node at (p_m_13) {$\cdots$};
\end{tikzpicture}%
}

\newcommand{\figSummaryDominoAllZero}[1][]{
\begin{tikzpicture}[#1]
  \foreach \x in {0,1,...,15}
       {
        \coordinate (p_1_\x) at (\x,0) {};
        \coordinate (p_2_\x) at (\x,1) {};
        \coordinate (p_m_\x) at (\x,0.5) {};
       }
  \foreach \x in {2,...,12}
  {
    \node[circle,fill=cud-g4,draw=cud-g4,inner sep=1pt]
    (P_1_\x) at (p_1_\x) {};
    \node[circle,fill=cud-g4,draw=cud-g4,inner sep=1pt]
    (P_2_\x) at (p_2_\x) {};
  }
  \foreach \x [evaluate=\x as \y using \x+1,evaluate=\x as \z using \x+2] in
           {2,4,...,10}
  {
    \draw[->] (p_2_\x)--([xshift=-1pt]p_2_\y); 
    \draw[->] (p_2_\y)--([xshift=-1pt]p_2_\z); 
    \draw[->] (p_1_\x)--([xshift=-1pt]p_1_\y); 
    \draw[->] (p_1_\y)--([xshift=-1pt]p_1_\z); 
    \draw[->] (p_1_\x)--([yshift=-1pt]p_2_\x); 
    \draw[->] (p_1_\z)--([yshift=-1pt]p_2_\z); 
  }
  \node at (p_m_1) {$\cdots$};
  \node at (p_m_3) {\small$0$};
  \node at (p_m_5) {\small$0$};
  \node at (p_m_7) {\small$0$};
  \node at (p_m_9) {\small$0$};
  \node at (p_m_11) {\small$0$};
  \node at (p_m_13) {$\cdots$};
\end{tikzpicture}%
}

\newcommand{\figGrowthDiagramIP}[1][]{
\begin{tikzpicture}[#1]
\foreach \y in {0,1,...,11}
{
\foreach \x in {0,1,...,9}
{
\coordinate(P\y_\x) at (\x,\y) {};}
}

\foreach \y in {0,1,...,10}{
 \draw(P\y_0)--(P\y_6);
}

\draw  ([xshift=1pt] P0_0)--([xshift=1pt] P1_0);
\draw  ([xshift=-1pt] P0_0)--([xshift=-1pt] P1_0);
\draw  ([xshift=1pt] P0_1)--([xshift=1pt] P1_1);
\draw  ([xshift=-1pt] P0_1)--([xshift=-1pt] P1_1);
\draw  ([xshift=1pt] P0_2)--([xshift=1pt] P1_2);
\draw  ([xshift=-1pt] P0_2)--([xshift=-1pt] P1_2);
\draw  ([xshift=1pt] P0_3)--([xshift=1pt] P1_3);
\draw  ([xshift=-1pt] P0_3)--([xshift=-1pt] P1_3);
\draw  ([xshift=1pt] P0_4)--([xshift=1pt] P1_4);
\draw  ([xshift=-1pt] P0_4)--([xshift=-1pt] P1_4);
\draw  ([xshift=1pt] P0_5)--([xshift=1pt] P1_5);
\draw  ([xshift=-1pt] P0_5)--([xshift=-1pt] P1_5);
\draw (P0_6)--(P1_6) node[midway]{\tiny$\wedge$};

\draw  ([xshift=1pt] P1_0)--([xshift=1pt] P2_0);
\draw  ([xshift=-1pt] P1_0)--([xshift=-1pt] P2_0);
\draw (P1_1)--(P2_1) node[midway]{\tiny$\wedge$};
\draw (P1_2)--(P2_2) node[midway]{\tiny$\wedge$};
\draw (P1_3)--(P2_3) node[midway]{\tiny$\wedge$};
\draw (P1_4)--(P2_4) node[midway]{\tiny$\wedge$};
\draw (P1_5)--(P2_5) node[midway]{\tiny$\wedge$};
\draw (P1_6)--(P2_6) node[midway]{\tiny$\wedge$};

\draw  ([xshift=1pt] P2_0)--([xshift=1pt] P3_0);
\draw  ([xshift=-1pt] P2_0)--([xshift=-1pt] P3_0);
\draw  ([xshift=1pt] P2_1)--([xshift=1pt] P3_1);
\draw  ([xshift=-1pt] P2_1)--([xshift=-1pt] P3_1);
\draw  ([xshift=1pt] P2_2)--([xshift=1pt] P3_2);
\draw  ([xshift=-1pt] P2_2)--([xshift=-1pt] P3_2);
\draw  ([xshift=1pt] P2_3)--([xshift=1pt] P3_3);
\draw  ([xshift=-1pt] P2_3)--([xshift=-1pt] P3_3);
\draw (P2_4)--(P3_4) node[midway]{\tiny$\wedge$};
\draw (P2_5)--(P3_5) node[midway]{\tiny$\wedge$};
\draw (P2_6)--(P3_6) node[midway]{\tiny$\wedge$};

\draw  ([xshift=1pt] P3_0)--([xshift=1pt] P4_0);
\draw  ([xshift=-1pt] P3_0)--([xshift=-1pt] P4_0);
\draw  ([xshift=1pt] P3_1)--([xshift=1pt] P4_1);
\draw  ([xshift=-1pt] P3_1)--([xshift=-1pt] P4_1);
\draw  ([xshift=1pt] P3_2)--([xshift=1pt] P4_2);
\draw  ([xshift=-1pt] P3_2)--([xshift=-1pt] P4_2);
\draw  ([xshift=1pt] P3_3)--([xshift=1pt] P4_3);
\draw  ([xshift=-1pt] P3_3)--([xshift=-1pt] P4_3);
\draw  ([xshift=1pt] P3_4)--([xshift=1pt] P4_4);
\draw  ([xshift=-1pt] P3_4)--([xshift=-1pt] P4_4);
\draw  ([xshift=1pt] P3_5)--([xshift=1pt] P4_5);
\draw  ([xshift=-1pt] P3_5)--([xshift=-1pt] P4_5);
\draw (P3_6)--(P4_6) node[midway]{\tiny$\wedge$};

\draw  ([xshift=1pt] P4_0)--([xshift=1pt] P5_0);
\draw  ([xshift=-1pt] P4_0)--([xshift=-1pt] P5_0);
\draw  ([xshift=1pt] P4_1)--([xshift=1pt] P5_1);
\draw  ([xshift=-1pt] P4_1)--([xshift=-1pt] P5_1);
\draw  ([xshift=1pt] P4_2)--([xshift=1pt] P5_2);
\draw  ([xshift=-1pt] P4_2)--([xshift=-1pt] P5_2);
\draw  ([xshift=1pt] P4_3)--([xshift=1pt] P5_3);
\draw  ([xshift=-1pt] P4_3)--([xshift=-1pt] P5_3);
\draw  ([xshift=1pt] P4_4)--([xshift=1pt] P5_4);
\draw  ([xshift=-1pt] P4_4)--([xshift=-1pt] P5_4);
\draw (P4_5)--(P5_5) node[midway]{\tiny$\wedge$};
\draw (P4_6)--(P5_6) node[midway]{\tiny$\wedge$};

\draw  ([xshift=1pt] P5_0)--([xshift=1pt] P6_0);
\draw  ([xshift=-1pt] P5_0)--([xshift=-1pt] P6_0);
\draw  ([xshift=1pt] P5_1)--([xshift=1pt] P6_1);
\draw  ([xshift=-1pt] P5_1)--([xshift=-1pt] P6_1);
\draw (P5_2)--(P6_2) node[midway]{\tiny$\wedge$};
\draw (P5_3)--(P6_3) node[midway]{\tiny$\wedge$};
\draw (P5_4)--(P6_4) node[midway]{\tiny$\wedge$};
\draw (P5_5)--(P6_5) node[midway]{\tiny$\wedge$};
\draw (P5_6)--(P6_6) node[midway]{\tiny$\wedge$};

\draw  ([xshift=1pt] P6_0)--([xshift=1pt] P7_0);
\draw  ([xshift=-1pt] P6_0)--([xshift=-1pt] P7_0);
\draw  ([xshift=1pt] P6_1)--([xshift=1pt] P7_1);
\draw  ([xshift=-1pt] P6_1)--([xshift=-1pt] P7_1);
\draw (P6_2)--(P7_2) node[midway]{\tiny$\vee$};
\draw (P6_3)--(P7_3) node[midway]{\tiny$\vee$};
\draw (P6_4)--(P7_4) node[midway]{\tiny$\vee$};
\draw (P6_5)--(P7_5) node[midway]{\tiny$\vee$};
\draw (P6_6)--(P7_6) node[midway]{\tiny$\vee$};

\draw  ([xshift=1pt] P7_0)--([xshift=1pt] P8_0);
\draw  ([xshift=-1pt] P7_0)--([xshift=-1pt] P8_0);
\draw  ([xshift=1pt] P7_1)--([xshift=1pt] P8_1);
\draw  ([xshift=-1pt] P7_1)--([xshift=-1pt] P8_1);
\draw  ([xshift=1pt] P7_2)--([xshift=1pt] P8_2);
\draw  ([xshift=-1pt] P7_2)--([xshift=-1pt] P8_2);
\draw (P7_3)--(P8_3) node[midway]{\tiny$\wedge$};
\draw (P7_4)--(P8_4) node[midway]{\tiny$\wedge$};
\draw (P7_5)--(P8_5) node[midway]{\tiny$\wedge$};
\draw (P7_6)--(P8_6) node[midway]{\tiny$\wedge$};

\draw  ([xshift=1pt] P8_0)--([xshift=1pt] P9_0);
\draw  ([xshift=-1pt] P8_0)--([xshift=-1pt] P9_0);
\draw  ([xshift=1pt] P8_1)--([xshift=1pt] P9_1);
\draw  ([xshift=-1pt] P8_1)--([xshift=-1pt] P9_1);
\draw  ([xshift=1pt] P8_2)--([xshift=1pt] P9_2);
\draw  ([xshift=-1pt] P8_2)--([xshift=-1pt] P9_2);
\draw  ([xshift=1pt] P8_3)--([xshift=1pt] P9_3);
\draw  ([xshift=-1pt] P8_3)--([xshift=-1pt] P9_3);
\draw  ([xshift=1pt] P8_4)--([xshift=1pt] P9_4);
\draw  ([xshift=-1pt] P8_4)--([xshift=-1pt] P9_4);
\draw  ([xshift=1pt] P8_5)--([xshift=1pt] P9_5);
\draw  ([xshift=-1pt] P8_5)--([xshift=-1pt] P9_5);
\draw (P8_6)--(P9_6) node[midway]{\tiny$\wedge$};

\draw  ([xshift=1pt] P9_0)--([xshift=1pt] P10_0);
\draw  ([xshift=-1pt] P9_0)--([xshift=-1pt] P10_0);
\draw  ([xshift=1pt] P9_1)--([xshift=1pt] P10_1);
\draw  ([xshift=-1pt] P9_1)--([xshift=-1pt] P10_1);
\draw (P9_2)--(P10_2) node[midway]{\tiny$\wedge$};
\draw  ([xshift=1pt] P9_3)--([xshift=1pt] P10_3);
\draw  ([xshift=-1pt] P9_3)--([xshift=-1pt] P10_3);
\draw (P9_4)--(P10_4) node[midway]{\tiny$\vee$};
\draw (P9_5)--(P10_5) node[midway]{\tiny$\vee$};
\draw (P9_6)--(P10_6) node[midway]{\tiny$\vee$};

\ytableausetup{boxsize=1ex}
\ytableausetup{nobaseline}

\node[anchor=north west] at (P0_0) {\tiny $\varnothing$};
\node[anchor=north west] at (P0_1) {\tiny $\varnothing$};
\node[anchor=north west] at (P0_2) {\tiny $\varnothing$};
\node[anchor=north west] at (P0_3) {\tiny $\varnothing$};
\node[anchor=north west] at (P0_4) {\tiny $\varnothing$};
\node[anchor=north west] at (P0_5) {\tiny $\varnothing$};
\node[anchor=north west] at (P0_6) {\tiny $\varnothing$};

\node[anchor=north west] at (P1_0) {\tiny $\varnothing$};
\node[anchor=north west] at (P1_1) {\tiny $\varnothing$};
\node[anchor=north west] at (P1_2) {\tiny $\varnothing$};
\node[anchor=north west] at (P1_3) {\tiny $\varnothing$};
\node[anchor=north west] at (P1_4) {\tiny $\varnothing$};
\node[anchor=north west] at (P1_5) {\tiny $\varnothing$};
\node[anchor=north west] at (P1_6) {\tiny $\ydiagram{1}$};

\node[anchor=north west] at (P2_0) {\tiny $\varnothing$};
\node[anchor=north west] at (P2_1) {\tiny $\ydiagram{1}$};
\node[anchor=north west] at (P2_2) {\tiny $\ydiagram{1}$};
\node[anchor=north west] at (P2_3) {\tiny $\ydiagram{1}$};
\node[anchor=north west] at (P2_4) {\tiny $\ydiagram{1}$};
\node[anchor=north west] at (P2_5) {\tiny $\ydiagram{1}$};
\node[anchor=north west] at (P2_6) {\tiny $\ydiagram{1,1}$};

\node[anchor=north west] at (P3_0) {\tiny $\varnothing$};
\node[anchor=north west] at (P3_1) {\tiny $\ydiagram{1}$};
\node[anchor=north west] at (P3_2) {\tiny $\ydiagram{1}$};
\node[anchor=north west] at (P3_3) {\tiny $\ydiagram{1}$};
\node[anchor=north west] at (P3_4) {\tiny $\ydiagram{2}$};
\node[anchor=north west] at (P3_5) {\tiny $\ydiagram{2}$};
\node[anchor=north west] at (P3_6) {\tiny $\ydiagram{2,1}$};

\node[anchor=north west] at (P4_0) {\tiny $\varnothing$};
\node[anchor=north west] at (P4_1) {\tiny $\ydiagram{1}$};
\node[anchor=north west] at (P4_2) {\tiny $\ydiagram{1}$};
\node[anchor=north west] at (P4_3) {\tiny $\ydiagram{1}$};
\node[anchor=north west] at (P4_4) {\tiny $\ydiagram{2}$};
\node[anchor=north west] at (P4_5) {\tiny $\ydiagram{2}$};
\node[anchor=north west] at (P4_6) {\tiny $\ydiagram{3,1}$};

\node[anchor=north west] at (P5_0) {\tiny $\varnothing$};
\node[anchor=north west] at (P5_1) {\tiny $\ydiagram{1}$};
\node[anchor=north west] at (P5_2) {\tiny $\ydiagram{1}$};
\node[anchor=north west] at (P5_3) {\tiny $\ydiagram{1}$};
\node[anchor=north west] at (P5_4) {\tiny $\ydiagram{2}$};
\node[anchor=north west] at (P5_5) {\tiny $\ydiagram{3}$};
\node[anchor=north west] at (P5_6) {\tiny $\ydiagram{3,2}$};

\node[anchor=north west] at (P6_0) {\tiny $\varnothing$};
\node[anchor=north west] at (P6_1) {\tiny $\ydiagram{1}$};
\node[anchor=north west] at (P6_2) {\tiny $\ydiagram{2}$};
\node[anchor=north west] at (P6_3) {\tiny $\ydiagram{2}$};
\node[anchor=north west] at (P6_4) {\tiny $\ydiagram{2,1}$};
\node[anchor=north west] at (P6_5) {\tiny $\ydiagram{3,1}$};
\node[anchor=north west] at (P6_6) {\tiny $\ydiagram{3,2,1}$};

\node[anchor=north west] at (P7_0) {\tiny $\varnothing$};
\node[anchor=north west] at (P7_1) {\tiny $\ydiagram{1}$};
\node[anchor=north west] at (P7_2) {\tiny $\ydiagram{1}$};
\node[anchor=north west] at (P7_3) {\tiny $\ydiagram{1}$};
\node[anchor=north west] at (P7_4) {\tiny $\ydiagram{1,1}$};
\node[anchor=north west] at (P7_5) {\tiny $\ydiagram{2,1}$};
\node[anchor=north west] at (P7_6) {\tiny $\ydiagram{2,2,1}$};

\node[anchor=north west] at (P8_0) {\tiny $\varnothing$};
\node[anchor=north west] at (P8_1) {\tiny $\ydiagram{1}$};
\node[anchor=north west] at (P8_2) {\tiny $\ydiagram{1}$};
\node[anchor=north west] at (P8_3) {\tiny $\ydiagram{2}$};
\node[anchor=north west] at (P8_4) {\tiny $\ydiagram{2,1}$};
\node[anchor=north west] at (P8_5) {\tiny $\ydiagram{2,2}$};
\node[anchor=north west] at (P8_6) {\tiny $\ydiagram{2,2,2}$};

\node[anchor=north west] at (P9_0) {\tiny $\varnothing$};
\node[anchor=north west] at (P9_1) {\tiny $\ydiagram{1}$};
\node[anchor=north west] at (P9_2) {\tiny $\ydiagram{1}$};
\node[anchor=north west] at (P9_3) {\tiny $\ydiagram{2}$};
\node[anchor=north west] at (P9_4) {\tiny $\ydiagram{2,1}$};
\node[anchor=north west] at (P9_5) {\tiny $\ydiagram{2,2}$};
\node[anchor=north west] at (P9_6) {\tiny $\ydiagram{3,2,2}$};

\node[anchor=north west] at (P10_0) {\tiny $\varnothing$};
\node[anchor=north west] at (P10_1) {\tiny $\ydiagram{1}$};
\node[anchor=north west] at (P10_2) {\tiny $\ydiagram{2}$};
\node[anchor=north west] at (P10_3) {\tiny $\ydiagram{2}$};
\node[anchor=north west] at (P10_4) {\tiny $\ydiagram{2}$};
\node[anchor=north west] at (P10_5) {\tiny $\ydiagram{2,1}$};
\node[anchor=north west] at (P10_6) {\tiny $\ydiagram{3,2,1}$};

\foreach \y in {0,...,10}
{
\foreach \x in {0,...,8}
{
\coordinate(C\y_\x) at (\x-0.5,\y-0.5) {};
}
}

\foreach \y in {1,...,10}{
\node at (C\y_0) {\tiny $\y$};
}

\node at (C0_1) {\tiny $1$};
\node at (C0_2) {\tiny $\bar 1$};
\node at (C0_3) {\tiny $2$};
\node at (C0_4) {\tiny $\bar 2$};
\node at (C0_5) {\tiny $3$};
\node at (C0_6) {\tiny $\bar 3$};

\node at (C1_6) {$\times$};
\node at (C2_1) {$\times$};
\node at (C3_4) {$\times$};
\node at (C4_6) {$\times$};
\node at (C5_5) {$\times$};
\node at (C6_2) {$\times$};
\node at (C7_1) {$\times$};
\node at (C8_3) {$\times$};
\node at (C9_6) {$\times$};
\node at (C10_2) {$\times$};

\node [anchor=north] at (P11_1) {\tiny $l=1$};
\node [anchor=north] at (P11_3) {\tiny $l=2$};
\node [anchor=north] at (P11_5) {\tiny $l=3$};

\ytableausetup{smalltableaux}
\ytableausetup{nobaseline}
\node at (P0_8) {\tiny $\varnothing$};
\node at (P1_8) {\tiny $\begin{ytableau}\bar{3}\end{ytableau}$};
\node at (P2_8) {\tiny $\begin{ytableau}1\\\bar{3}\end{ytableau}$};
\node at (P3_8) {\tiny $\begin{ytableau}1&\bar{2}\\\bar{3}\end{ytableau}$};
\node at (P4_8) {\tiny $\begin{ytableau}1&\bar{2}&\bar{3}\\\bar{3}\end{ytableau}$};
\node at (P5_8) {\tiny $\begin{ytableau}1&\bar{2}&3\\\bar{3}&\bar{3}\end{ytableau}$};
\node at (P6_8) {\tiny $\begin{ytableau}1&\bar{1}&3\\\bar{2}&\bar{3}\\\bar{3}\end{ytableau}$};
\node at (P7_8) {\tiny $\begin{ytableau}1&3\\\bar{2}&\bar{3}\\\bar{3}\end{ytableau}$};
\node at (P8_8) {\tiny $\begin{ytableau}1&2\\\bar{2}&3\\\bar{3}&\bar{3}\end{ytableau}$};
\node at (P9_8) {\tiny $\begin{ytableau}1&2&\bar{3}\\\bar{2}&3\\\bar{3}&\bar{3}\end{ytableau}$};
\node at (P10_8) {\tiny $\begin{ytableau}1&\bar{1}&\bar{3}\\3&\bar{3}\\\bar{3}\end{ytableau}$};

\end{tikzpicture}%
}

\title[BRS correspondence and a generalization of dual graded graphs]
      {Berele--RS correspondence and a generalization of dual graded graphs}

\author[M. Kobayashi]{Masato Kobayashi}
\address[Kobayashi]{Department of Engineering\\
Kanagawa University, Yokohama, Japan.}
\email{masato210@gmail.com}

\author[T. Matsumura]{Tomoo Matsumura}
\address[Matsumura]{Department of Natural Sciences\\
International Christian University, 
Tokyo, Japan.}
\email{matsumura.tomoo@icu.ac.jp}

\author[Y. Numata]{Yasuhide Numata}
\address[Numata]{Department of Mathematics\\
Hokkaido University, Sapporo, Japan.}
\email{nu@math.sci.hokudai.ac.jp}
\thanks{The first author was supported by JSPS KAKENHI Grant Number 	23K25772. The third author was supported by JSPS KAKENHI Grant Number 23K17298.}

\author[S. Sugimoto]{Shogo Sugimoto}
\address[Sugimoto]{Department of Natural Sciences\\
International Christian University, 
Tokyo, Japan.}
\email{shougo.sugimoto@gmail.com}



\begin{document} 

%

\begin{abstract}
We generalize Fomin's theory of dual graded graphs to  accommodate insertion procedures involving both the  addition and removal of boxes. 
Within this extended operator framework, we study Berele insertion, King tableaux, and oscillating tableaux. We establish generalized commutation relations for the associated up and down operators on partitions. We realize the Berele--RS correspondence within this framework and derive the one-box Pieri rule for symplectic Schur polynomials.
\end{abstract}

\maketitle 




\section{Introduction}

\subsection{Introduction} 
The \emph{Robinson--Schensted (RS) correspondence} is one of the fundamental bijections in the combinatorics of Young tableaux. It associates with a permutation a pair of standard Young tableaux of the same shape, and its variants relate words, matrices, tableaux, and symmetric functions. A major conceptual development in the study of such correspondences was Stanley's theory of differential posets \cite{st}. A differential poset is a graded poset whose up and down operators satisfy a simple commutation relation 
\[
DU-UD=I.
\]
This operator relation yields various enumerative identities and explains several characteristic properties of Young's lattice. Fomin subsequently introduced generalized RS  correspondences and the theory of dual graded graphs  \cite{fo0,fo1,fo2,fo3}.
 A dual graded graph consists of two graded graphs on a common vertex set whose up and down operators satisfy an appropriate commutation relation. Fomin showed that such an operator identity can be realized combinatorially by local bijections. By applying these local bijections successively to the cells of a diagram, one obtains a global RS-type correspondence. This point of view leads naturally to growth diagrams, in which an insertion correspondence is described by local rules involving the labels at neighboring vertices. Thus Fomin's theory separates the global correspondence into two ingredients: an algebraic commutation relation between operators and a combinatorial local rule realizing that relation; see the discussion by the third author in \cite{nu} and also Patrias--Pylyavskyy \cite{pp}. 
The purpose of the present paper is to extend this framework so that it includes Berele's symplectic analogue of the RS correspondence. Berele \cite{be} introduced an insertion algorithm for the symplectic group. It gives a bijection between words in the symplectic alphabet \[ 1<\overline{1}<\cdots<k<\overline{k} \] and pairs consisting of a King tableau and an oscillating tableau of the same final shape. In contrast with ordinary row insertion, Berele insertion may either add or remove a box. The removal occurs when the ordinary bumping procedure would violate the symplectic condition; a cancellation is then followed by a jeu de taquin slide. This simultaneous occurrence of additions and removals is the principal reason that Berele insertion does not fit directly into the usual formalism of a single pair of dual graded graphs. The combinatorics of Berele insertion and symplectic tableaux was further developed by Sundaram \cite{su}. In particular, oscillating tableaux play an important role in her study of the combinatorics of representations of the symplectic group. Roby investigated extensions and applications of Fomin's generalized RS correspondence to differential posets \cite{ro}. More recently, Roby and Terada \cite{rt} gave a two-dimensional pictorial description of Berele's insertion algorithm. Their work shows that the symplectic insertion process admits a growth-diagram description, although the local behavior is more involved than in the classical RS correspondence. 
 In this paper, we introduce a generalization of Fomin's dual graded graphs adapted to this situation. Instead of a pair of graded graphs, we consider a quadruple such as 
\[
\itC=(\check{Q}, \hat{Q}; \lP, \rP)
\]
of locally finite digraphs on a common graded vertex set. The graphs \(\check{Q}\) and \(\hat{Q}\) describe changes of rank by \(1\), \(0\), or \(-1\), whereas \(\lP\) and \(\rP\) describe the two parts of the paths occurring along the sides of our local diagrams. The corresponding up and down operators satisfy generalized commutation relations of the form 
\[
D(x) \hat{U} 
= \check{U} D(x) + \left( \lr x + \rr x^{-1} \right) \check{U}_0D(x), 
\q 
D(x) \hat{U}_0 
= \check{U}_0D(x). 
\]
These relations imply equalities between the cardinalities of suitable sets of upper and lower paths. Choosing bijections realizing these equalities gives local extended RS  correspondences. Our first main result is a local-to-global construction. We assemble copies of the elementary local diagram into a union of dominoes indexed by a finite convex subset of \(\mathbb{N}\times\mathbb{N}^{\times}\). Once a local bijection is chosen for every domino, the entire compatible growth diagram is uniquely determined by either the northeast boundary data or the southwest boundary data together with the cell labels $\omega$. This yields the two bijections of Theorem \ref{thm2-10}. This generalizes the fundamental mechanism underlying Fomin's growth diagrams. We then construct concrete digraphs on the set of partitions. Their edges are defined by adding or removing a single box and by removing horizontal strips, subject to bounds on the number of rows. We prove directly that the associated operators satisfy the generalized commutation relations (Theorem \ref{thm1}). These relations recover, at the operator level, both the expansion associated with the Berele--Robinson--Schensted (Berele--RS) correspondence and the one-box Pieri rule for symplectic Schur polynomials. Finally, we identify the resulting abstract local bijections with the local behavior of Berele row insertion. We formulate the growth diagram in terms of dominoes rather than individual square cells and give explicit forward local rules corresponding to the Berele's insertion algorithm. In this way, the Berele--RS correspondence is obtained from the same general principle as the classical RS correspondence: a commutation relation for up and down operators is realized by local bijections, and the local bijections assemble to form a global correspondence.
\begin{rmk}
This paper is a sequel to the recent work \cite{km} in which the first and second authors developed the theory of King tableaux with Berele insertion.
\end{rmk}
\subsection{Organization of the paper}
The paper is organized as follows. In Section \ref{sec:general}, we introduce a generalization of the  formal framework of dual graded graphs. In Section \ref{sec:Bereleoperators}, we derive the commutation relations from explicitly defined up/down operators for Young diagrams. In Section \ref{sec:local-rule}, we give {\it local rules} for the Berele--RS correspondence; that is,  we describe explicitly the inverse of the local bijection $\Phi_{a,b}$ in (\ref{eq4-1}) arising from Berele row insertion. 
\section{A generalization of the dual graded graphs}\label{sec:general}
The goal of this section is to generalize the notion of the \emph{dual graded graphs} studied by Fomin in a series of papers \cite{fo0,fo1,fo2,fo3}. Using this generalization, we describe the Berele--RS correspondence by analogy with the classical RS correspondence, in terms of the dual graded graphs. We consider a family of digraphs with a common vertex set whose associated  linear operators satisfy certain commutation relations, which are equivalent to the existence of local bijections for the Berele--RS correspondence.

Let $\NN$ and $\NN^{\times}$ be the sets of nonnegative integers and positive integers, respectively. Let $\bbK$ be a field of characteristic $0$. 
\subsection{Digraphs and up/down operators}
We call a quadruple $(Y, E, \rms, \rmt)$ a {\it digraph} if $Y$ and $E$ are sets and an element in $Y$ is called a  vertex and an element $e$ in $E$ is a directed edge 
from $\rms(e)$ (source) to $\rmt(e)$ (target).
We sometimes omit $\rms$ and $\rmt$, and call $(Y, E)$ a digraph. A digraph is {\it graded} if it is equipped with a map $\rho: Y \to \ZZ$ called a {\it rank function}. In this case, we set $Y_n:=\rho^{-1}(n)$ so that $Y=\bigsqcup_{n\in \ZZ} Y_n$. We also have the decomposition of edges, $E=\bigsqcup_{h\in \ZZ} E_h$, where
\[
 E_h = \{ e \in E \ |\ \rho(\rmt(e))-\rho(\rms(e) )=h \}.
\]
A graded digraph is {\it locally finite} if $|\{ e \in E_h\ | \  \rms(e) = \lambda \}|$ and $|\{ e \in E_h\ | \  \rmt(e) = \lambda \}|$ are finite for each vertex $\lambda\in Y$ and $h\in \ZZ$. Throughout the remainder of the paper, we assume that every edge set on a vertex set $Y$ with a rank function $\rho$ is locally finite and that each $Y_n$ is finite, unless otherwise specified.
\begin{rmk}
In Fomin's formulation \cite[pp.357--358]{fo1}, 
$\rho$ satisfies 
$\rho(t(e))-\rho(s(e))=1$ whenever $e\in E$. 
Thus, our notion of a graded graph is more general.
\end{rmk}
A {\it graph homomorphism} $\gamma: (Y, E) \to (Y', E')$ is given by a pair of maps $\gamma_0: Y\to Y'$ and $\gamma_1: E\to E'$ such that $\gamma_0(\rms(e)) = \rms(\gamma_1(e))$ and $\gamma_0(\rmt(e)) = \rmt(\gamma_1(e))$ for each $e \in E$. If there is no  ambiguity, we denote $\gamma_0$ and $\gamma_1$ by $\gamma$ by abuse of notation.

A graph homomorphism $\gamma:(Y,E, \rho)\to (Y',E',\rho')$ 
of graded digraphs is {\it graded} if $\gamma$ preserves the grading, {\it i.e.} $\rho(\lambda)=\rho'( \gamma(\lambda))$ for every vertex $\lambda\in Y$. 

Let $\bbK Y_n$ be a vector space over $\bbK$ with the basis $Y_n$. Let $\bbK Y = \bigoplus_{n \in \ZZ} \bbK Y_n$. For $h\in \ZZ$, we define  {\it up and down operators} $U_{E_h}$ and $D_{E_h}$ to be linear maps $\bbK Y \to \bbK Y$ by
\[
  U_{E_h}(\lambda) = \sum_{\substack{e \in E_h \\ \rms(e) = \lambda}} \rmt(e), \ \ \ \ \ \ \ 
  D_{E_h}(\lambda) = \sum_{\substack{e \in E_h \\ \rmt(e) = \lambda}} \rms(e)
\]
for $\lambda \in Y$. 
Under our assumption, these sums involve only finitely many terms. Note that the summation over the empty set equals zero.
\subsection{The local model}
In this subsection, we formulate a local bijection corresponding to a single family of relations among up and down operators. Our local diagram is a domino rather than a square, as in the classical setting.
\subsubsection{A quadruple of digraphs and a domino}
\begin{figure}
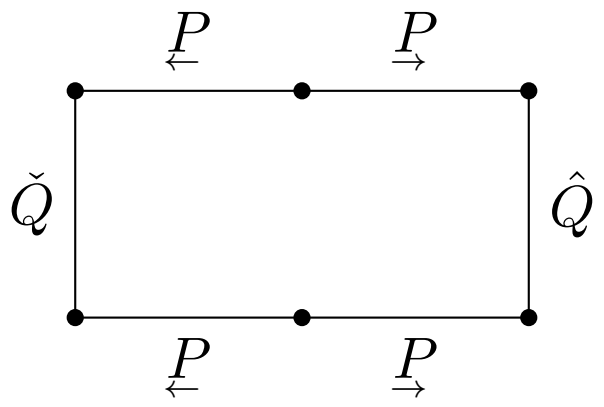

  \centering
  \figUpDownPQ
  \caption{The diagram of $C$.}
  \label{fig:diagramOfC}
\end{figure}

Consider the quadruple $\itC:=(\check{Q}, \hat{Q}; \lP, \rP)$ of locally finite sets of edges on the vertex set $Y$ with the rank function $\rho$ such that $\check{Q}_h=\hat{Q}_h=\varnothing$ for all $|h|\geq 2$ and that $\lP_h =\rP_h=\varnothing$ for all $h\leq -1$. 
To $C$, we associate the diagram in Figure \ref{fig:diagramOfC}.
\begin{rmk}
Roughly speaking, $\lP$ and $\rP$ encode information on the $P$-side of the RS correspondence in our setting while  $\check{Q}$ and $\hat{Q}$ encode the $Q$-side. We will see this later on.
\end{rmk}
Denote the associated up and down operators by
\[
\check{U}_{h}:= U_{\check{Q}_{h}}, \q
\hat{U}_{h}:= U_{\hat{Q}_{h}},  \q
\lD_h := D_{\lP_h},\q
\rD_h := D_{\rP_h}
\]
for each $h\in \ZZ$.
Let $\check{U} = \check{U}_1 + \check{U}_{-1}$,  $\hat{U}= \hat{U}_1 + \hat{U}_{-1}$, 
and 
\[
D(x) = \left( \sum_{h_1 \in \NN} x^{h_1} \lD_{h_1} \right)
                \left( \sum_{h_2 \in \NN} x^{-h_2} \rD_{h_2} \right)
\]
where $x$ is a formal variable.
Fix nonnegative integers $\lr$ and $\rr$, and assume that those operators satisfy
\begin{align}
D(x) \hat{U} 
&= \check{U} D(x) + \left( \lr x+ \rr x^{-1}  \right) \check{U}_0D(x),\label{eq1}\\
D(x) \hat{U}_0 
&= \check{U}_0D(x). \label{eq2}
\end{align}
Let us call (\ref{eq1}) the \emph{$(\lr, \rr)$-duality} 
for our formalism. 
It is straightforward to see that Equations (\ref{eq1}) and (\ref{eq2}) are equivalent to
\begin{align}
\lD_{{a}} \rD_{{b}} \hat{U}_1 + \lD_{{a}-1} \rD_{{b}-1} \hat{U}_{-1}
&= 
\check{U}_1\lD_{{a}} \rD_{{b}}+ \check{U}_{-1}\lD_{{a}-1} \rD_{{b}-1}+ \check{U}_0\left( \lr \lD_{{a}-1} \rD_{{b}} + \rr \lD_{{a}} \rD_{{b}-1} \right),\label{eq3}\\
\lD_{{a}} \rD_{{b}}\hat{U}_0
&= \check{U}_0\lD_{{a}} \rD_{{b}},\label{eq4}
\end{align}
for each ${a}, {b} \in \NN$.

Consider a digraph $\Xi$ with vertices $\{{u},{v},{w},{x},{y},{z}\}$ and edges
\[
\hat{q}:=({w},{z}), \q p=({x},{y}), \q \bar{p}=({y},{z}), \q  p'=({u},{v}), \q \bar{p}'=({v},{w}), \q \check{q}=({u},{x})
\]
(we just used the same letter $x$ by an abuse of notation). 
Let $\hat{\partial}$ and $\check{\partial}$ be the subgraphs obtained by restricting $\Xi$ to the sets of vertices $\{{x}, {y}, {z}, {w}\}$ and $\{{x}, {u},{v}, {w}\}$ respectively. Let $\hat{C}$ and $\check{C}$ be the following sets of graph homomorphisms:
\begin{align}
\hat{C}&= \{\gamma:\hat{\partial} \to (Y, \lP \cup \rP \cup \hat{Q}) \ |\  \gamma(p) \in \lP, \gamma(\bar{p}) \in \rP, \gamma(\hat{q}) \in \hat{Q}\};\label{eq-hatC}\\
\check{C}&=\{\gamma: \check{\partial} \to (Y, \check{Q}  \cup\lP \cup \rP) \ |\ \gamma(\check{q}) \in \check{Q}, \gamma(p') \in \lP, \gamma(\bar{p}') \in \rP\}.\label{eq-checkC}
\end{align}
We call elements of $\hat{C}$ ({\it resp. $\check{C}$}) {\it upper paths (resp. lower paths)} associated to $\Xi$ and the quadruple $C$, because they can be regarded as triples of certain consecutive edges in $C$.

\begin{figure}
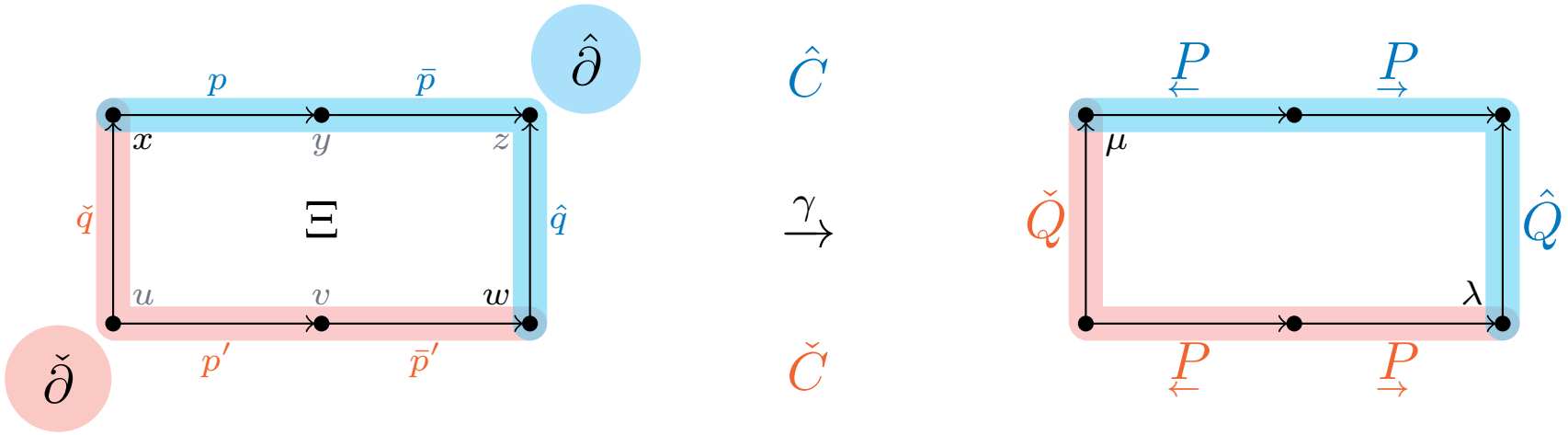

  \centering
  \figDominoDigraph
  \caption{$\hat{C}(\lambda,\mu)$ and $\check{C}(\lambda,\mu)$.}
  \label{fig:diagram:checkAndHatC}
\end{figure}

For $\lambda,\mu\in Y$, let
\begin{align*}
\hat{C}(\lambda,\mu) 
&= \left\{ \gamma \in \hat{C} \ |\  \gamma({w}) = \lambda, \gamma({x}) = \mu \right\}, 
&\check{C}(\lambda,\mu) 
&= \left\{ \gamma \in \check{C} \ |\  \gamma({w}) = \lambda, \gamma({x}) = \mu \right\}.
\end{align*}
Figure \ref{fig:diagram:checkAndHatC}
illustrates $\hat{C}(\lambda,\mu)$ and $\check{C}(\lambda,\mu)$.
As mentioned above, we can regard $\hat{C}\subset \lP\times\rP\times\hat{Q}$ and $\check{C} \subset \check{Q}\times \lP\times\rP$ so that 
\begin{align*}
\hat{C}(\lambda,\mu) &= \{(p,\bar p,\hat{q}) \in \lP\times \rP\times \hat{Q} \ |\ 
\rms(p)=\mu, \rmt(p)=\rms(\bar p), \rmt(\bar p)=\rmt(\hat{q}), \rms(\hat{q})=\lambda\},\\
\check{C}(\lambda,\mu) &= \{(\check{q}, p', \bar p') \in \check{Q}\times \lP\times \rP  \ |\ \rmt(\check{q})=\mu, \rms(\check{q})=\rms(p'), \rmt(p')=\rms(\bar p'),\rmt(\bar p')=\lambda\}.
\end{align*}
With this view, we let
\begin{align*}
\hat{C}_\epsilon&=\hat{C} \cap (\lP\times \rP\times \hat{Q}_\epsilon), \ \ \ \ 
&
\hat{C}_{\ell,h;\epsilon}(\lambda,\mu)&=\hat{C}(\lambda,\mu) \cap ( \lP_\ell\times \rP_h\times \hat{Q}_\epsilon),
\\
\check{C}_\epsilon&=\check{C} \cap (\check{Q}_\epsilon \times \lP\times \rP), \
&
\check{C}_{\epsilon;\ell,h}(\lambda,\mu)&=\check{C}(\lambda,\mu) \cap ( \check{Q}_\epsilon\times \lP_\ell \times \rP_h)
\end{align*}
for $\epsilon=-1,0,1$ and $h,\ell\in \NN$. 
\subsubsection{Local bijections}
Consider the following index sets (labels):
\[
\mathring{M}=\{0\}, \ \ \lM=\{(1,1),\dots, (1,\lr)\}, \ \ \rM=\{(2,1),\dots, (2,\rr)\}.
\]
\begin{lem}\label{lem3-1}
For each $\lambda,\mu\in Y$ and $h, \ell \in \NN$, there is a bijection
\[
\Phi_{\lambda,\mu,h,\ell}^{(0)}: \hat{C}_{\ell,h;0}(\lambda,\mu) \to \check{C}_{0;\ell,h}(\lambda,\mu)  \times \mathring{M}.
\]

\end{lem}
\begin{proof}
The coefficient of $\mu$ in $\lD_{{\ell}} \rD_{{h}}\hat{U}_0(\lambda)$ equals the cardinality of $\hat{C}_{\ell,h;0}(\lambda,\mu)$ and the coefficient of $\mu$ in $\check{U}_0\lD_{{\ell}} \rD_{{h}}(\lambda)$ equals the cardinality of $\check{C}_{0;\ell,h}(\lambda,\mu)$. 
Hence the asserted bijection exists 
by (\ref{eq4}).
\end{proof}
\begin{lem}\label{lem3-2}
For each $h,\ell \in \NN$ and $\lambda,\mu\in Y$, there is a bijection $\Phi^{(1)}_{\lambda,\mu,h,\ell}$ from  
\[
\hat{C}_{\ell,h;1}(\lambda,\mu)\cup \hat{C}_{\ell-1,h-1;-1}(\lambda,\mu)
\]
to
\[
(\check{C}_{1;\ell,h}(\lambda,\mu)\times \mathring{M}) \cup (\check{C}_{-1;\ell-1,h-1}(\lambda,\mu)\times \mathring{M}) \cup(\check{C}_{0;\ell-1,h}(\lambda,\mu)\times \lM)\cup(\check{C}_{0;\ell,h-1}(\lambda,\mu)\times \rM).
\]

\end{lem}
\begin{proof}
As in the proof of Lemma \ref{lem3-1}, the existence of the bijection follows from comparing the coefficients of $\mu$ on the left- and right-hand sides of Equation (\ref{eq3}) applied to $\lambda$ and the cardinalities of the domain and the range of $\Phi^{(1)}_{\lambda,\mu,h,\ell}$ respectively.
\end{proof}
As a consequence of Lemmas \ref{lem3-1} and \ref{lem3-2}, we have the following bijections, corresponding to the numerical identities obtained from Equations (\ref{eq1}) and (\ref{eq2}).

\begin{lem}\label{prop2-1}
There are bijections
\[
\Phi^{(0)}: \hat{C}_{0} \to \check{C}_{0}  \times \mathring{M}
\]
and
\[
\Phi^{(1)}:\hat{C}_1\cup \hat{C}_{-1} \to 
(\check{C}_1\times \mathring{M}) \cup (\check{C}_{-1}\times \mathring{M})
\cup (\check{C}_0\times \lM) \cup (\check{C}_0\times \rM).
\]
Combining them together, there is a bijection
\[
\Phi: \hat{C} \to (\check{C} \times \mathring{M}) 
\cup (\check{C}_0\times (\lM \cup \rM)).
\]
\end{lem}
\newcommand{\ome}{\omega}
\begin{defn}\label{defn1}
{\it A local RS correspondence with alphabet $M$ for the quadruple $\itC=(\check{Q}, \hat{Q}; \lP, \rP)$} is a bijection $\Phi: \hat{C} \to (\check{C} \times \mathring{M})  \cup (\check{C}_0\times (\lM \cup \rM))$, consisting of bijections $\Phi_{\lambda,\mu,h,\ell}^{(\iota)}$ for $\lambda, \mu\in Y$, $h,\ell\in \NN$ and $\iota=0,1$. Let $\calE:=\check{Q}\cup\hat{Q}\cup\lP\cup\rP$ and $M:=\mathring{M} \cup \lM\cup \rM$. A {\it $\Phi$-compatible cell} is a pair $(\gamma, \ome)$ of a graph homomorphism $\gamma: \Xi\to (Y, \calE)$ and an element $\ome\in M$ such that $\gamma|_{\check{\partial}}\in \check{C}$, $\gamma|_{\hat{\partial}}\in \hat{C}$ and $\Phi(\gamma|_{\hat{\partial}}) = (\gamma|_{\check{\partial}}, \ome)$. Let $\calX_{\Phi}$ be the set of all $\Phi$-compatible cells.
\end{defn}
\begin{lem}\label{lem2--7}
The following restriction maps are well-defined and bijective:
\[
\calX_{\Phi} \to \hat{C}, \ \ \ (\gamma, \ome) \mapsto \gamma|_{\hat{\partial}};
\]
\[
\calX_{\Phi} \to (\check{C} \times \mathring{M}) 
\cup (\check{C}_0\times (\lM \cup \rM)), \ \ \ (\gamma, \ome)\mapsto (\gamma|_{\check{\partial}}, \ome).
\]
\end{lem}
\begin{proof}
If $\hat{\gamma}\in \hat{C}$, then let $(\check{\gamma}, \ome):=\Phi(\hat{\gamma})$. Since $\hat{\gamma}(x)=\check{\gamma}(x)$ and $\hat{\gamma}(w)=\check{\gamma}(w)$, $\hat\gamma$ and $\check\gamma$ can be pasted together to form a graph homomorphism $\gamma : \Xi\to (Y,\calE)$ such that $\gamma|_{\hat{\partial}}=\hat{\gamma}$ and $\gamma|_{\check{\partial}}=\check{\gamma}$, and $(\gamma, \ome)\in \calX_\Phi$. This shows the bijectivity of the restriction $\calX_{\Phi} \to \hat{C}$. Similarly, we can show that the other restriction map is bijective.
\end{proof}
\subsection{Robinson--Schensted-type correspondence}
In this section, we establish a global RS-type correspondence based on the generalization of the dual graded graphs in the previous section. We consider a family of digraphs and the structural digraph with a local  RS-type correspondence. It specializes to the Berele--RS correspondence as we will discuss in Section \ref{sec:local-rule}.
\subsubsection{A family of digraphs and operators}
We now introduce a family of digraphs and operators indexed by $i$ and first fix the notation. Let $Q^{(i)}$ for $i \in \NN$ and $\lP^{(i)}$ and $\rP^{(i)}$ for $i\in \NN^{\times}$ be a family of locally finite sets of edges on $Y$. Assume that
\[
Q^{(i)}_h =\varnothing \text{ for all $|h|\geq 2$};\ \ \ \ \lP^{(i)}_h =\rP^{(i)} _h=\varnothing \text{ for all $h\leq -1$. }
\]
Denote the up and down operators for these graphs (edges) as follows:
\begin{align*}
  U_\epsilon^{(i)}&:= U_{Q_\epsilon^{(i)}}
  \q (i\in \NN,\ \epsilon\in\{-1,0,1\}); \\
  \lD_h^{(i)} &:= D_{\lP_h^{(i)}},
  \ \rD_h^{(i)} := D_{\rP_h^{(i)}}
  \q (i\in \NN^{\times},\ h\in \ZZ).
\end{align*}
Consider 
\[
U^{(i)} = U_1^{(i)} + U_{-1}^{(i)},  \ \ \ 
D^{(i)}(x) = \left( \sum_{h_1 \in \NN} x^{h_1} \lD_{h_1}^{(i)} \right)
                \left( \sum_{h_2 \in \NN} x^{-h_2} \rD_{h_2}^{(i)} \right).
\]
Fix nonnegative integers $\lr^{(i)}, \rr^{(i)}$. 
We assume that for $i \in \NN^{\times}$, these operators satisfy
\begin{align}
D^{(i)}(x) U^{(i)} 
&= U^{(i-1)} D^{(i)}(x) + \left( \lr^{(i)} x + \rr^{(i)} x^{-1} \right) U^{(i-1)}_0 D^{(i)}(x), \label{eq2-5}\\
D^{(i)}(x) U^{(i)}_0 
&= U^{(i-1)}_0 D^{(i)}(x). \label{eq2-6}
\end{align}
These are equivalent to the following 
\begin{align*}
\lD_{{a}}^{(i)} \rD_{{b}}^{(i)} U_1^{(i)} &+ \lD_{{a}-1}^{(i)} \rD_{{b}-1}^{(i)} U_{-1}^{(i)}\\ 
&=U_1^{(i-1)} \lD_{{a}}^{(i)} \rD_{{b}}^{(i)}+ U_{-1}^{(i-1)} \lD_{{a}-1}^{(i)} \rD_{{b}-1}^{(i)}+ U_0^{(i-1)} \left( \lr^{(i)} \lD_{{a}-1}^{(i)} \rD_{{b}}^{(i)} + \rr^{(i)} \lD_{{a}}^{(i)} \rD_{{b}-1}^{(i)} \right)
\intertext{and}
\lD_{{a}}^{(i)} \rD_{{b}}^{(i)}U_0^{(i)}
&= U_0^{(i-1)} \lD_{{a}}^{(i)} \rD_{{b}}^{(i)}
\end{align*}
for each ${a}, {b} \in \NN$.
\subsubsection{Underlying digraphs: a union of dominoes}
Let $\calR$ be a finite convex set of the poset $\NN\times\NN^{\times}$, {\it i.e.} a finite subset $\calR \subset \NN\times \NN^{\times}$ such that
\[
(a,b), (a'',b'')\in \calR, \ a\leq a'\leq a'', \ b\leq b'\leq b'' \ \ \  \Rightarrow \ \ \ (a',b')\in \calR.
\] 
Figure \ref{fig:exampleofR} gives an example of 
such a set $\calR$.
\begin{figure}
  \figConvexSetR
  \caption{An example of $\calR$.}
  \label{fig:exampleofR}
\end{figure}
Let $\Xi_{a,b}$ be the digraph  with vertices in $\NN\times\NN^\times$, identified with $\Xi$ under the isomorphism given by
\begin{align*}
x&=(a+1,2b),& y&=(a+1,2b+1),& z&=(a+1,2b+2),\\
u&=(a,2b),&   v&=(a,2b+1),&   w&=(a,2b+2).
\end{align*}
Let $\hat\partial_{a,b}$ and $\check\partial_{a,b}$ be the subgraphs of $\Xi_{a,b}$ corresponding to $\hat\partial$ and $\check\partial$ for $\Xi$ respectively.

Let $S(\calR)$ be the digraph defined by the union of $\Xi_{a,b}$ for all $(a,b)\in \calR$.

\begin{figure}
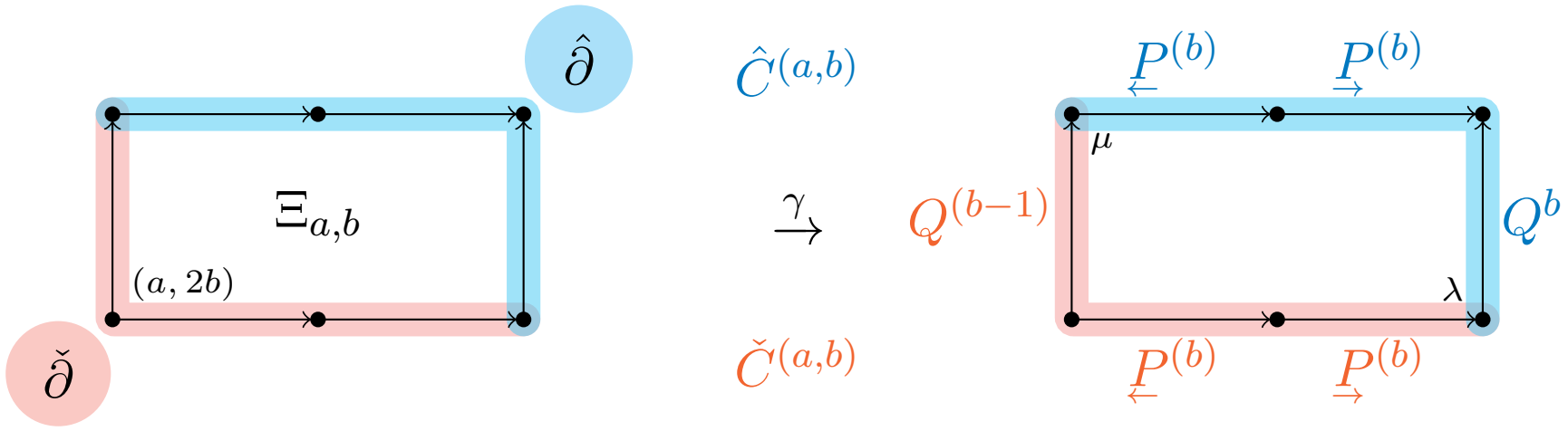

  \centering
  \figDominoAtAB
  \caption{$\hat{C}^{(a,b)}$ and $\check{C}^{(a,b)}$.}
  \label{fig:hatandcheckCab}
\end{figure}

The northeast boundary $\hat\partial(\calR)$ of $S(\calR)$ is the subgraph defined as the restriction of $S(\calR)$ to the vertices $(x,y)\in S(\calR)$ such that $(x+1,y+1)\not\in S(\calR)$. Similarly, the southwest boundary $\check\partial(\calR)$ of $S(\calR)$ is the subgraph defined as the restriction of $S(\calR)$ to the vertices $(x,y)\in S(\calR)$ such that $(x-1,y-1)\not\in S(\calR)$.
Figure \ref{fig:examplescalR}
is an example of $S(\calR)$ 
with $\hat\partial(\calR)$ and 
$\check\partial(\calR)$ for $\calR$ in Figure \ref{fig:exampleofR}.
\begin{figure}
\figBoundaryRSgraphI\q\raisebox{7ex}{\figBoundaryRSgraphII}
  \caption{An example of $S(\calR)$.}
  \label{fig:examplescalR}
\end{figure}
We denote the set of upper (resp. lower) paths associated to the digraph $\Xi_{a,b}$ and the quadruple $C^{(a,b)}:=(Q^{(b-1)}, Q^{(b)}; \lP^{(b)}, \rP^{(b)})$ by $\hat{C}^{(a,b)}$ (resp. $\check{C}^{(a,b)}$).
Figure \ref{fig:hatandcheckCab}
illustrates $\hat{C}^{(a,b)}$ and $\check{C}^{(a,b)}$.
Lemma \ref{prop2-1} guarantees that there are bijections 
\[
\Phi^{(0)}_{a,b}: \hat{C}_{0}^{(a,b)} \to \check{C}_{0}^{(a,b)}  \times \mathring{M}_b
\]
and
\[
\Phi^{(1)}_{a,b}:\hat{C}_1^{(a,b)}\cup \hat{C}_{-1}^{(a,b)} \to 
(\check{C}_1^{(a,b)}\times \mathring{M}_b) \cup (\check{C}_{-1}^{(a,b)}\times \mathring{M}_b)
\cup (\check{C}_0^{(a,b)}\times \lM_b) \cup (\check{C}_0^{(a,b)}\times \rM_b)
\]
where
\[
\mathring{M}_b = \mathring{M}, \ \ \ \lM_b=\{(1,1),\dots, (1,\lr^{(b)})\}, \ \ \rM_b=\{(2,1),\dots, (2,\rr^{(b)})\}.
\]
Combining them together, there is a bijection
\begin{align}\label{eq4-1}
\Phi_{a,b}: \hat{C}^{(a,b)} \to (\check{C}^{(a,b)} \times \mathring{M}_b) 
\sqcup (\check{C}_0^{(a,b)}\times (\lM_b \cup \rM_b)).
\end{align}
\subsubsection{Robinson-Schensted-type correspondence}
\begin{figure}
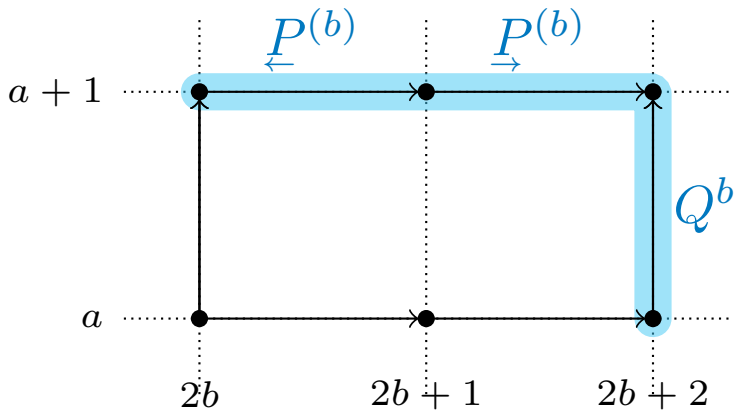

  \centering
  \figSummaryDominoAtABupper
  \caption{Conditions (1), (2), (3) for $\hat{Z}_\calR$.}
  \label{fig:hatZ:condition}
\end{figure}

\begin{figure}
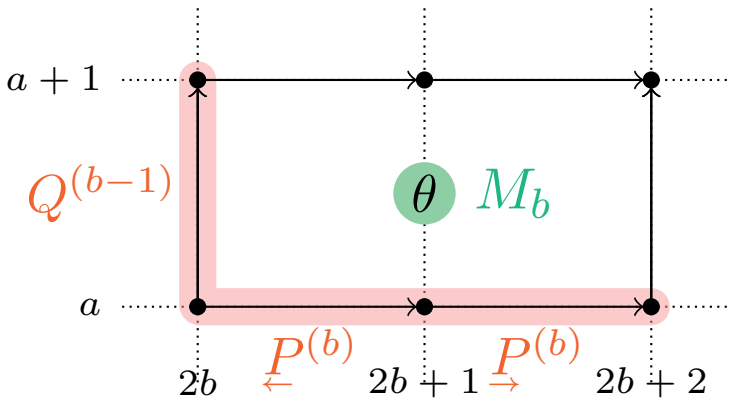
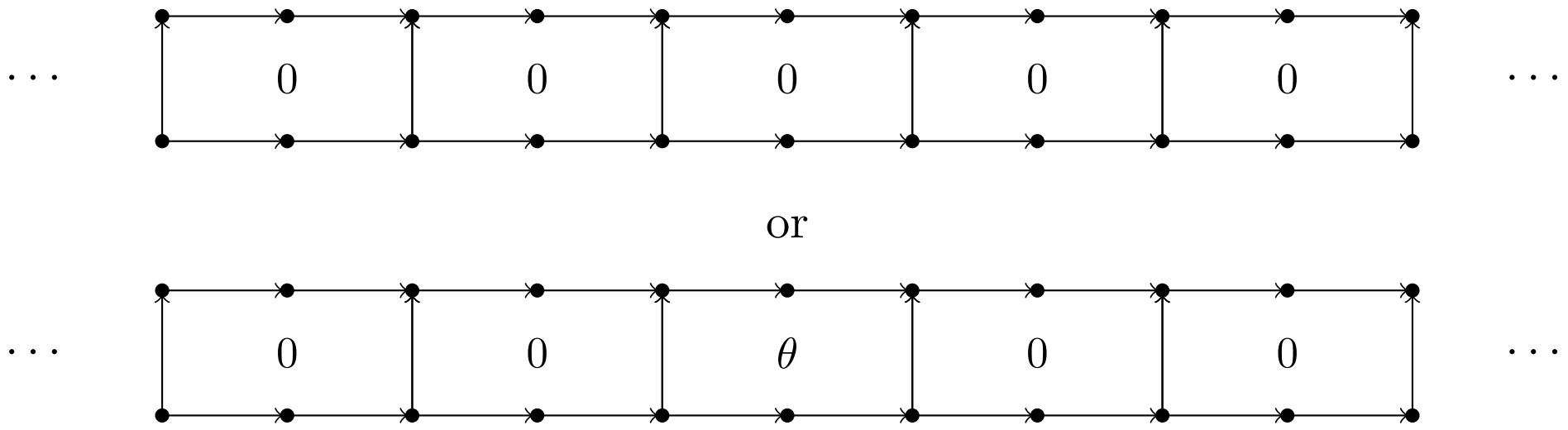
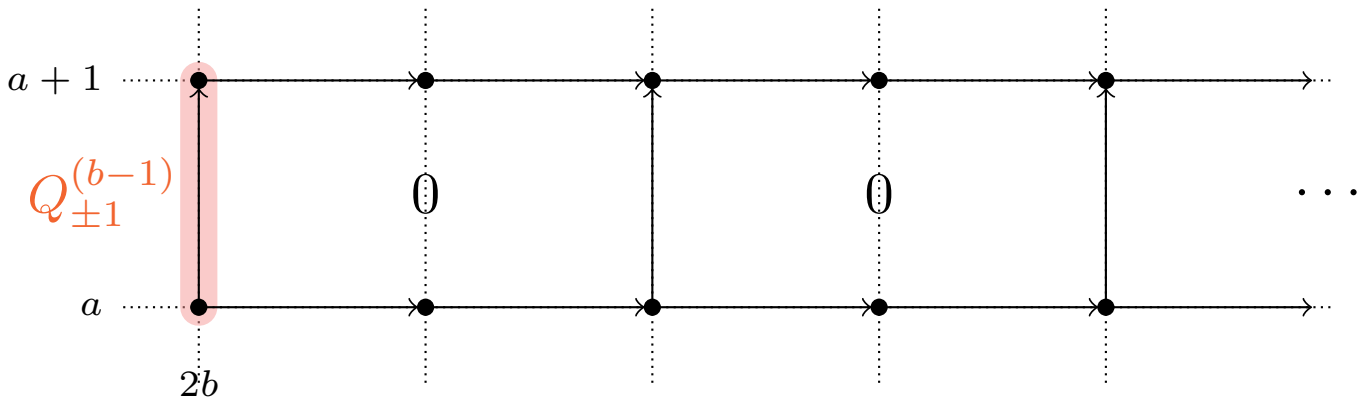

  \centering
  \begin{minipage}{0.9\textwidth}
  \centering
  \figSummaryDominoAtABlower
  \subcaption{Conditions (1), (2), (3), (4).}
  \end{minipage}
  
  \begin{minipage}{0.9\textwidth}
    \centering
    \begin{center}
      \makebox{}\\[2ex]
      \figSummaryDominoAllZero\\[1ex]
      or\\[2ex]
      \figSummaryDominoOneNonezero
    \end{center}
  \subcaption{Condition (5).}
  \end{minipage}
  
  \begin{minipage}{0.9\textwidth}
  \centering
  \figSummaryDominoesConditionVI
  \subcaption{Condition (6).}
  \end{minipage}
  \caption{Conditions for $\check{Z}_\calR$.}
  \label{fig:checkZ:condition}
\end{figure}

Recall the following choices and assumptions we made.
\begin{itemize}
\item $Y$ is the vertex set with a rank function $\rho$.
\item $Q^{(i)} \ (i\in \NN)$, and $\lP^{(i)},\rP^{(i)} \ (i\in \NN^{\times})$ are locally finite sets of edges.
\item $Q^{(i)}_h=\varnothing$ for $|h|\geq 2$; $\lP^{(i)}_h=\rP^{(i)}_h=\varnothing$ for $h\leq -1$.
\item $\lr^{(i)}$ and $\rr^{(i)}$ for $i\in \NN^{\times}$ are nonnegative integers. 
\item the up and down operators $U^{(i)}_\epsilon$ and $\rD^{(i)}_h,\lD^{(i)}_h$ for $i\in \NN^\times$, $|\epsilon|\leq 1$, and $h\in \ZZ$ satisfy 
\begin{align*}
D^{(i)}(x) U^{(i)}
&= U^{(i-1)} D^{(i)}(x) + \left( \lr^{(i)} x + \rr^{(i)} x^{-1} \right) U^{(i-1)}_0 D^{(i)}(x), \\
D^{(i)}(x) U^{(i)}_0 
&= U^{(i-1)}_0 D^{(i)}(x).
\end{align*}
Equivalently,
\begin{align*}
&\lD_{{a}}^{(i)} \rD_{{b}}^{(i)} U_1^{(i)} + \lD_{{a}-1}^{(i)} \rD_{{b}-1}^{(i)} U_{-1}^{(i)}\\ 
&\q =U_1^{(i-1)} \lD_{{a}}^{(i)} \rD_{{b}}^{(i)}+ U_{-1}^{(i-1)} \lD_{{a}-1}^{(i)} \rD_{{b}-1}^{(i)}+ U_0^{(i-1)} \left( \lr^{(i)} \lD_{{a}-1}^{(i)} \rD_{{b}}^{(i)} + \rr^{(i)} \lD_{{a}}^{(i)} \rD_{{b}-1}^{(i)} \right)
\\
&\lD_{{a}}^{(i)} \rD_{{b}}^{(i)}U_0^{(i)}
= U_0^{(i-1)} \lD_{{a}}^{(i)} \rD_{{b}}^{(i)},
\end{align*}
for each ${a}, {b} \in \NN$.
\item $\calR \subset \NN\times \NN^{\times}$ is a finite convex set.
\end{itemize}
Let $\Phi_{\calR} := \{\Phi_{a,b}\}_{(a,b)\in \calR}$, $M_b:= \mathring{M}_b \cup \lM_b \cup \rM_b$, $\mathbf{M}=\cup_{(a, b)\in \calR} M_b$, and let $\calE$ be the union of all $Q^{(i)}$, $\lP^{(i)}$, and $\rP^{(i)}$ for all $i$. 
\begin{defn}\label{defn2--8}
A {\it $\Phi_{\calR} $-compatible growth diagram} is a pair $(\gamma, \omega)$ of a graph homomorphism $\gamma:S(\calR)\to(Y, \calE)$ and a labeling map $\omega:\calR \to \mathbf{M}$ such that 
\begin{center}
$(\gamma|_{\Xi_{a,b}}, \omega(a,b))$ is a $\Phi_{a,b}$-compatible cell for each $(a,b)\in \calR$, 
\end{center}
or equivalently, as in Definition \ref{defn1}, for each $(a,b)\in \calR$, 
\begin{center}
$\gamma|_{\check{\partial}_{a,b}}\in \check{C}^{(a,b)}$, $\gamma|_{\hat{\partial}_{a,b}}\in \hat{C}^{(a,b)}$ and $\Phi_{a,b}(\gamma|_{\hat{\partial}_{a,b}}) = (\gamma|_{\check{\partial}_{a,b}}, \omega(a,b))$\ \ \ \ ($\omega(a,b) \in M_b$)
\end{center}
Let $\calX_{\calR}$ be the set of all $\Phi_{\calR} $-compatible growth diagrams.
\end{defn}
\begin{defn}
Let $\hat{Z}_\calR$ be the set of  homomorphisms $\hat\gamma: \hat{\partial}(\calR) \to (Y, \calE)$ such that 
\begin{enumerate}
\item
  $\hat\gamma((a,2b+2), (a+1,2b+2))\in Q^{(b)}$,
\item
  $\hat\gamma((a+1,2b+1), (a+1,2b+2)) \in \rP^{(b)}$,
\item
  $\hat\gamma((a+1,2b), (a+1,2b+1)) \in \lP^{(b)}$.
\end{enumerate}
Let $\check{Z}_\calR$ be the set of pairs $(\check\gamma,\omega)$ of a graph homomorphism $\check\gamma: \check{\partial}(\calR) \to (Y, \calE)$  and a map $\omega: \calR \to \mathbf{M}$ such that
\begin{enumerate}
\item
  $\check\gamma((a,2b), (a+1,2b))\in Q^{(b-1)}$,
\item
  $\check\gamma((a,2b+1), (a,2b+2)) \in \rP^{(b)}$,
\item
  $\check\gamma((a,2b), (a,2b+1)) \in \lP^{(b)}$,
\item
  $\omega(a,b)\in M_b$,
\item
  $|\{(a,b)\in \calR \ |\ \omega(a,b)\not\in \mathring{M}_b\}|\leq 1$
  for each fixed $a$,
\item If $\check\gamma((a,2b), (a+1,2b))\in Q^{(b-1)}_{\pm1}$, we have   $\omega(a,b')\in \mathring{M}_{b'}$ for every $(a,b')\in \calR$.
\end{enumerate}
The conditions above are imposed only when the indicated edge belongs to the domain of the corresponding boundary map.
\end{defn}
Figure \ref{fig:hatZ:condition}
and \ref{fig:checkZ:condition}
illustrate conditions for $\hat{Z}_\calR$ and $\check{Z}_\calR$.

Consider the maps
\[
\hat\pi:  \calX_\calR \to \hat{Z}_{\calR},\ (\gamma,\omega) \mapsto \gamma|_{\hat\partial(\calR)}
\mbox{, and }
\check\pi: \calX_\calR \to \check{Z}_{\calR},\  (\gamma,\omega)\mapsto (\gamma|_{\check\partial(\calR)}, \omega).
\]
Indeed, these maps are well-defined as follows. First $\gamma|_{\hat\partial(\calR)} \in \hat{Z}_{\calR}$ is obvious from Definition \ref{defn2--8}. It is also obvious from Definition \ref{defn2--8} that $\check\pi(\gamma,\omega)=(\gamma|_{\check\partial(\calR)}, \omega)$ satisfies (1),\dots, (4) in the definition of $\check{Z}_{\calR}$. We can prove that $(\gamma|_{\check\partial(\calR)}, \omega)$ satisfies (5). Fix $a\in \ZZ$. Suppose $(a,b) \in \calR$ and $\omega(a,b)\not\in \mathring{M}_b$. Assume $b$ is the smallest. By $\Phi_{a,b}$-compatibility of $(\gamma|_{\Xi_{a,b}}, \omega(a,b))$, we have $\gamma((a,2b+2),(a+1,2b+2)) \in Q_{\pm1}^{(b)}$ (cf. $\Phi^{(1)}$ in Lemma \ref{prop2-1}). By $\Phi_{a,b+1}$-compatibility of $(\gamma|_{\Xi_{a,b+1}}, \omega(a,b+1))$, we have $\omega(a,b+1)\in \mathring{M}_{b+1}$ and $\gamma((a,2b+4),(a+1,2b+4))\in Q_{\pm1}^{(b+1)}$ whenever $(a,b+1) \in \calR$. If $\gamma((a,2b'+2),(a+1,2b'+2)) \in Q_{\pm1}^{(b')}$, then $\Phi_{a,b'+1}$-compatibility of $(\gamma|_{\Xi_{a,b'+1}}, \omega(a,b'+1))$ implies $\omega(a,b'+1)\in \mathring{M}_{b'+1}$. Thus (5) holds. This last argument also shows (6) is satisfied. 
\begin{thm}\label{thm2-10}
The maps $\hat\pi:\calX_\calR \to \hat{Z}_{\calR}$ and $\check\pi:\calX_\calR \to \check{Z}_{\calR}$ are bijections.
\end{thm}
\begin{proof}
We prove the bijectivity by induction on the cardinality of $\calR$, using the local bijections given at (\ref{eq4-1}). If $\calR=\varnothing$, both maps are bijective trivially. Suppose $|\calR|>0$. Let $(a,b)\in \calR$ be a northeast corner, {\it i.e.} both $(a+1,b)$ and $(a,b+1)$ are not in $\calR$. Let $\calR':=\calR\backslash\{(a,b)\}$, which is a convex set again. 

First we prove the bijectivity of $\hat{\pi}$ by constructing its inverse.
Figure \ref{fig:proof:case:hatpi} illustrates this case.
\begin{figure}
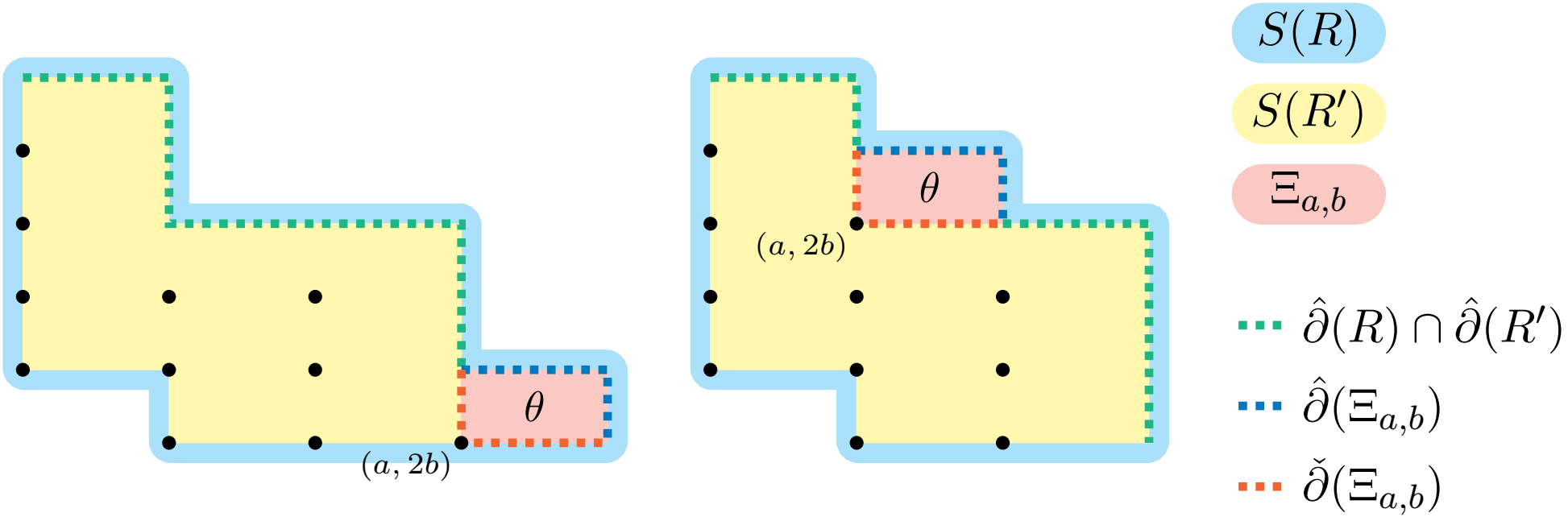

  \centering
  \figInductionStepT\q
  \figInductionStepTM\q
  \raisebox{-2ex}{\figInductionStepTLegend}
  \caption{The case of $\hat\pi$.}
  \label{fig:proof:case:hatpi}
\end{figure}
Consider a map  $\hat\gamma: \hat\partial(\calR) \to (Y, \calE)$ in $\hat{Z}_\calR$. By the bijection $\Phi_{a,b}$ at (\ref{eq4-1}) applied to $\hat\gamma|_{\hat\partial_{a,b}}$ in $\hat{C}^{(a,b)}$, we obtain a pair $(\check\gamma_{a,b}, \theta) \in \check{C}^{(a,b)} \times M_b$. 
We can define $\hat\gamma' :\hat\partial(\calR') \to (Y, \calE)$ in $\hat{Z}_{\calR'}$ by setting $\hat\gamma'= \hat\gamma$ over $\hat{\partial}(\calR')\cap\hat{\partial}(\calR)$ and $\hat\gamma'=\check\gamma_{a,b}$ over $\hat{\partial}(\calR')\cap\check\partial_{a,b}$. By induction hypothesis, the map $\hat\pi:\calX_{\calR'} \to \hat{Z}_{\calR'}$ is bijective so that there is $(\gamma',\omega')$ in $\calX_{\calR'}$ such that $\hat\pi(\gamma',\omega')=\hat\gamma'$. Define $(\gamma,\omega) \in \calX_{\calR}$ by $\gamma|_{S(\calR')}=\gamma'$, $\gamma|_{\Xi_{a,b}} = \hat{\gamma}|_{\hat\partial_{a,b}}\cup\check{\gamma}_{a,b}$, $\omega|_{\calR'}=\omega'$ and $\omega(a,b)=\theta$. It is easy to see that $\hat\pi(\gamma,\omega) = \hat\gamma$. This defines the inverse map of $\hat{\pi}$, proving that $\hat\pi$ is a bijection.

Next we prove the bijectivity of $\check\pi$ by constructing its inverse.
Figure \ref{fig:proof:case:checkpi} illustrates this case.
\begin{figure}
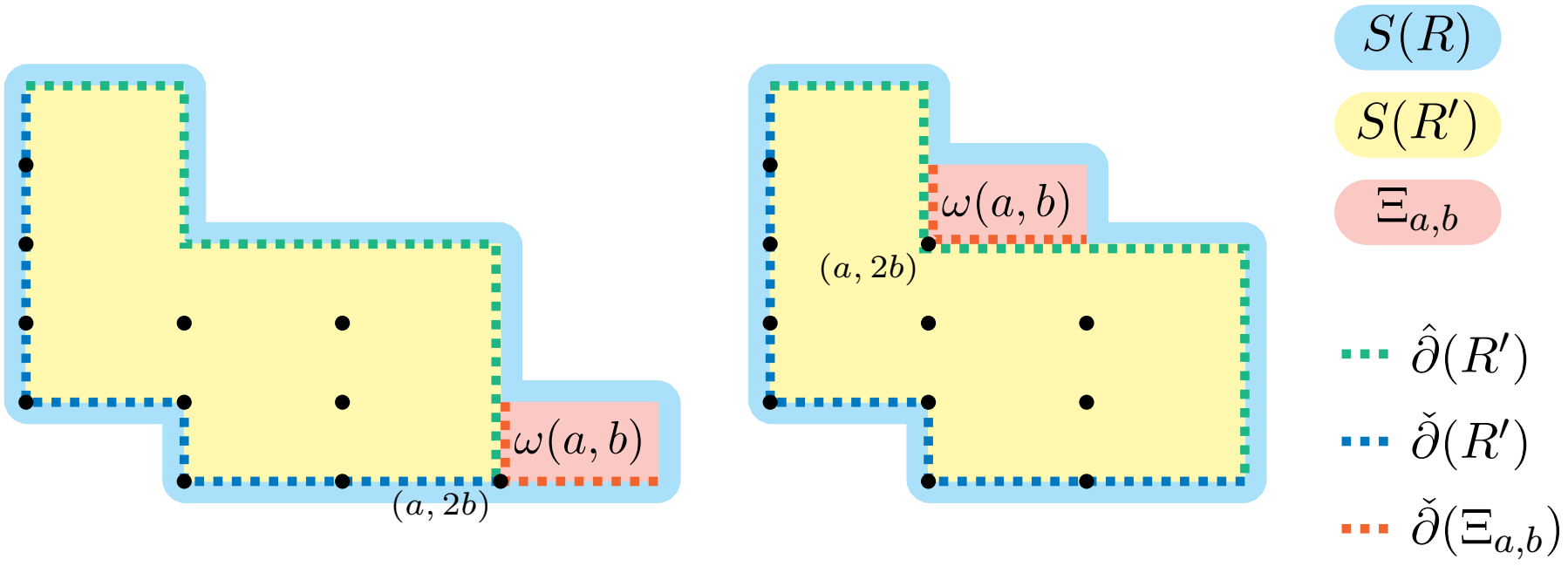

  \centering
 \figInductionStepB\q
 \figInductionStepBM\q
  \raisebox{-2ex}{\figInductionStepBLegend}
  \caption{The case of $\check\pi$.}
  \label{fig:proof:case:checkpi}
\end{figure}
Consider a pair $(\check\gamma,\omega)$ in $\check{Z}_\calR$. By restriction, we have $(\check\gamma|_{\check\partial(\calR')},\omega|_{\calR'})$ in $\check{Z}_{\calR'}$. By induction hypothesis, $\check\pi: \calX_{\calR'} \to \check{Z}_{\calR'}$ is a bijection so that there is $(\gamma',\omega|_{\calR'}) \in \calX_{\calR'}$ such that $\check\pi(\gamma',\omega|_{\calR'}) = (\check\gamma|_{\check\partial(\calR')},\omega|_{\calR'})$. On the other hand, we can apply Lemma \ref{lem2--7} to the domino $\Xi_{a,b}$ with the pair $(\check\gamma_{a,b},\omega(a,b))$ where $\check\gamma_{a,b}$ is defined by setting $\check\gamma_{a,b}=\hat\pi(\gamma',\omega|_{\calR'})$ on $\check\partial_{a,b} \cap \hat\partial(\calR')$ and $\check\gamma_{a,b} = \check\gamma$ on $\check\partial_{a,b} \cap \check\partial(\calR)$. Indeed, the conditions (5) and (6) on $\check{Z}_\calR$ imply that $(\check\gamma_{a,b},\omega(a,b)) \in (\check{C}^{(a,b)} \times \mathring{M}_b) 
\sqcup (\check{C}_0^{(a,b)}\times (\lM_b \cup \rM_b))$. Thus we have a $\Phi_{a,b}$-compatible cell $(\gamma_{a,b},\omega(a,b))$ corresponding to $(\check\gamma_{a,b},\omega(a,b))$. We can define $(\gamma,\omega)\in \calX_{\calR}$ by setting $\gamma=\gamma'$ over $S(\calR')$ and $\gamma=\gamma_{a,b}$ on $\Xi_{a,b}$. By construction, it is clear that $\check\pi(\gamma,\omega)=(\check\gamma,\omega)$. It is also straightforward that this construction defines the inverse of $\check\pi$, proving the bijectivity of $\check\pi$.
\end{proof}
\section{Concrete operators behind Berele insertion}\label{sec:Bereleoperators}
In this section, we introduce an example of digraphs and up and down operators. We show that they satisfy the relations (\ref{eq1}) and (\ref{eq2}). These relations imply the existence of an RS-type correspondence. A concrete example will be given by Berele row insertion which we describe in the following section.
\subsection{Partitions, digraphs, and the up and down operators}\label{sec3-1}
A \emph{partition} is a weakly decreasing finite sequence $\lambda=(\lambda_1,\dots, \lambda_r)$ of positive integers. The size of $\lambda=(\lambda_1,\dots, \lambda_r)$ is $|\lambda|=\sum_{i}\lambda_i$. We identify $\lambda$ with the set $\{(i,j)\in \NN\times\NN \ |\ 1\leq i\leq r, 1\leq j\leq \lambda_i\}$ which we draw as a Young diagram of left-justified boxes with $\lambda_i$ boxes in row $i$. The rows are numbered from top to bottom. Let $Y$ be the set of all partitions with the rank function given by $\rho(\lambda)=|\lambda|$ (known as the Young lattice). Let $Y^{(i)}$ be the set of all partitions with at most $i$ rows. In particular, we set $Y^{(0)}=\{\varnothing\}$ and $Y^{(i)}=\varnothing$ for all $i<0$. If $\lambda\supset \mu$, let $\lambda/\mu$ be the corresponding skew diagram. The skew diagram $\lambda/\mu$ is a {\it horizontal strip} if there is at most one box in each column. 

We define a family of sets of edges, $Q^{(i)}_{\epsilon}$ ($i \in \NN$, $\epsilon\in \{\pm1, 0\}$) and $\lP^{(i)}_h$ and $\rP^{(i)}_h$ ($h\in \NN$, $i\in \NN^{\times}$). Let $Q_0^{(i)}$ be the set of edges $(\lambda,\lambda)$ for every $\lambda\in Y$. Let $Q_1^{(i)}$ be the set of edges $(\lambda,\mu)$ for which $\mu/\lambda$ consists of one box in the $j$-th row for some $j\leq i$. Let $Q_{-1}^{(i)}$ be the set of edges $(\lambda,\mu)$ where $\lambda/\mu$ is one box in the $j$-th row for some $j\leq i$.
Let $\lP^{(i)}_h$ be the set of edges $(\mu,\lambda)$ where $\lambda/\mu$ is a horizontal strip of size $h$ and $\mu \in Y^{(i-1)}$. Let $\rP^{(i)}_h$ be the set of edges $(\mu,\lambda)$ such that $\lambda\in Y^{(i)}$ and $\lambda/\mu$ is a horizontal strip of size $h$. {\it By definition, the vertices of a domino $\Xi_{a,b}$ must be labeled by partitions in $Y^{(b)}$ in the definition of $\check{C}^{(a,b)}$ and $\hat{C}^{(a,b)}$.}

We next describe the up and down operators $U^{(i)}_{\epsilon}, \lD_h^{(i)}$ and $\rD_h^{(i)}$ corresponding to the edges $Q^{(i)}_{\epsilon}$, $\lP^{(i)}_h$ and $\rP^{(i)}_h$ in terms of more concrete combinatorial operators.

Define the linear map $U_1^i: \bbK Y \to \bbK Y$ by letting $U_1^i(\lambda)$ be a partition obtained from $\lambda$ by adding a box in row $i$ if possible, and $0$ otherwise. Similarly, define $U_{-1}^i: \bbK Y \to \bbK Y$ by setting $U_{-1}^i(\lambda)$ to be a partition obtained from $\lambda$ by removing a box from row $i$ if possible, and $0$ otherwise. The next lemma is immediate.
\begin{lem}
The map $U_0^{(i)}$ is the identity map on $\bbK Y$. We have
\[ 
U_1^{(i)} = \sum_{j=1}^i U_1^j, \ \ \ U_{-1}^{(i)} = \sum_{j=1}^i U_{-1}^j.
\]
\end{lem}
For each $\ell \in \ZZ$, let $\pi_\ell: \bbK Y \to \bbK Y$ be the projection defined by 
\[
\pi_{\ell}(\lambda)=\begin{cases}
\lambda & \text{if $\lambda \in Y^{(\ell)}$},\\
0  & \text{otherwise}.
\end{cases}
\]
For $h\in \ZZ$, define the linear map $D_h: \bbK Y \to \bbK Y$ by $D_h=0$ for $h<0$ and 
\[
D_h(\lambda) := \sum_{\nu} \nu \q \text{for $h\geq 0$} ,
\]
where $\nu$ runs over all partitions obtained from $\lambda$ by removing a horizontal strip of size $h$. Then it is straightforward to see the following.
\begin{lem}
For each $h\in \ZZ$ and $i\in \NN^{\times}$, we have
\[
\rD_h^{(i)}=D_h\pi_{i}, \ \  \ \  \lD_h^{(i)}=\pi_{i-1} D_h.
\]
\end{lem}
Since $U_0^{(i)}$ is the identity map, (\ref{eq2-6}) is satisfied trivially. In the rest of this section, we show that the operators above satisfy the following \emph{cubic} 
commutation relation (\ref{eq2-5}) with $\lr^{(i)}=\rr^{(i)}=1$ for all $i$. 
\begin{thm}\label{thm1}
For $i\geq 1$ and $k,h\geq 0$, we have
\[
\lD_k^{(i)}\rD_h^{(i)}U_1^{(i)}+\lD_{k-1}^{(i)}\rD_{h-1}^{(i)}U_{-1}^{(i)}
=U_1^{(i-1)}\lD_k^{(i)}\rD_h^{(i)}+U_{-1}^{(i-1)}\lD_{k-1}^{(i)}\rD_{h-1}^{(i)}
+\lD_{k-1}^{(i)}\rD_h^{(i)}+\lD_k^{(i)}\rD_{h-1}^{(i)}.
\]
\end{thm}
The proof is entirely algebraic.
\subsection{The proof of Theorem \ref{thm1}}
We prove Theorem \ref{thm1} through a sequence of lemmas. For this purpose, we introduce auxiliary operators as  summarized in Table \ref{t1}.

\subsubsection{Decompositions of down operators}
Let $\lambda\in Y$ and $h\in \ZZ$. We set $P_h(\lambda)=\varnothing$ if $h<0$. For $h\geq 0$, let $P_h(\lambda)$ be the set of all partitions obtained from $\lambda$ by removing a horizontal strip of size $h$ so that
\[
D_h(\lambda)=\sum_{\mu\in P_h(\lambda)}\mu.
\]
For $i\geq 1$, consider the decomposition
\[
P_h(\lambda) = \hat{P}_h^i(\lambda) \sqcup \check{P}_h^i(\lambda),
\]
where $\mu \in \hat{P}_h^i(\lambda)$ if and only if $\mu$ is obtained from $\lambda$ by removing at least one box from row $i$ (and so $\mu\in \check{P}_h^i(\lambda)$ if and only if 
$\mu\in P_h(\lambda)$ without removing any box from row $i$ of $\lam$). 
Define
\[
\hat{D}^i_h(\lambda) = \sum_{\mu \in \hat{P}_h^i(\lambda)} \mu, \ \ \ \check{D}^i_h(\lambda) = \sum_{\mu\in \check{P}_h^i(\lambda)} \mu.
\]

For each $i\geq 1$, consider the decomposition
\[
P_h(\lambda) = \dot{P}_h^i(\lambda) \sqcup \ddot{P}_h^i(\lambda),
\]
where $\mu\in \dot{P}_h^i(\lambda)$ if and only if $\mu\in P_h(\lambda)$ and it is obtained from $\lambda$ by removing $\lambda_i-\lambda_{i+1}$ boxes from row $i$. It is easy to see that $\mu\in \ddot{P}_h^i(\lambda)$ if and only if $\mu \in P_h(\lambda)$ and $\lambda_{i+1}<\mu_i$ $(\leq \lambda_i)$. Define
\[
\dot{D}^i_h(\lambda) = \sum_{\mu \in \dot{P}^i_h(\lambda)} \mu, \ \ \ \ddot{D}^i_h(\lambda) = \sum_{\mu\in \ddot{P}^i_h(\lambda)} \mu.
\]
Formally, set 
\[
\hat{D}^i_k
=
\check{D}^i_k
=
\dot{D}^i_k=
\ddot{D}^i_k=0\quad (k<0).
\]
Obviously, we have the decompositions $D_h=\hat{D}_h^i+\check{D}_h^i=\dot{D}_h^i+\ddot{D}_h^i$ for all $i\geq1$ and $h\in \ZZ$.
\begin{table}
  \centering
  \caption{Summary of operators $(i\ge1, k\ge 0)$.}
  \label{t1}
  \renewcommand{\arraystretch}{1.25}
  \begin{tabular}{c|p{0.8\textwidth}}\h
	$U_{1}^{i}$&Add one box to row $i$ if possible.		\\\h
	$U_{0}^{i}$&Identity map.	\\\h
	$U_{-1}^{i}$&Remove one box from row $i$ if possible.\\\h
	$D_{k}$&Remove a horizontal strip of size $k$.\\\h
	$\hat D_{k}^{i}$&
    Remove a horizontal strip of size $k$. 
    Among those $k$ boxes, at least one must be from row $i$.\\\h
    $\check D_{k}^{i}$&
    Remove a horizontal strip of size $k$. 
    Never touch row $i$.\\\h
    $\dot{D}_{k}^{i}$&	Remove a horizontal strip of size $k$ including all removable boxes in row $i$.
\\\h
$\ddot{D}_{k}^{i}$&
Remove a horizontal strip of size $k$ 
leaving at least one removable box in row $i$.
\\\h
\end{tabular}
\end{table}

\subsubsection{Lemmas}
Here we give commutation relations for our operators.
\begin{lem}
For $i\geq 1$ and $k\ge0$, we have 
\begin{align}
\hat D_k^{i+1}U_1^{i+1} &= U_1^i\hat D_k^i, \label{eqlem3-1}\\
\hat D_k^1U_1^1 &= D_{k-1}, \label{eqlem3-2}\\
\check D_k^iU_1^i &= U_1^i\check D_k^i, \label{eqlem3-3}\\
\dot{D}_k^iU_{-1}^{i+1} &= U_{-1}^i\dot{D}_k^i, \label{eqlem3-4}\\
\ddot{D}_k^iU_{-1}^{i+1} &= U_{-1}^{i+1}\ddot{D}_k^{i+1}, \label{eqlem3-5}\\
D_kU_{-1}^1 &= \hat D_{k+1}^1, \label{eqlem3-6}\\
D_kU_{-1}^1 &= U_{-1}^1\ddot{D}_k^1, \label{eqlem3-7}\\
U_{-1}^i\ddot{D}_k^i &= \hat D_{k+1}^i, \label{eqlem3-8}\\
\ddot{D}_{k-1}^i &= U_1^i\hat D_k^i. \label{eqlem3-9}
\end{align}
\end{lem}
\begin{proof}
For (\ref{eqlem3-1}), apply both operators to $\lam$. 
If \(\lambda_i=\lambda_{i+1}\), both sides vanish. 
Suppose \(\lambda_i>\lambda_{i+1}\). 
On the left-hand side, first add a box to row \(i+1\) and then remove a horizontal strip of size $k$ containing the  box from that row. On the right-hand side, first remove a horizontal strip containing a box from row \(i\) and then add a box to row \(i\). The two procedures produce the same resulting partitions with the same multiplicities; this follows directly from the interlacing characterization $\lambda_j\geq\mu_j\geq\lambda_{j+1}$ of horizontal strips for all $j$.

For (\ref{eqlem3-2}), note that  $U_1^1(\lambda)$ is never zero. Thus, $\hat D_k^1U_1^1(\lambda)$ is the summation over all $\mu$ obtained from $\lambda$ by removing a horizontal strip of size $k-1$, which equals $D_{k-1}(\lambda)$. 

For (\ref{eqlem3-3}), if  $\check D_k^iU_1^i(\lambda)\not=0$, then $\lambda_{i-1}>\lambda_{i}$ and it is the summation over all $\mu$  obtained from $\lam$ by adding one box in row $i$ and removing a horizontal strip of size $k$ from rows other than row $i$ with $\mu_{i-1}>\lambda_i$. This is exactly $U_1^i\check D_k^i(\lambda)$. Just note that if $\nu$ is obtained from $\lambda$ by removing $\lambda_{i-1}-\lambda_i$ boxes from row $i-1$, then we cannot add a box in row $i$ afterward so that $U_1^i(\nu)=0$. This agrees with the left-hand side where adding a box in row $i$ first prevents removing $\lambda_{i-1}-\lambda_i$ boxes from row $i-1$.

For (\ref{eqlem3-4}) $\dot{D}_k^iU_{-1}^{i+1}=U_{-1}^i\dot{D}_k^i$, on the LHS, we remove a box from row $i+1$ first and remove all possible boxes from row $i$, {\it i.e.} $\lambda_i-\lambda_{i+1}+1$ boxes. On the RHS, the terms that survive are obtained by removing $\lambda_i-\lambda_{i+1}+1$ boxes. Thus the equality holds.

For (\ref{eqlem3-5}) $\ddot{D}_k^iU_{-1}^{i+1} = U_{-1}^{i+1}\ddot{D}_k^{i+1}$, if $\lambda_{i+1}=\lambda_{i+2}$, then RHS and LHS both send $\lambda$ to $0$. Suppose $\lambda_{i+1}>\lambda_{i+2}$. On LHS, $U_{-1}^{i+1} (\lambda)$ consists of a partition $\lambda'$ given by removing a box from $\lambda$. Then $\ddot{D}_k^i(\lambda')$ consists of partitions obtained from $\lambda'$ by leaving at least one box in row $i$. On RHS, $\ddot{D}_k^{i+1}(\lambda)$ consists of partitions $\lambda''$ obtained from $\lambda$ by leaving at least one box in row $i+1$ and $U_{-1}^{i+1}(\lambda'')$ removes one box from row $i+1$ of $\lambda''$.  This shows the equality.

For (\ref{eqlem3-6}) $D_kU_{-1}^1 = \hat D_{k+1}^1$, if $\lambda_1=\lambda_2$, then applying both LHS and RHS to $\lambda$ gives zero. Suppose $\lambda_1>\lambda_2$. Then $D_kU_{-1}^1(\lambda)$ consists of partitions obtained from $\lambda$ by removing at least one box from row $1$. 
This is the same as $\hat D_{k+1}^1(\lambda)$. 

For (\ref{eqlem3-7}) $D_kU_{-1}^1 = U_{-1}^1\ddot{D}_k^1$, if $\lambda_1=\lambda_2$, then the LHS on $\lambda$ is zero. The RHS on $\lambda$ is also zero by definition of $\ddot{D}$. Suppose $\lambda_1>\lambda_2$. Then $D_kU_{-1}^1(\lambda)=\hat{D}_{k+1}^1(\lambda)$ since removing a box from row $1$ first does not affect boxes one can remove later in terms of horizontal strips. Similarly, $U_{-1}^1\ddot{D}_k^1(\lambda)=\hat{D}_{k+1}^1(\lambda)$ since \(\ddot D_k^{1}\) leaves at least one removable box in the first row, i.e. produces a partition \(\mu\) satisfying \(\mu_1>\lambda_2\). 
Removing the last one box in the first row later does not  violate horizontality of the removed boxes combined.

For (\ref{eqlem3-8}) $U_{-1}^i\ddot{D}_k^i = \hat D_{k+1}^i$, if $\lambda_i=\lambda_{i+1}$, then LHS and RHS on $\lambda$ give zero since one cannot remove a box from row $i$ of $\lambda$ at all.  Suppose $\lambda_i>\lambda_{i+1}$. RHS and LHS on $\lambda$ will produce the same terms since by looking at LHS, removing a box from row $i$ after leaving a box in row $i$ beyond $\lambda_{i+1}$ does not affect horizontality.

For (\ref{eqlem3-9}) $\ddot{D}_{k-1}^i = U_1^i\hat D_k^i$, if $\lambda_i=\lambda_{i+1}$, both sides applied to $\lambda$ are zero. Suppose $\lambda_i>\lambda_{i+1}$. 
Removing at least one box from row \(i\) and then restoring one box is equivalent to removing a horizontal strip while leaving at least one removable box in row \(i\). 
\end{proof}

\begin{lem}
We have the following relations involving $\pi_i$ for $i\geq 1$.
\begin{align}
\dot{D}_k^i\pi_i &= \pi_{i-1}\dot{D}_k^i\pi_i, \label{eqlem3-10}\\
U_{-1}^i\pi_{i-1} &= 0, \label{eqlem3-11}\\
\pi_{i-1}U_1^i &= 0, \label{eqlem3-12}\\
\pi_iU_1^{j} &= U_1^{j}\pi_i, \qquad (j\le i), \label{eqlem3-13}\\
\pi_iU_{-1}^{j} &= U_{-1}^{j}\pi_i, \qquad (j\le i). \label{eqlem3-14}
\end{align}
\end{lem}
\begin{proof}
For (\ref{eqlem3-10}), 
it is sufficient to observe that $\dot{D}_k^i\pi_i(\lambda) \in \bbK Y^{(i-1)}$ so that applying $\pi_{i-1}$ does not affect the result. All others are clear.
\end{proof}
\begin{lem}
For $\ell\geq 1$, we have
\begin{align}
D_k U_1^{(\ell)}
&= D_{k-1} + U_1^\ell \check{D}_k^\ell + U_1^{(\ell-1)} D_k, \label{eqlem3-15} \\
D_k U_{-1}^{(\ell)}
&= \hat{D}_{k+1}^\ell + U_{-1}^{(\ell-1)} D_k \label{eqlem3-16}
\end{align}
where $U_{\pm 1}^{(0)}=0$.
\end{lem}
\begin{proof}
We have the following by direct calculation:
\begin{align*}
D_k U_1^{(\ell)}
&=\sum_{i=1}^{\ell} \left( \hat{D}_k^i + \check{D}_k^i \right) U_1^i  \ \ \ \\
&=\hat{D}_k^1 U_1^1 + \sum_{i=2}^{\ell} \hat{D}_k^i U_1^i + \sum_{i=1}^{\ell} \check{D}_k^i U_1^i \\
&=D_{k-1} + \sum_{i=2}^{\ell} U_1^{i-1} \hat{D}_k^{i-1} + \sum_{i=1}^{\ell} U_1^i \check{D}_k^i \ \ \ \ \ \ (\text{by (\ref{eqlem3-2}), (\ref{eqlem3-1}), (\ref{eqlem3-3})}) \\
&=D_{k-1} + U_1^\ell \check{D}_k^\ell+ \sum_{i=1}^{\ell-1} U_1^i \left( \hat{D}_k^i + \check{D}_k^i \right) \\
&=
D_{k-1} + U_1^\ell \check{D}_k^\ell + \sum_{i=1}^{\ell-1} U_1^i D_k,
\end{align*}
and
\begin{align*}
D_k U_{-1}^{(\ell)}
&=D_k U_{-1}^1 + \sum_{i=2}^{\ell} \left( \dot{D}_k^{i-1} + \ddot{D}_k^{i-1} \right) U_{-1}^i \ \ \ \ \\
&=D_k U_{-1}^1 + \sum_{i=2}^{\ell} \dot{D}_k^{i-1} U_{-1}^i+ \sum_{i=2}^{\ell} \ddot{D}_k^{i-1} U_{-1}^i \\
&=U_{-1}^1 \ddot{D}_k^1 + \sum_{i=1}^{\ell-1} U_{-1}^i \dot{D}_k^i+ \sum_{i=2}^{\ell} U_{-1}^i \ddot{D}_k^i \ \ \ (\text{by (\ref{eqlem3-7}), (\ref{eqlem3-4}), (\ref{eqlem3-5})}) \\
&=U_{-1}^\ell \ddot{D}_k^\ell + \sum_{i=1}^{\ell-1} U_{-1}^i \dot{D}_k^i+\sum_{i=1}^{\ell-1} U_{-1}^i \ddot{D}_k^i \\
&= \hat D_{k+1}^\ell + \sum_{i=1}^{\ell-1} U_{-1}^i \left( \dot{D}_k^i + \ddot{D}_k^i \right) \ \ \ \ \ \ \ (\text{by (\ref{eqlem3-8})})\\
&= \hat D_{k+1}^\ell + \sum_{i=1}^{\ell-1} U_{-1}^i D_k.
\qedhere
\end{align*}
\end{proof}
\begin{lem}
  For $\ell\geq 2$, we have
\begin{align}
D_k D_h U_1^{(\ell)}
&=
D_k U_1^\ell \check{D}_h^\ell + U_1^{\ell-1} \check{D}_k^{\ell-1} D_h
+ D_k D_{h-1} + D_{k-1} D_h + U_1^{(\ell-2)} D_k D_h, 
\label{eqlem3-17}
\\
D_{k-1} D_{h-1} U_{-1}^{(\ell)}
&=
D_{k-1} \hat{D}_h^\ell + \hat{D}_k^{\ell-1} D_{h-1} + U_{-1}^{(\ell-2)} D_{k-1} D_{h-1}.
\label{eqlem3-18}
\end{align}
\end{lem}
\begin{proof}
Applying (\ref{eqlem3-15}) twice, we have
\begin{align*}
D_k D_h U_1^{(\ell)}
&=D_k D_{h-1} + D_k U_1^\ell \check{D}_h^\ell + D_k U_1^{(\ell-1)} D_h\\
&=D_k D_{h-1} + D_k U_1^\ell \check{D}_h^\ell + D_{k-1}D_h + U_1^{\ell-1} \check{D}_k^{\ell-1}D_h + U_1^{(\ell-2)} D_kD_h.
\end{align*}
Similarly, applying (\ref{eqlem3-16}) twice, we have
\begin{align*}
D_{k-1} D_{h-1} U_{-1}^{(\ell)}
&=D_{k-1} \hat{D}_{h}^\ell + D_{k-1} U_{-1}^{(\ell-1)} D_{h-1}\\
&=D_{k-1} \hat{D}_{h}^\ell + \hat{D}_{k}^{\ell-1} D_{h-1} + U_{-1}^{(\ell-2)} D_{k-1} D_{h-1}.
\qedhere
\end{align*}
\end{proof}
\begin{lem}
For $\ell\geq 2$, we have
\begin{align}
D_k U_1^\ell \check{D}_h^\ell + U_1^{\ell-1}  \check{D}_k^{\ell-1}  D_h
&=
U_1^{\ell-1}  \hat{D}_k^{\ell-1}  \check{D}_h^\ell + U_1^{\ell-1}  \check{D}_k^{\ell-1}  D_h + U_1^\ell \check{D}_k^\ell \check{D}_h^\ell, 
\label{eqlem3-19}\\
D_{k-1} \hat{D}_h^\ell + \hat{D}_k^{\ell-1}  D_{h-1}
&=
U_1^{\ell-1}  \hat{D}_k^{\ell-1}  \hat{D}_h^\ell 
+ U_{-1}^{\ell-1}  \dot{D}_{k-1}^{\ell-1}  \ddot{D}_{h-1}^\ell 
+ U_{-1}^{\ell-1}  \ddot{D}_{k-1}^{\ell-1}  D_{h-1}. 
\label{eqlem3-20}
\end{align}
\end{lem}
\begin{proof}
We have the following by direct calculation:
  \begin{align*}
D_k U_1^\ell \check{D}_h^\ell + U_1^{\ell-1}  \check{D}_k^{\ell-1}  D_h
&= (\hat{D}_k^\ell + \check{D}_k^\ell ) U_1^\ell \check{D}_h^\ell + U_1^{\ell-1}  \check{D}_k^{\ell-1}  D_h \\
&= \hat{D}_k^\ell U_1^\ell \check{D}_h^\ell + \check{D}_k^\ell  U_1^\ell  \check{D}_h^\ell  + U_1^{\ell-1}  \check{D}_k^{\ell-1}  D_h \\
&= U_1^{\ell-1}  \hat{D}_k^{\ell-1}  \check{D}_h^\ell   + U_1^\ell  \check{D}_k^\ell  \check{D}_h^\ell + U_1^{\ell-1}  \check{D}_k^{\ell-1}  D_h \ \ \ \ (\text{by (\ref{eqlem3-1}), (\ref{eqlem3-3})}),
\end{align*}
  and
\begin{align*}
D_{k-1} \hat{D}_h^\ell  + \hat{D}_k^{\ell-1}  D_{h-1}
&= (\dot{D}_{k-1}^{\ell-1}  + \ddot{D}_{k-1}^{\ell-1} ) \hat{D}_h^\ell  + \hat{D}_k^{\ell-1}  D_{h-1} \\
&= \dot{D}_{k-1}^{\ell-1}  \hat{D}_h^\ell  + \ddot{D}_{k-1}^{\ell-1}  \hat{D}_h^\ell  + \hat{D}_k^{\ell-1}  D_{h-1} \\
&= \dot{D}_{k-1}^{\ell-1}  \hat{D}_h^\ell  + U_1^{\ell-1}  \hat{D}_k^{\ell-1}  \hat{D}_h^\ell  + \hat{D}_k^{\ell-1}  D_{h-1} \ \ \ \ (\text{by  (\ref{eqlem3-9})}) \\
&=\dot{D}_{k-1}^{\ell-1}  U_{-1}^\ell  \ddot{D}_{h-1}^\ell  +  U_1^{\ell-1}  \hat{D}_k^{\ell-1}  \hat{D}_h^\ell  + U_{-1}^{\ell-1}  \ddot{D}_{k-1}^{\ell-1}  D_{h-1}  \ \ \ \ (\text{by  (\ref{eqlem3-8})})\\
&=  U_{-1}^{\ell-1}  \dot{D}_{k-1}^{\ell-1}  \ddot{D}_{h-1}^\ell  +U_1^{\ell-1}  \hat{D}_k^{\ell-1}  \hat{D}_h^\ell  + U_{-1}^{\ell-1}  \ddot{D}_{k-1}^{\ell-1}  D_{h-1} \ \ \ \ (\text{by  (\ref{eqlem3-4})}).
\qedhere
\end{align*}
\end{proof}
\begin{lem}
  For $\ell\geq 2$, we have
\begin{align}
\begin{aligned}
(D_k U_1^{\ell} \check{D}_h^{\ell} &+ U_1^{\ell-1} \check{D}_k^{\ell-1} D_h)
+ (D_{k-1} \hat{D}_h^{\ell} + \hat{D}_k^{\ell-1} D_{h-1})
+ U_{-1}^{\ell-1} \dot{D}_{k-1}^{\ell-1} \dot{D}_{h-1}^{\ell} \\
&= U_1^{\ell-1} D_k D_h + U_{-1}^{\ell-1} D_{k-1} D_{h-1} + U_1^{\ell} \check{D}_k^{\ell} \check{D}_h^{\ell}.
\end{aligned}
\label{eqlem3-21}
\end{align}
\end{lem}
\begin{proof}
By applying (\ref{eqlem3-19}) and (\ref{eqlem3-20}), we obtain 
\begin{align*}
&(D_k U_1^{\ell} \check{D}_h^{\ell} + U_1^{\ell-1} \check{D}_k^{\ell-1} D_h)+ (D_{k-1} \hat{D}_h^{\ell} + \hat{D}_k^{\ell-1} D_{h-1})+ U_{-1}^{\ell-1} \dot{D}_{k-1}^{\ell-1} \dot{D}_{h-1}^{\ell} \\
&= (U_1^{\ell-1} \hat{D}_k^{\ell-1} \check{D}_h^{\ell} + U_1^{\ell-1} \check{D}_k^{\ell-1} D_h + U_1^{\ell} \check{D}_k^{\ell} \check{D}_h^{\ell}) \\
&\q\q + (U_1^{\ell-1} \hat{D}_k^{\ell-1} \hat{D}_h^{\ell} + U_{-1}^{\ell-1} \dot{D}_{k-1}^{\ell-1} \ddot{D}_{h-1}^{\ell} + U_{-1}^{\ell-1} \ddot{D}_{k-1}^{\ell-1} D_{h-1} ) + U_{-1}^{\ell-1} \dot{D}_{k-1}^{\ell-1} \dot{D}_{h-1}^{\ell} \\
&= U_1^{\ell-1} \hat{D}_k^{\ell-1} D_h + U_1^{\ell-1} \check{D}_k^{\ell-1} D_h + U_1^{\ell} \check{D}_k^{\ell} \check{D}_h^{\ell} + U_{-1}^{\ell-1} \dot{D}_{k-1}^{\ell-1} D_{h-1} + U_{-1}^{\ell-1} \ddot{D}_{k-1}^{\ell-1} D_{h-1} \\
&= U_1^{\ell-1} D_k D_h + U_{-1}^{\ell-1} D_{k-1} D_{h-1} + U_1^{\ell} \check{D}_k^{\ell} \check{D}_h^{\ell},
\end{align*}
where we use the decompositions
$D_h=\hat{D}^{\ell}_h+\check{D}^{\ell}_h=\dot{D}^{\ell}_h+\ddot{D}^{\ell}_h$ at the second and third equalities.
\end{proof}
\begin{lem}
For $\ell\geq 2$, we have
\begin{align}
U_{-1}^{\ell-1} \dot{D}_{k-1}^{\ell-1} \dot{D}_{h-1}^\ell \pi_\ell &= 0, \label{eqlem3-22}\\
\pi_{\ell-1} U_1^\ell \check{D}_k^\ell \check{D}_h^\ell &= 0. \label{eqlem3-23}
\end{align}
\end{lem}
\begin{proof}
For the first equation, we apply (\ref{eqlem3-10}) twice to  obtain
\[
U_{-1}^{\ell-1} \dot{D}_{k-1}^{\ell-1} \dot{D}_{h-1}^\ell \pi_\ell
= U_{-1}^{\ell-1} \dot{D}_{k-1}^{\ell-1} \pi_{\ell-1} \dot{D}_{h-1}^\ell \pi_\ell= U_{-1}^{\ell-1} \pi_{\ell-2} \dot{D}_{k-1}^{\ell-1} \pi_{\ell-1} \dot{D}_{h-1}^\ell \pi_\ell = 0
\]
where the last equality follows from $U_{-1}^{\ell-1} \pi_{\ell-2}=0$. The second equation follows from $\pi_{\ell-1} U_1^\ell=0$.
\end{proof}
\begin{lem}
For $\ell\geq 1$, we have
\begin{align}
\begin{aligned}
\pi_{\ell-1} \Bigl( D_k D_h U_1^{(\ell)} &+ D_{k-1} D_{h-1} U_{-1}^{(\ell)} \Bigr) \pi_\ell \\
&= \pi_{\ell-1} \Bigl( D_k D_{h-1} + D_{k-1} D_h + U_1^{(\ell-1)} D_k D_h + U_{-1}^{(\ell-1)} D_{k-1} D_{h-1} \Bigr) \pi_\ell
\end{aligned}
\label{eqlem3-24}
\end{align}
\end{lem}
\begin{proof}
In the case $\ell=1$, we first restrict to one row. Only the number of boxes matters and therefore the relation holds trivially where we note $U_{\pm1}^{(0)}=0$. 

For $\ell\geq 2$, we compute
\begin{align*}
&\pi_{\ell-1} \Bigl( D_k D_h U_1^{(\ell)} + D_{k-1} D_{h-1} U_{-1}^{(\ell)} \Bigr) \pi_\ell  \\
&=\pi_{\ell-1} \Bigl( D_k D_h U_1^{(\ell)} + D_{k-1} D_{h-1} U_{-1}^{(\ell)} 
  + 
  U_{-1}^{\ell-1} \dot{D}_{k-1}^{\ell-1} \dot{D}_{h-1}^\ell \Bigr) \pi_\ell \ \ \ 
(\text{by (\ref{eqlem3-22})})\\
&=\pi_{\ell-1} \Bigl( 
D_k U_1^\ell \check{D}_h^\ell + U_1^{\ell-1} \check{D}_k^{\ell-1} D_h + D_k D_{h-1} + D_{k-1} D_h + U_1^{(\ell-2)} D_k D_h
\\
&
\phantom{=\pi_{\ell-1}\Big(.}
+D_{k-1} \hat{D}_h^\ell + \hat{D}_k^{\ell-1} D_{h-1} + U_{-1}^{(\ell-2)} D_{k-1} D_{h-1}\\
&
\phantom{=\pi_{\ell-1}\Big(.}
+U_{-1}^{\ell-1} \dot{D}_{k-1}^{\ell-1} \dot{D}_{h-1}^\ell \Bigr) \pi_\ell 
\ \ \ \ \ \ \ \ \ \ \ \ \ \ \ \ \ \ \ \ \ \ \ \ (\text{by (\ref{eqlem3-17}) and (\ref{eqlem3-18})})\\
&=\pi_{\ell-1} \Bigl( 
D_k D_{h-1} + D_{k-1} D_h + U_1^{(\ell-2)} D_k D_h+ U_{-1}^{(\ell-2)} D_{k-1} D_{h-1}
\\
&
\phantom{=\pi_{\ell-1}\Big(.}
+D_k U_1^\ell \check{D}_h^\ell + U_1^{\ell-1} \check{D}_k^{\ell-1} D_h + D_{k-1} \hat{D}_h^\ell + \hat{D}_k^{\ell-1} D_{h-1} + U_{-1}^{\ell-1} \dot{D}_{k-1}^{\ell-1} \dot{D}_{h-1}^\ell 
\Bigr) \pi_\ell\\
&=\pi_{\ell-1} \Bigl( 
D_k D_{h-1} + D_{k-1} D_h + U_1^{(\ell-2)} D_k D_h+ U_{-1}^{(\ell-2)} D_{k-1} D_{h-1}
\\
&
\phantom{=\pi_{\ell-1}\Big(.}
+U_1^{\ell-1} D_k D_h + U_{-1}^{\ell-1} D_{k-1} D_{h-1} + U_1^{\ell} \check{D}_k^{\ell} \check{D}_h^{\ell} 
\Bigr) \pi_\ell \ \ (\text{by (\ref{eqlem3-21})})\\
&=\pi_{\ell-1} \Bigl( 
D_k D_{h-1} + D_{k-1} D_h + U_1^{(\ell-1)} D_k D_h+ U_{-1}^{(\ell-1)} D_{k-1} D_{h-1}
 + U_1^{\ell} \check{D}_k^{\ell} \check{D}_h^{\ell} 
\Bigr) \pi_\ell \\
&=\pi_{\ell-1} \Bigl( 
D_k D_{h-1} + D_{k-1} D_h + U_1^{(\ell-1)} D_k D_h+ U_{-1}^{(\ell-1)} D_{k-1} D_{h-1}
\Bigr) \pi_\ell, 
\end{align*}
where the last equality follows from $\pi_{\ell-1}U_1^{\ell}=0$.
\end{proof}
\noindent{\it Proof of Theorem \ref{thm1}.}
For $\ell\geq 1$, we prove
\[
\lD_k^{(\ell)}\rD_h^{(\ell)}U_1^{(\ell)}+\lD_{k-1}^{(\ell)}\rD_{h-1}^{(\ell)}U_{-1}^{(\ell)}
=U_1^{(\ell-1)}\lD_k^{(\ell)}\rD_h^{(\ell)}+U_{-1}^{(\ell-1)}\lD_{k-1}^{(\ell)}\rD_{h-1}^{(\ell)}
+\lD_{k-1}^{(\ell)}\rD_h^{(\ell)}+\lD_k^{(\ell)}\rD_{h-1}^{(\ell)}
\]
First we compute the LHS using (\ref{eqlem3-13}) and (\ref{eqlem3-14}):
\begin{align*}
\lD_k^{(\ell)} \rD_h^{(\ell)} U_1^{(\ell)} + \lD_{k-1}^{(\ell)} \rD_{h-1}^{(\ell)} U_{-1}^{(\ell)} 
&= \pi_{\ell-1} D_k D_h \pi_{\ell}  U_1^{(\ell)} + \pi_{\ell-1} D_{k-1} D_{h-1} \pi_{\ell}  U_{-1}^{(\ell)} \\
&= \pi_{\ell-1} D_k D_h  U_1^{(\ell)} \pi_{\ell} + \pi_{\ell-1} D_{k-1} D_{h-1}  U_{-1}^{(\ell)} \pi_{\ell} \\
&= \pi_{\ell-1} \Bigl( D_k D_h  U_1^{(\ell)}  + D_{k-1} D_{h-1} U_{-1}^{(\ell)} \Bigr) \pi_{\ell}.
\end{align*}
Next, we compute the RHS using (\ref{eqlem3-13}) and (\ref{eqlem3-14}):
\begin{align*}
&U_1^{(\ell-1)} \lD_k^{(\ell)} \rD_h^{(\ell)}+ U_{-1}^{(\ell-1)} \lD_{k-1}^{(\ell)} \rD_{h-1}^{(\ell)}
+ \lD_{k-1}^{(\ell)} \rD_h^{(\ell)}+ \lD_k^{(\ell)} \rD_{h-1}^{(\ell)} \\
&= U_1^{(\ell-1)} \pi_{\ell-1} D_k D_h \pi_{\ell} +  U_{-1}^{(\ell-1)} \pi_{\ell-1} D_{k-1} D_{h-1} \pi_{\ell}
+ \pi_{\ell-1} D_{k-1} D_h \pi_{\ell} + \pi_{\ell-1} D_k D_{h-1} \pi_{\ell} \\
&= \pi_{\ell-1} U_1^{(\ell-1)} D_k D_h \pi_{\ell} + \pi_{\ell-1} U_{-1}^{(\ell-1)} D_{k-1} D_{h-1} \pi_{\ell}
+ \pi_{\ell-1} D_{k-1} D_h \pi_{\ell} + \pi_{\ell-1} D_k D_{h-1} \pi_{\ell} \\
&= \pi_{\ell-1} \Bigl( U_1^{(\ell-1)} D_k D_h + U_{-1}^{(\ell-1)} D_{k-1} D_{h-1}
+ D_{k-1} D_h + D_k D_{h-1} \Bigr) \pi_{\ell}.
\end{align*}
Now the claim follows from (\ref{eqlem3-24}). \qed
\section{Berele row insertion}
\label{sec:local-rule}
In this section, we analyze the growth diagram of Berele's insertion algorithm. We find the local rules in Theorems \ref{prop4-1} and \ref{prop4-2}. In view of these theorems, we can regard Theorem \ref{brs} as a special case or a concrete realization of Theorem \ref{thm2-10}. The difference from the description by Roby--Terada \cite{rt} is that we describe the bijection in terms of dominoes rather than squares. Our tools describe a concrete bijection given in Section \ref{sec:general}, whose existence is proved in Lemma \ref{prop2-1}. As an application, we derive well-known results on symplectic Schur polynomials only with commutation relations of operators under this setting.

\subsection{Berele--RS correspondence}

Let $[\bar k]:=\{1<\bar 1 <\cdots < k<\bar k\}$ be an ordered alphabet. A \emph{King tableau} (symplectic tableau) is a filling $T: \lambda \to [\bar k]$ where each box is assigned a letter in $[\bar k]$ satisfying that the entries are (1) weakly increasing in every row, (2) strictly increasing in every column and (3) at least $i$ in the $i$-th row (symplectic condition). 
Let $\KT_k(\lambda)$ be the set of all King tableaux of shape $\lambda$ with entries in $[\bar k]$.

Let $x\in [\bar k]$. Recall \emph{Schensted insertion} of $x$ into a row of a semistandard tableau: if there is no entry greater than $x$ in the row, attach a box to the right of the row with the entry $x$; otherwise, replace the leftmost entry $y$ greater than $x$ by $x$ and bump $y$. The Berele insertion $T \leftarrow x$ is now defined as follows. If $x=1$ and there is $\bar 1$ in the first row, then replace the leftmost $\bar 1$ by $1$ and empty the leftmost box with $1$ and perform jeu de taquin to remove the empty box from the tableau. Otherwise, insert $x$ in the sense of Schensted.  Next, suppose that $y$ is bumped from the $(i-1)$-st row. If $y=i$ and there is already $\bar i$ in the $i$-th row, then replace the leftmost $\bar i$ by $i$ and empty the leftmost box with $i$ and perform jeu de taquin to remove the empty box from the tableau. Otherwise, insert $y$ into the $i$-th row by ordinary Schensted insertion. The resulting (necessarily King) tableau is denoted by $T\leftarrow x$. This 
procedure is the Berele insertion. 
See \cite{be} for details of jeu de taquin.

A $k$-oscillating tableau of length $n$ is a sequence $O=(O^{(1)},\dots, O^{(n)})$ of partitions with at most $k$ rows such that $O^{(i)}/O^{(i+1)}$ or $O^{(i+1)}/O^{(i)}$ is one box for $0\leq i\leq n-1$ where $O^{(0)}=\varnothing$. Let $\OT_{kn}(\lambda)$ be the set of all $k$-oscillating tableaux of length $n$ such that 
$O^{(n)}=\lambda$.

Let $\Word_n([\bar k])$ be the set of words $w=w_1w_{2}\cdots w_n$ of length $n$ with letters in $[\bar k]$. Let $P(w)$ be the King tableau defined by 
\[
P(w)=(\cdots((\varnothing \leftarrow w_{1})
\leftarrow w_{2}
)\leftarrow\cdots)\leftarrow w_{n}
\]
and $Q(w)$ be a sequence of shapes 
of $P(w_{1}\cdots w_{i})$ for $i=1, \dots, n$. This is 
a $k$-oscillating tableau by construction.
\begin{thm}[Berele--RS correspondence \cite{be}]
\label{brs}
The following map is a bijection:
\[
\Word_n([\bar k]) \cong \bigsqcup_{\lambda: |\lambda|\leq n} \KT_k(\lambda)\times \OT_{kn}(\lambda),
\]
\[
w\mapsto (P(w), Q(w)).
\]
\end{thm}
\begin{exm}\label{eg1}
Figure \ref{fb} shows the insertion process of the word $w=\bar 31\bar2\bar33\bar112\bar3\bar1$ and $P(w)$. 
The sequence of shapes of the King tableaux forms the  corresponding oscillating tableau $Q(w)$.
\begin{figure}
\centering
{%
  \small
\ytableausetup{smalltableaux}
\ytableausetup{nobaseline}
$\varnothing$
$\xleftarrow{\bar{3}}$
$\begin{ytableau}\bar{3}\end{ytableau}$
$\xleftarrow{1}$
$\begin{ytableau}1\\\bar{3}\end{ytableau}$
$\xleftarrow{\bar{2}}$
$\begin{ytableau}1&\bar{2}\\\bar{3}\end{ytableau}$
$\xleftarrow{\bar{3}}$
$\begin{ytableau}1&\bar{2}&\bar{3}\\\bar{3}\end{ytableau}$
$\xleftarrow{3}$
$\begin{ytableau}1&\bar{2}&3\\\bar{3}&\bar{3}\end{ytableau}$
$\xleftarrow{\bar{1}}$
$\begin{ytableau}1&\bar{1}&3\\\bar{2}&\bar{3}\\\bar{3}\end{ytableau}$
$\xleftarrow{1}$
$\begin{ytableau}1&3\\\bar{2}&\bar{3}\\\bar{3}\end{ytableau}$
$\xleftarrow{2}$
$\begin{ytableau}1&2\\\bar{2}&3\\\bar{3}&\bar{3}\end{ytableau}$
$\xleftarrow{\bar{3}}$
$\begin{ytableau}1&2&\bar{3}\\\bar{2}&3\\\bar{3}&\bar{3}\end{ytableau}$
$\xleftarrow{\bar{1}}$
$\begin{ytableau}1&\bar{1}&\bar{3}\\3&\bar{3}\\\bar{3}\end{ytableau}$
}
\caption{Berele insertion process for $w=\bar 31\bar2\bar33\bar112\bar3\bar1$.}
\label{fb}
\end{figure}
\end{exm}
\subsection{Growth diagram and dominoes}
\begin{figure}
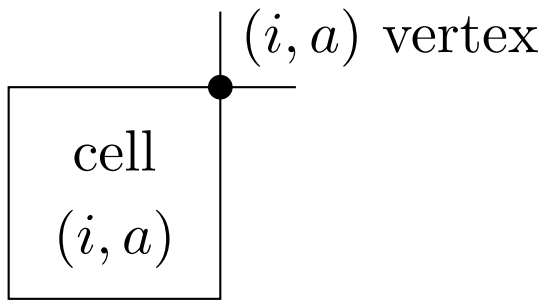

  \figCellVertex
  \caption{The cell $(i,a)$.}
  \label{fig:cellia}
\end{figure}

Fix positive integers $k$ and $n$. Consider an $(n,2k)$-grid. The columns are indexed by $[\bar k]$ from left to right. The rows are indexed by $[n]$ from bottom to top. So each cell is labeled by $(i,a)$ where $i\in [n]$ and $a\in [\bar k]$. We label the northeast vertex of the cell $(i,a)$ by $(i,a)$, as in Figure \ref{fig:cellia}.

We can identify a King tableau $T$ with a sequence of partitions $(\lambda^{(1)},\lambda^{(\bar 1)},\dots, \lambda^{(k)},\lambda^{(\bar k)})$ such that $\lambda^{(\bar i)}/\lambda^{(i)}$ and $\lambda^{(i+1)}/\lambda^{(\bar i)}$ are horizontal strips. Indeed, for each $x\in [\bar k]$, let $T^{(x)}$ be the tableau consisting of the boxes in $T$ with entries at most $x$. Let $\lambda^{(x)}$ be the shape of $T^{(x)}$. Since $T$ is a semistandard tableau with entries in $[\bar k]$, $\lambda^{(\bar i)}/\lambda^{(i)}$ and $\lambda^{(i+1)}/\lambda^{(\bar i)}$ are horizontal strips. The symplectic condition requires that each $\lambda^{(i)}$ and $\lambda^{(\bar i)}$ have at most $i$ rows. 

\begin{figure}
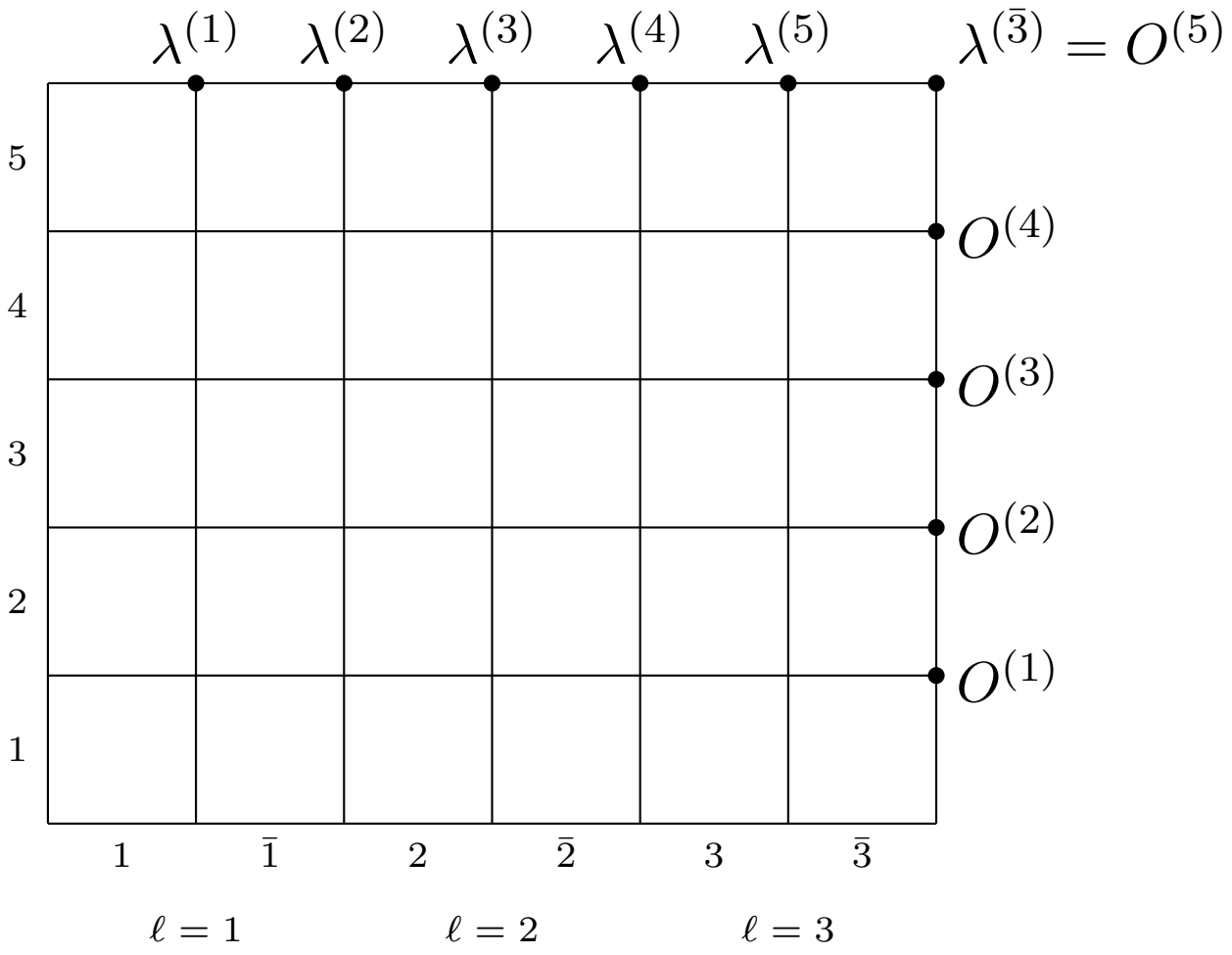

  \centering
  \figSimpleGrowthDiagram
  \caption{The case where $n=5$ and $k=3$.}
  \label{fig:simplegrowthdiagram}
\end{figure}
For a given $(P,Q) \in \KT_k(\lambda)\times \OT_{kn}(\lambda)$, we place the partition $\lambda^{(a)}$ indexed by $a\in [\bar k]$ at the vertex $(n,a)$ and $O^{(i)}$ at the vertex $(i,\bar k)$ where $P=(\lambda^{(1)},\lambda^{(\bar 1)},\dots, \lambda^{(k)},\lambda^{(\bar k)})$ and $Q=(O^{(1)},\dots, O^{(n)})$.
See Figure \ref{fig:simplegrowthdiagram} for an example where $n=5$ and $k=3$.
Let $w=w_1w_{2}\cdots w_n$ be the word associated to $(P,Q)$ under the Berele--RS correspondence. We can place a cross $\times$ in the cell $(i,w_i)$ for each $i=1,\dots, n$. The vertices $(i,a)$ for $i<n$ are similarly labeled by partitions by expressing the King tableau obtained from the word $w^{(i)}=w_1w_2\cdots w_i$ as a sequence of partitions as above. The vertices on the left and bottom boundaries of the grid are labeled by the empty partition $\varnothing$. Thus we obtain the $(n,2k)$-grid with all vertices labeled by partitions and with exactly one cross $\times$ in each row. We call this decorated grid the {\it growth diagram} associated to the word $w$ or the pair $(P,Q)$. A complete example of a growth diagram is shown in Example \ref{eg4-4}.

\begin{figure}
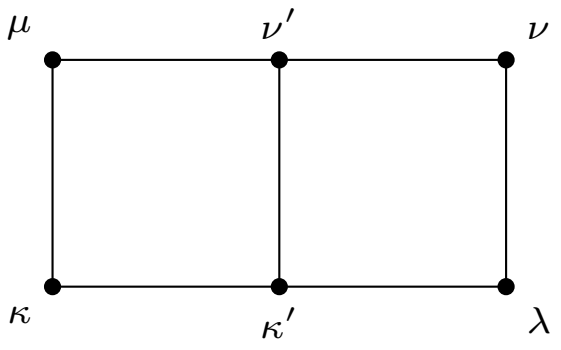

\centering
  \figDominoLabels
  \caption{A domino}
  \label{fig:domino}
\end{figure}

\begin{figure}
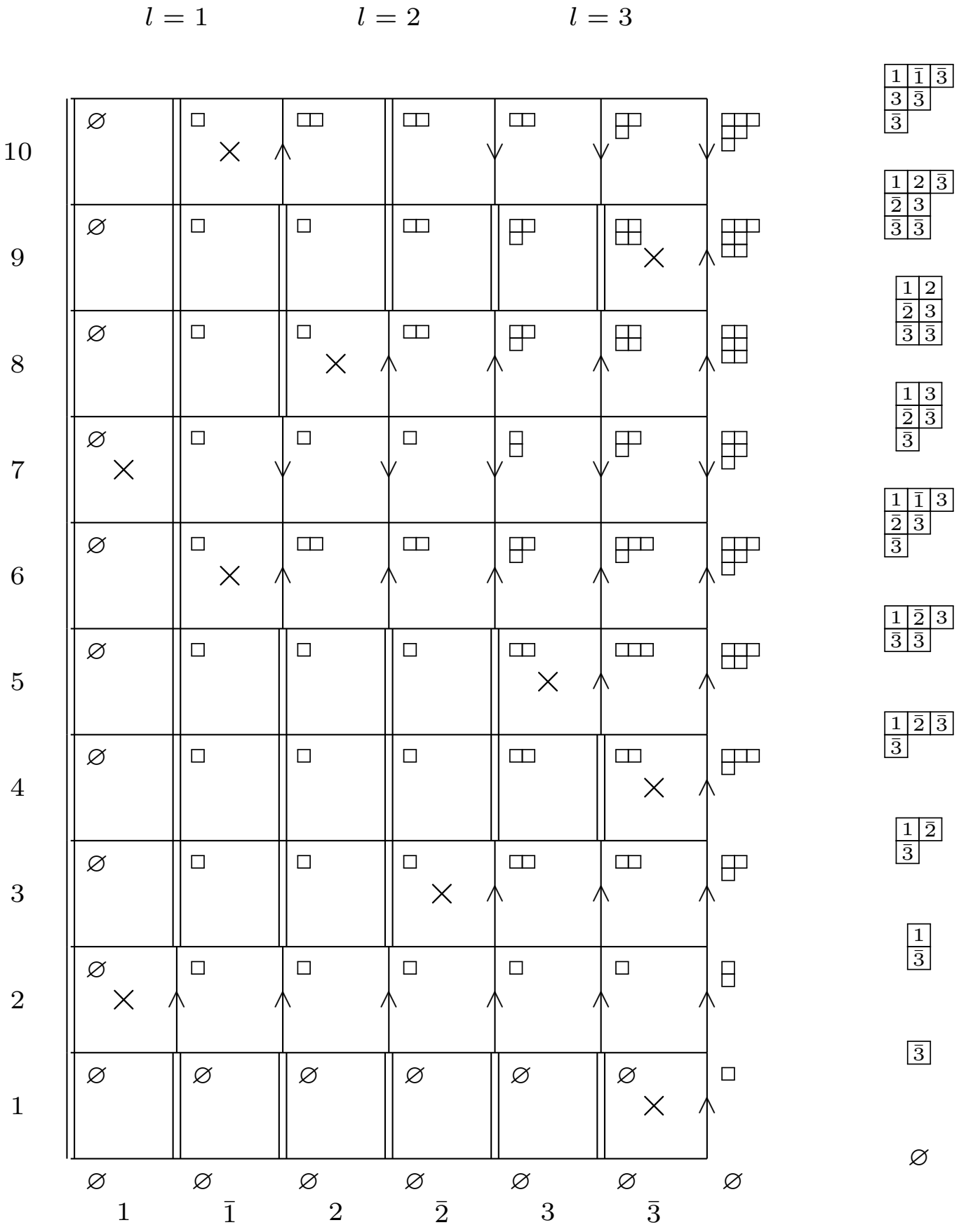

  \centering
  \figGrowthDiagramIP
  \caption{An example of a growth diagram.}
  \label{f1}
\end{figure}

\begin{figure}
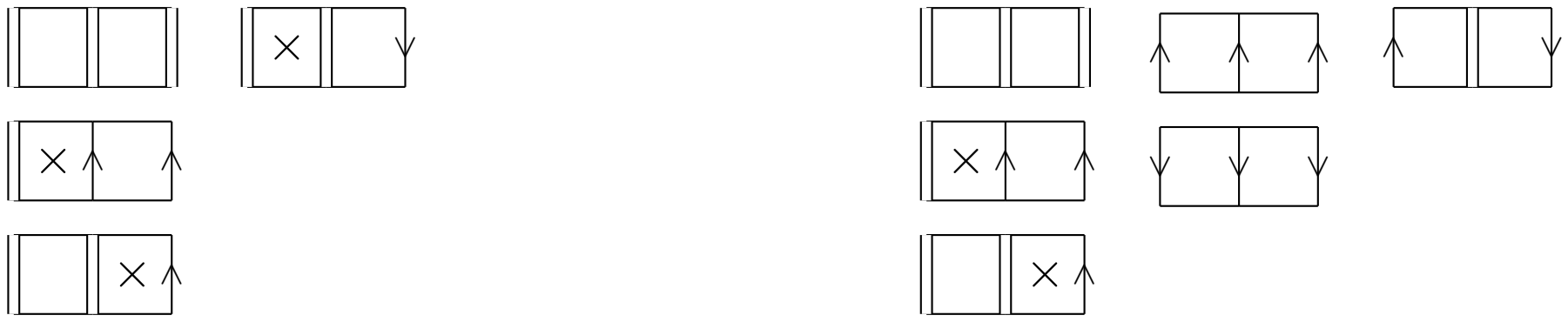

  \centering
\begin{minipage}{0.4\textwidth}
  \centering
  \begin{tabular}{l}
    \figLocalRuleIFi\figLocalRuleIFiv\\
    \figLocalRuleIFii\\
    \figLocalRuleIFiii
  \end{tabular}
  \subcaption{$\ell=1$.}
\end{minipage}
\begin{minipage}{0.58\textwidth}
  \centering
  \begin{tabular}{l}
    \figLocalRuleIIFi\figLocalRuleIIFv\figLocalRuleIIFvi\\
    \figLocalRuleIIFii\figLocalRuleIIFiv \\
    \figLocalRuleIIFiii
  \end{tabular}
\subcaption{$\ell>1$.}
\end{minipage}
  \caption{Ten types of a domino.}
  \label{f10t}
\end{figure}

Call a pair of the cells $(i,\ell)$ and $(i,\bar \ell)$ a {\it domino in column $\ell$ and row $i$}. Label the partitions at the vertices of each domino as in Figure \ref{fig:domino}.
By construction, the horizontal edges indicate inclusions $\mu\subseteq \nu'\subseteq \nu$ and $\kappa\subseteq \kappa'\subseteq \lambda$ and each successive difference is a horizontal strip. On the other hand, along a vertical edge, the difference of partitions is at most one box. For a vertical edge in a domino, we draw a double line if the partitions at its endpoints are identical. Otherwise, we draw an arrow pointing in the direction in which a box is added.
\begin{exm}\label{eg4-4}
Figure \ref{f1} illustrates an example of the growth diagram associated to the word $w=\bar 31\bar2\bar33\bar112\bar3\bar1$, whose Berele insertions are shown in Example \ref{eg1}.
\end{exm}
Any domino appearing in a growth diagram is one of the  10 types in Figure \ref{f10t} where $\ell$ is the column index of the domino. This is indeed a consequence of Theorems \ref{prop4-1} and \ref{prop4-2} proved in the next subsection. Note that each of them appears in Figure \ref{f1}.

\subsection{Local rules}
\begin{figure}
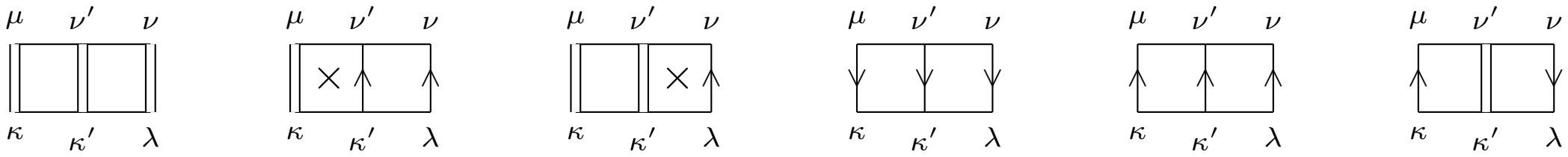
\centering
\begin{minipage}{0.15\textwidth}
\centering
\figLocalRuleDominoIIFi
\subcaption{F1.}
\end{minipage}
\begin{minipage}{0.15\textwidth}
\centering
\figLocalRuleDominoIIFii
\subcaption{F2.}
\end{minipage}
\begin{minipage}{0.15\textwidth}
\centering
\figLocalRuleDominoIIFiii
\subcaption{F3.}
\end{minipage}
\begin{minipage}{0.15\textwidth}
\centering
\figLocalRuleDominoIIFiv
\subcaption{F4.}
\end{minipage}
\begin{minipage}{0.15\textwidth}
\centering
\figLocalRuleDominoIIFv
\subcaption{F5.}
\end{minipage}
\begin{minipage}{0.15\textwidth}
\centering
\figLocalRuleDominoIIFvi
\subcaption{F6.}
\end{minipage}
\caption{Types of a domino in the case where $\ell\geq 2$.}
\label{fig:domino:l2}
\end{figure}

\begin{figure}
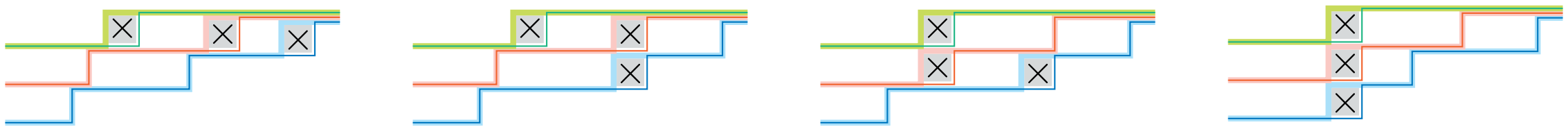
\centering
\begin{minipage}{0.24\textwidth}
\centering
\figCFIVLocalRuleI[scale=0.8]{$\times$}{$\times$}{$\times$}
\subcaption{F4 (1).}
\end{minipage}
\begin{minipage}{0.24\textwidth}
\centering
\figCFIVLocalRuleII[scale=0.8]{$\times$}{$\times$}{$\times$}
\subcaption{F4 (2).}
\end{minipage}
\begin{minipage}{0.24\textwidth}
\centering
\figCFIVLocalRuleIII[scale=0.8]{$\times$}{$\times$}{$\times$}
\subcaption{F4 (3).}
\end{minipage}
\begin{minipage}{0.24\textwidth}
\centering
\figCFIVLocalRuleIV[scale=0.8]{$\times$}{$\times$}{$\times$}
\subcaption{F4 (4).}
\end{minipage}
%
\caption{Four cases of F4.}
\label{fig:localrule:F4}
\end{figure}

\begin{figure}
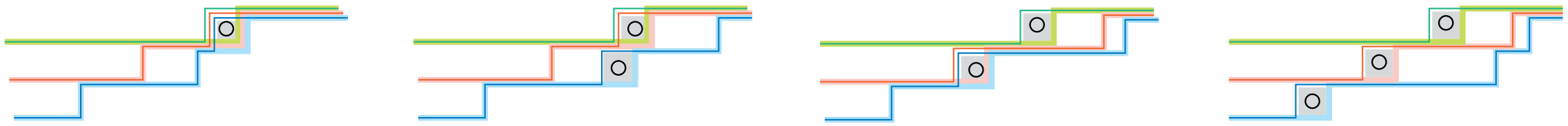

  \centering
\begin{minipage}{0.24\textwidth}
\centering
\figCFVLocalRuleI[scale=0.8]{}{}{$\circ$}
\subcaption{F5 (1).}
\end{minipage}
\begin{minipage}{0.24\textwidth}
\centering
\figCFVLocalRuleII[scale=0.8]{}{$\circ$}{$\circ$}
\subcaption{F5 (2).}
\end{minipage}
\begin{minipage}{0.24\textwidth}
\centering
\figCFVLocalRuleIII[scale=0.8]{$\circ$}{}{$\circ$}
\subcaption{F5 (3).}
\end{minipage}
\begin{minipage}{0.24\textwidth}
\centering
\figCFVLocalRuleIV[scale=0.8]{$\circ$}{$\circ$}{$\circ$}
\subcaption{F5 (4).}
\end{minipage}
\caption{Four cases of F5.}
\label{fig:localrule:F5}
\end{figure}

\begin{figure}
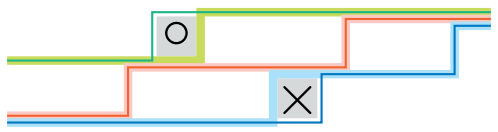
\centering
\begin{minipage}{0.24\textwidth}
\centering
\figCFVILocalRuleI[scale=0.8]{$\circ$}{}{$\times$}
\end{minipage}
\caption{The case of F6.}
\label{fig:localrule:F6}
\end{figure}

In the setting of Section \ref{sec3-1}, we describe a concrete bijection, induced from Berele insertions, for the inverse of each $\Phi_{a,b}$ introduced at (\ref{eq4-1}):
\[
\Phi_{a,b}^{-1}: (\check{C}^{(a,b)}_{\pm1} \times \mathring{M}_b) \cup (\check{C}_0^{(a,b)}\times M_b) \to \hat{C}^{(a,b)}.
\]
Here the labeling sets are $\mathring{M}_b=\{0\}$, $\lM_b=\{(1,1)\}$ and $\rM_b=\{(2,1)\}$. In terms of the figures, we place a cross in column $\ell$ if $\omega(a,\ell)=(1,1)$ and in column $\bar \ell$ if $\omega(a,\ell)=(2,1)$. We place none if $\omega(a,\ell)=0$.
\begin{figure}
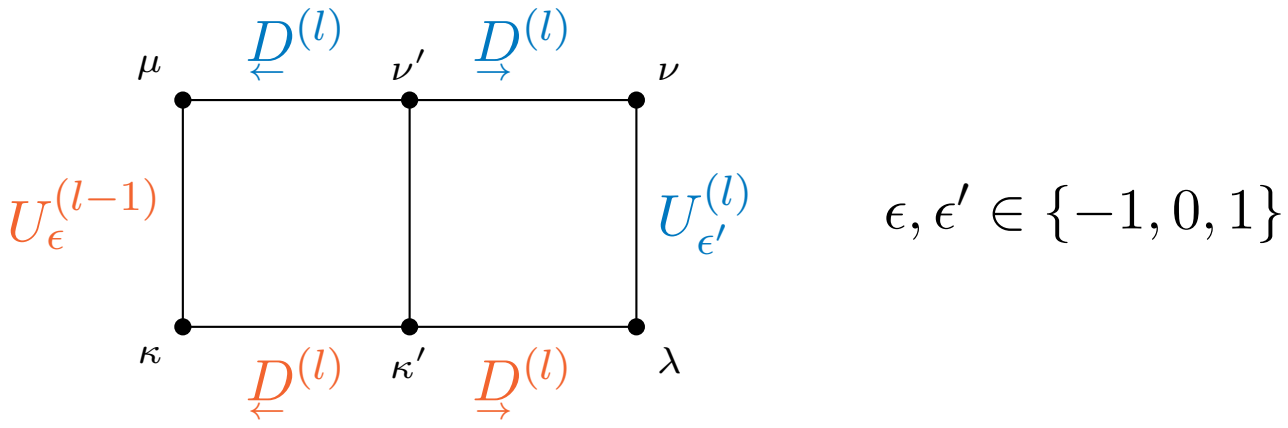

\centering
\figDominoLabelsOperators
\caption{A domino in column $\ell$.}
\label{f2}
\end{figure}
We describe such local rules in the following two theorems. The partitions at vertices of a domino are denoted as in Figure \ref{f2}. 
\begin{thm}[$\ell=1$]\label{prop4-1}
Consider a domino in column $1$. Suppose that $\mu=\kappa=\varnothing$ and that $\kappa' \subset \lambda \in Y^{(1)}$. Berele insertion defines the following correspondence.
\begin{itemize}
\item[F1)] If there is no cross, then $\nu=\lambda$ and $\nu'=\kappa'$.
\item[F2)] If $\kappa'=\lambda$ and there is a cross at the cell in column $1$, then $\nu'=\kappa'+(1)$ and $\nu=\lambda+(1)$.
\item[F3)] If there is a cross at the cell in column $\bar 1$, then $\nu'=\kappa'$ and $\nu=\lambda+(1)$.
\item[F4)] If $\kappa'\subsetneq\lambda$ and there is a cross at the cell in column $1$, then $\nu'=\kappa'$ and $\lambda=\nu+(1)$.
\end{itemize}
These rules define a concrete bijection for $\Phi_{a,1}^{-1}$.
\end{thm}
\begin{proof}
Since the vertices of the west boundary of a domino $\Xi_{a,1}$ must be labeled by partitions in $Y^{(0)}$, the domain of the map $\Phi_{a,1}^{-1}$ is $\check{C}_0^{(a,1)}\times M_1$. Thus we can assume $\mu=\kappa=\varnothing$. Since all partitions belong to $Y^{(1)}$, it is straightforward to see that these correspondences follow from Berele's insertion algorithm. Figure \ref{fig:domino:l=1} illustrates each case. 
Berele's reverse insertion algorithm allows us to see that this correspondence defines the desired bijection $\Phi_{a,1}^{-1}$.
\begin{figure}
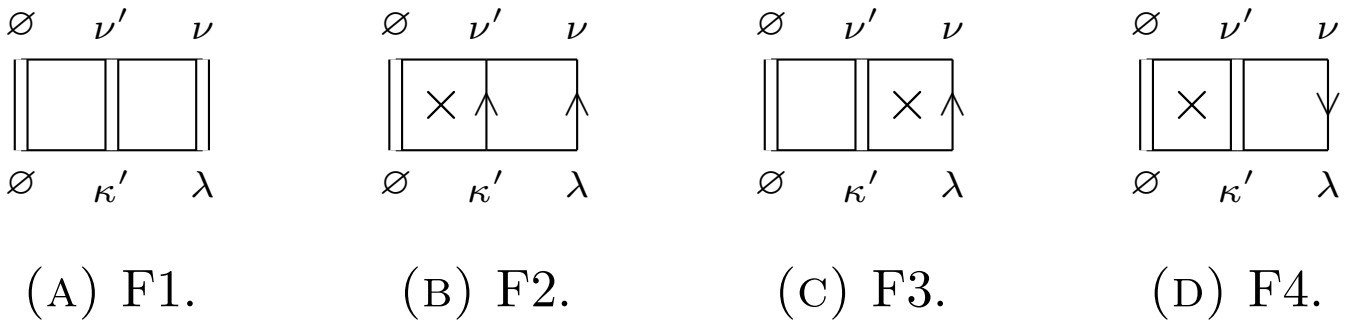
\centering
\begin{minipage}{0.15\textwidth}
\centering
\figLocalRuleDominoIFi
\subcaption{F1.}
\end{minipage}
\begin{minipage}{0.15\textwidth}
\centering
\figLocalRuleDominoIFii
\subcaption{F2.}
\end{minipage}
\begin{minipage}{0.15\textwidth}
\centering
\figLocalRuleDominoIFiii
\subcaption{F3.}
\end{minipage}
\begin{minipage}{0.15\textwidth}
\centering
\figLocalRuleDominoIFiv
\subcaption{F4.}
\end{minipage}
\caption{Types of a domino in the case where $\ell=1$.}
\label{fig:domino:l=1}
\end{figure}
\end{proof}
\begin{thm}[$\ell\geq 2$]\label{prop4-2}
Consider a domino in column $\ell\geq 2$. Suppose $\lambda$, $\mu$, $\kappa$ and $\kappa'$ are given. Berele insertion defines the following correspondence.
\begin{itemize}
\item[F1)] If $\mu=\kappa$ and there is no cross, then  $\nu=\lambda$ and $\nu'=\kappa'$.
\item[F2)] If $\mu=\kappa$ and there is a cross at the cell in column $\ell$, then $\nu'=\kappa'+(1)$ and $\nu$ is obtained from $\lambda$ by adding a box in the first row if $\kappa'_1=\lambda_1$ or by adding a box in the second row if $\kappa'_1<\lambda_1$. 
\item[F3)] If $\mu=\kappa$ and there is a cross at the cell in column $\bar \ell$, then $\nu'=\kappa'$ and $\nu=\lambda+(1)$.
\item[F4)] If $\mu$ is obtained by removing the box $(i,\kappa_i)$ from $\kappa$, then 
\begin{enumerate}
\item if $(i+1,\kappa_i)\not\in\kappa'$ and $(i+1,\kappa'_i)\not\in \lambda$, then $\nu'$ is obtained from $\kappa'$ by removing the box $(i,\kappa'_i)$ and $\nu$ is obtained from $\lambda$ by removing the box $(i,\lambda_i)$.
\item if $(i+1,\kappa_i)\not\in\kappa'$ and $(i+1,\kappa'_i)\in \lambda$, then $\nu'$ is obtained from $\kappa'$ by removing the box $(i,\kappa'_i)$ and $\nu$ is obtained from $\lambda$ by removing the box $(i+1,\lambda_{i+1})$.
\item if $(i+1,\kappa_i)\in\kappa'$ and $(i+2, \kappa'_{i+1}) \not\in \lam$, then $\nu'$ is obtained from $\kappa'$ by removing the box $(i+1,\kappa'_{i+1})$ and $\nu$ is obtained from $\lambda$ by removing the box $(i+1,\lambda_{i+1})$.
\item if $(i+1,\kappa_i)\in\kappa'$ and $(i+2, \kappa'_{i+1}) \in \lambda$, then $\nu'$ is obtained from $\kappa'$ by removing the box $(i+1,\kappa'_{i+1})$ and $\nu$ is obtained from $\lambda$ by removing the box $(i+2,\lambda_{i+2})$.
\end{enumerate}
\item[F5)] If $\mu$ is obtained by adding the box $(i,\kappa_i+1)$ to $\kappa$, then 
\begin{enumerate}
\item if $(i,\kappa_i+1) \not\in \kappa'$ and $(i,\kappa_i+1) \not\in \lambda$, then $\nu'$ and $\nu$ are obtained from $\kappa'$ and $\lambda$ by adding the box $(i,\kappa_i+1)$ respectively.
\item if $(i,\kappa_i+1) \not\in \kappa'$ and $(i,\kappa_i+1) \in \lambda$, then $\nu'$ is obtained from $\kappa'$ by adding the box $(i,\kappa_i+1)$ and $\nu$ is obtained from $\lambda$ by adding the box $(i+1,\lambda_{i+1}+1)$.
\item if $(i,\kappa_i+1) \in \kappa'$ and $(i+1,\kappa_{i+1}'+1) \not\in \lambda$, then $\nu'$ is obtained from $\kappa'$ by adding the box $(i+1,\kappa_{i+1}'+1)$ and $\nu$ is obtained from $\lambda$ by adding the box $(i+1,\kappa_{i+1}'+1)$.
\item if $(i,\kappa_i+1) \in \kappa'$, $(i+1,\kappa_{i+1}'+1) \in \lambda$ and $i+1\not=\ell$, then $\nu'$ is obtained from $\kappa'$ by adding the box $(i+1,\kappa'_{i+1}+1)$ and $\nu$ is obtained from $\lambda$ by adding the box $(i+2,\lambda_{i+2}+1)$.
\end{enumerate}
\item[F6)] If $\mu$ is obtained by adding the box $(\ell-1,\kappa_{\ell-1}+1)$ to $\kappa$, $(\ell-1,\kappa_{\ell-1}+1) \in \kappa'$, $(\ell,\kappa'_\ell+1) \in \lambda$, then $\nu'=\kappa'$ and $\nu$ is obtained from $\lambda$ by removing the box $(\ell,\lambda_\ell)$.
\end{itemize}
These rules define a concrete bijection for $\Phi_{a,\ell}^{-1}$ for $\ell\geq 2$.
\end{thm}
\begin{proof} Figure \ref{fig:domino:l2} illustrates types of a domino in the case where $\ell \geq 2$. From the definition of Berele's insertion algorithm, it is straightforward to see that F1), F2), and F3) define the images of elements of $\check{C}_0^{(a,b)}\times \mathring{M}_b, \check{C}_0^{(a,b)}\times \lM_b$ and $\check{C}_0^{(a,b)}\times \rM_b$ respectively. F4) defines the images of elements in $\check{C}^{(a,b)}_{-1} \times \mathring{M}_b$, while F5) and F6) define the image of elements in $\check{C}^{(a,b)}_{+1} \times \mathring{M}_b$. In order to explain the derivation of the rules F4),F5) and F6) from Berele's insertion algorithm, please see the diagrams in Figures \ref{fig:localrule:F4}, \ref{fig:localrule:F5} and \ref{fig:localrule:F6} respectively. The green, the red, and blue lines indicate the shapes containing entries at most $\overline{\ell-1}$, $\ell$, and $\bar \ell$ respectively. F4) deals with the jeu de taquin process to move the empty box created in columns $\ell'<\ell$. Since the differences $\kappa'/\kappa$ and $\lambda/\kappa'$ are horizontal strips, the empty box moves along the strip, prioritizing to move down if possible. Thus the trace of the empty box along the jeu de taquin process is one of those 4 cases. F5) deals with the case when a box is added on the left and no cancellation happened in row $\ell$, while F6) deals with the case when a box is added on the left and the entry $\ell$ was bumped from row $\ell-1$ and the cancellation happened in row $\ell$. Thus Berele insertion algorithm defines the map $\Phi_{a,\ell}^{-1}$. The bijectivity now follows from the existence of Berele's reverse insertion algorithm.
\end{proof}

\subsection{Symplectic Schur polynomial}
In the classical case of differential posets, commutation relations among operators lead to enumerative formulas for standard tableaux. Here, we derive some similar results under our setting.

For $T\in \text{KT}_{k}(\lam)$, define the weight monomial $x_{T}=\prod_{(l,m)\in \lambda} x_{T(l, m)}$ with the convention $x_{\bar{i}}=x_{i}^{-1}$. The symplectic Schur (Laurent) polynomial is 
\[
sp_{\lam}(x_{1}, \dots, x_{k})=
\sum_{T\in \text{KT}_{k}(\lam)}x_{T}.
\]
Let $Y$ be the Young lattice and assume $U_0^{(i)} = \mathrm{id}$ and $\lr^{(i)} = \rr^{(i)} = 1$ for all $i=1,\dots, k$.  Equation (\ref{eq1}) implies 
\begin{align*}
D^{(i)}(x_i) U^{(i)} 
&= U^{(i-1)} D^{(i)}(x_i) + (x_i+x_i^{-1}) D^{(i)}(x_i) \\
&= \left( U^{(i-1)} + x_i+x_i^{-1} \right) D^{(i)}(x_{i}).
\end{align*}
Iterating this relation, we obtain
\[
D^{(1)}(x_1)\cdots D^{(k)}(x_k) (U^{(k)}_1+U^{(k)}_{-1}) 
=\left(U^{(0)}_1+U^{(0)}_{-1} + \sum_{i=1}^k(x_i+x_i^{-1}) \right)D^{(1)}(x_1)\cdots D^{(k)}(x_k).
\]
It follows from $U^{(0)}_1+U^{(0)}_{-1}=0$ that
\begin{align}
D^{(1)}(x_1)\cdots D^{(k)}(x_k) (U^{(k)}_1+U^{(k)}_{-1}) 
=\left(\sum_{i=1}^k(x_i+x_i^{-1}) \right)D^{(1)}(x_1)\cdots D^{(k)}(x_k).
\label{eq-op-new}
\end{align}
Moreover, for $n\ge2$, we find
\[
D^{(1)}(x_1)\cdots D^{(k)}(x_k) (U^{(k)}_1+U^{(k)}_{-1})^n 
=\left(\sum_{i=1}^k(x_i+x_i^{-1}) \right)^n D^{(1)}(x_1)\cdots D^{(k)}(x_k).
\]
Apply both sides to $\varnothing$ and compare the coefficients of $\varnothing$. We recover the equality  
\[
\sum_{\lambda: {|\lambda|\leq n}} f_{kn}^{\lambda} \symp_{\lambda}(x_1,\dots, x_k) = \left(\sum_{i=1}^k(x_i+x_i^{-1})\right)^n,
\]
where $f_{kn}^{\lambda}=
|\text{OT}_{kn}(\lam)|$. 
This reinterprets Theorem \ref{brs} 
in terms of operators.
Furthermore, applying both sides of (\ref{eq-op-new}) to $\lambda$ and comparing the coefficients of $\varnothing$, we recover the one-box Pieri rule for symplectic Schur polynomials (as a special case of \cite[Theorem 13.1]{su}, for example): for $\lambda\in Y^{(k)}$, we have
\[
\symp_{\square}(x_1,\dots, x_k) \symp_{\lambda}(x_1,\dots, x_k)=\sum_{\mu}\symp_{\mu}(x_1,\dots, x_k),
\]
where $\mu$ runs over all partitions in $Y^{(k)}$ such that either $\mu/\lam$ or $\lam/\mu$ is one box.


\end{document}